\documentclass[11pt,a4paper]{article}
\usepackage[T1]{fontenc}
\usepackage{lmodern,amsmath,amssymb,amsthm,mathtools,bm,mathrsfs}
\usepackage[margin=27mm]{geometry}
\usepackage{microtype,booktabs,longtable,array}
\usepackage[colorlinks=true,allcolors=blue]{hyperref}
\hypersetup{pdftitle={Color Lie algebras and color integrable Hamiltonian hierarchies},pdfsubject={Research manuscript},pdfkeywords={color Lie algebra, commutation factor, supertrace identity, graded Casimir, Hamiltonian hierarchy}}
\allowdisplaybreaks[2]
\numberwithin{equation}{section}
\newtheorem{theorem}{Theorem}[section]
\newtheorem{proposition}[theorem]{Proposition}
\newtheorem{lemma}[theorem]{Lemma}

\theoremstyle{definition}
\theoremstyle{remark}\newtheorem{remark}[theorem]{Remark}
\newcommand{\g}{\mathfrak g}
\newcommand{\A}{\mathcal A}
\newcommand{\B}{\mathcal B}

\newcommand{\Tr}{\operatorname{Tr}}
\newcommand{\ctr}{\operatorname{ctr}}
\newcommand{\res}{\operatorname{res}}
\newcommand{\ad}{\operatorname{ad}}
\newcommand{\id}{\operatorname{id}}
\newcommand{\im}{\operatorname{im}}
\newcommand{\diag}{\operatorname{diag}}
\newcommand{\End}{\operatorname{End}}
\newcommand{\D}{\mathcal D}
\newcommand{\dd}{\mathrm d}
\newcommand{\Z}{\mathbb Z}
\newcommand{\C}{\mathbb C}
\newcommand{\pair}[2]{\left\langle #1,#2\right\rangle}
\title{Color Lie algebras and integrable Hamiltonian hierarchies}
\author{Tao Zhang}
\date{}
\begin{document}
\maketitle
\begin{abstract}
We construct integrable Hamiltonian hierarchies from color Lie algebras $\g=\bigoplus_{\alpha\in\Gamma}\g_\alpha$. 
The mathematical theory of the color zero curvature equation, the color Tu scheme, and  a color version of Tu's trace identity is developed.
We find that homogeneous invariant forms connect graded quadratic Casimirs and loop central extensions of color Lie algebras to the color version of Tu's trace identity. 
Explicit calculations on the $\Z_3^2$-graded extension of $\mathfrak{sl}(2)$ and the $\Z_2^2$-graded extensions of $\mathfrak q(n)$ and $\mathfrak{osp}(m|2n)$ are given. They include six- and eight-field systems, local Hamiltonian densities, and an orthosymplectic reduction reproducing the ordinary super-AKNS equations. 
On the extended orthosymplectic slice, we compare the two Hamiltonian pairings in common covector coordinates and split their operators into two compatible Poisson pencils. Finally, spectral translation gives nonautonomous Hamiltonian deformations, while a variational defect formula and spectral dilation identify additional requirements for nonisospectral Hamiltonian evolution.
\end{abstract}

\section{Introduction}\label{sec:introduction}
\subsection{Background and motivation}
Zero-curvature representations and Hamiltonian structures describe complementary aspects of an integrable evolution equation. The former organize the equations into compatible flows; the latter identify their variational generators and place the conserved quantities in a Poisson algebra. Establishing the connection between these descriptions is a central problem in the algebraic theory of integrable systems. Tu's trace identity provides a systematic solution for many matrix spectral problems: a stationary resolvent determines variational gradients, from which Hamiltonians can be recovered once an appropriate Poisson operator has been established \cite{Tu1989,TuMeng}. The discrete identity \cite{Tu1990} and the extension to two spatial variables \cite{TAH1991} show how the same idea can be adapted to shift operators and pseudodifferential residue traces. Invariant bilinear forms also permit extensions beyond settings in which the Killing form is nondegenerate \cite{GZ2005,MC2006}.

For Lie superalgebras, these questions involve both commuting and anticommuting fields in one spectral problem. The super-AKNS construction of G\"urses and O\u{g}uz \cite{GO1985}, the supersymmetric KP hierarchy of Manin and Radul \cite{MR1985}, and the super-Hamiltonian formalism \cite{Kupershmidt1985,LP1990,OP1991} established several foundations for this approach. In particular, Ma, He, and Qin \cite{MHQ2008} proved a supertrace identity and used it to construct super-Hamiltonian structures for the super-AKNS and super-Dirac hierarchies associated with $B(0,1)\simeq\mathfrak{osp}(1|2)$. More recent work treats multicomponent Hamiltonian hierarchies \cite{WZL2023} and nonisospectral super hierarchies \cite{LZ2021}. These results provide the immediate point of comparison for the present paper.

Color Lie algebras replace the single parity sign by a commutation factor $\omega$ on an abelian grading group $\Gamma$. The underlying theory goes back to Rittenberg and Wyler and to Scheunert \cite{RW1978a,RW1978b,Scheunert1979,Scheunert1983}. An element has a degree in $\Gamma$, and the interchange of two homogeneous elements depends on both degrees. For the frequently used dot-product factor on $\Z_2^2$, the bracket between two different odd colors is a commutator, whereas the bracket between a degree-$[11]$ element and either odd color is an anticommutator. For $\Z_3^2$, the interchange factors can be nonreal cube roots of unity. Consequently, a parity assignment by itself does not determine the bracket or the coefficient algebra.

This additional structure has become relevant to concrete differential equations. Color extensions of the super-Liouville equation and its induced super-Virasoro algebra have been constructed in \cite{Liouville}; positive and negative flows of a loop-extension hierarchy based on the ten-generator color extension of $\mathfrak{osp}(1|2)$ are studied in \cite{AFI2026}. Further color integrable hierarchies appear in \cite{YBRT2026}. The graded Casimirs, homogeneous invariant forms, and graded loop central extensions developed by Aizawa, Fujii, Segar, and Van der Jeugt \cite{AFSV2026} supply an algebraic foundation for asking a more specific question: how do these structures produce Hamiltonian hierarchies while retaining the full color grading?

There are three difficulties. First, a coefficient of degree $-\alpha$ must cross a generator of degree $\beta$ with the prescribed factor $\omega(\beta,-\alpha)$. Second, a homogeneous invariant form can pair sectors whose degrees add to a nonzero value; its invariance then includes an additional color factor. Third, the trace identity, locality of the resulting hierarchy, and the Jacobi identity of its Hamiltonian operator require different arguments. Nonisospectral deformations introduce a further inhomogeneous term and therefore require their own variational analysis. These issues motivate the element-based construction developed below.

\subsection{Contributions and mathematical significance}
We provide a new mathematical theoretical framework for studying integrable systems by developing the color zero curvature equation, the color Tu scheme, and a color version of Tu's trace identity.
The contribution of this paper is a construction that connects homogeneous invariant forms and loop cocycles to explicit color Hamiltonian hierarchies. Its main results can be summarized as follows.
\begin{enumerate}
\item We formulate the variational calculus in the neutral coefficient envelope of $(\g,\Gamma,\omega)$, and derive the continuous, residue, and discrete trace identities under explicit multiplier and normalization hypotheses. The proofs evaluate the color factors on homogeneous elements, without
introducing arrays of structure constants. Theorem~\ref{thm:homogeneousTrace}
also treats nonneutral variation directions and native graded charges,
where the factor $\omega(\sigma,-\mu)$ remains in the identity itself. The distinction between ordinary group gradings and color brackets is made precise in Section~\ref{sec:terminology}.
\item Starting from the homogeneous forms of \cite{AFSV2026}, we relate their twisted invariance to graded Casimirs and loop central cocycles. When the support degree $\mu$ has $\omega(\mu,\mu)=1$, a constant homogeneous unit gives a neutral Hamiltonian pairing, while the original conserved quantities retain their degree. This construction is essential for the queer example and explains how the two orthosymplectic forms lead to different Hamiltonian descriptions of the same flows.
\item Normalized dressing provides local stationary resolvents, commuting color Tu flows, and their Hamiltonians. It also determines the normalization exponent on central dressing branches when the leading element is isotropic. This addresses a case in which the quadratic-norm formula discussed in \cite{MHQ2008} is unavailable. A stationary connection describes the situation when several normalized branches are present. The quadratic-form identity and a Takiff extension further give an explicit Hamiltonian coupling.
\item We compute the $\Z_3^2$-graded extension of $\mathfrak{sl}(2)$ and the $\Z_2^2$-graded extensions of $\mathfrak q(n)$ and $\mathfrak{osp}(m|2n)$ from \cite{AFSV2026}. The calculations include general-rank equations, six- and eight-field systems, local Hamiltonian densities, and formal reduced Poisson pencils. An explicit four-field reduction recovers the super-AKNS equations of \cite{MHQ2008}, with the change of variables and time orientation stated in Section~\ref{sec:ospSuperReduction}.
\item For nonisospectral equations, we derive a variational defect formula and construct spectral-translation deformations with explicit nonautonomous Hamiltonians. Spectral dilation gives a complementary example in which zero curvature holds but the fixed first Poisson tensor is not preserved. This identifies the additional condition needed to pass from a nonisospectral Lax equation to a Hamiltonian evolution.
\end{enumerate}

The value of this construction is that each stage can be checked independently and then used in the next. The invariant form determines which color sectors can pair; the trace identity supplies the variational covectors; dressing supplies local commuting flows; and current-algebra reduction supplies the Poisson structure. The resulting examples make the nonzero support degrees and the mixed color signs visible in the equations themselves. They also provide a basis for studying reductions and conserved quantities that would be lost if all color degrees were replaced by a single parity.

These contributions build on the existing color Lax equations and
graded-Casimir theory cited above. On the neutral envelope the abstract
multiplier argument and polynomial projection are extensions of the
classical methods; their familiar scalar appearance is not a separate
novelty claim. The color-dependent content is made explicit in the
homogeneous identity \eqref{eq:homogeneousColorTrace}, the pairing and
covector rules, the recursive interaction factors, and the computed
Hamiltonian systems. The graded forms, Casimirs, and central extensions
themselves are established results of \cite{AFSV2026}; Section~\ref{sec:Casimir}
gives element proofs in the conventions needed here. No claim of a first
color trace method, or of classification of all color hierarchies, is made. We compare the results with the Lie-superalgebra case in Section~\ref{sec:supercompare}, including the hypotheses under which the classical super-Hamiltonian formulas are recovered.

\subsection{Organization and conventions}
Sections~\ref{sec:color} and \ref{sec:Casimir} establish the grading, variational, and invariant-form conventions. Sections~\ref{sec:colorZC}--\ref{sec:colorquadratic} develop color zero curvature, Gui-zhang Tu's trace identity, the color Tu scheme, and the quadratic-form identity. Hamiltonian reconstruction and its relation to super-integrable hierarchies are followed by the two-spatial-variable, lattice, and nonisospectral constructions in Sections Sections~\ref{sec:ham}--\ref{sec:supercompare}.

Sections~\ref{sec:pdo}--\ref{sec:noniso} extend the trace and zero-curvature formalism to two spatial variables, discrete lattices, and nonisospectral flows. 
Sections~\ref{sec:example} and~\ref{sec:gradedcharges} give a
four-sector color AKNS hierarchy and introduce insertion traces for
nonzero-degree conserved quantities. Sections~\ref{sec:slcolor}--
\ref{sec:ospcolor} compute hierarchies for the color extensions of
$\mathfrak{sl}(2)$, $\mathfrak q(n)$, and
$\mathfrak{osp}(m|2n)$. The orthosymplectic example includes a
super-AKNS reduction and a comparison of the two Poisson pencils
in common covector coordinates on the neutral extended slice.
Finally, Section~\ref{sec:allNoniso} constructs nonautonomous
Hamiltonians for spectral translation in the three families and
shows why spectral dilation is not Hamiltonian for the fixed first
Poisson operator.

All Laurent series are formal. Local functionals are taken modulo total derivatives or total differences, and analytical realizations require boundary conditions compatible with the integrations involved. Inverses such as $D_x^{-1}$ refer to a specified formal domain. We use \emph{Hamiltonian integrability} for a hierarchy with the stated Poisson structure and commuting Hamiltonians; functional independence and completeness of finite-dimensional reductions require a separate analysis. The term \emph{super-integrable} refers here to integrable systems with a Lie-superalgebra or supercommutative-field structure, rather than to the distinct notion of superintegrability in finite-dimensional mechanics.

\section{Gradings, commutation factors, and variational conventions}\label{sec:color}
\subsection{Commutation factors and color brackets}
Let $\Gamma$ be an abelian group. A commutation factor (also called a commutativity factor) is a map $\omega:\Gamma\times\Gamma\to\C^\times$ satisfying
\begin{align}
\omega(\alpha,\beta)\omega(\beta,\alpha)&=1,\label{eq:eps}\\
\omega(\alpha+\beta,\gamma)&=\omega(\alpha,\gamma)\omega(\beta,\gamma),&
\omega(\alpha,\beta+\gamma)&=\omega(\alpha,\beta)\omega(\alpha,\gamma).
\end{align}
A color Lie algebra $\g=\bigoplus_{\alpha}\g_\alpha$ has a degree-zero bracket with
\begin{align}
[X,Y]&=-\omega(\alpha,\beta)[Y,X],\\
[X,[Y,Z]]&=[[X,Y],Z]+\omega(\alpha,\beta)[Y,[X,Z]],\label{eq:jacobi}
\end{align}
for $X\in\g_\alpha$, $Y\in\g_\beta$. The field has characteristic zero. In an associative realization the bracket is $[X,Y]_\omega=XY-\omega(\alpha,\beta)YX$. We use the subscript when it helps distinguish this bracket from an ordinary superbracket.

\subsection{Terminology: ordinary gradings, superalgebras, and color algebras}\label{sec:terminology}
A group grading and a rule for interchanging homogeneous elements are different pieces of data. The terminology is not uniform across algebra and mathematical physics, so we make the following distinctions.

An \emph{ordinary $\Gamma$-graded Lie algebra} is an ordinary Lie algebra with a decomposition $\g=\bigoplus_{\alpha\in\Gamma}\g_\alpha$ satisfying
\begin{equation}
[\g_\alpha,\g_\beta]\subseteq\g_{\alpha+\beta},\qquad
[X,Y]=-[Y,X].
\end{equation}
The grading records where the bracket takes its values; it does not change antisymmetry or the ordinary Jacobi identity. In the color formalism this corresponds to $\omega\equiv1$.

An \emph{ordinary Lie superalgebra} has a parity decomposition $\g=\g_{\bar0}\oplus\g_{\bar1}$ and the sign rule
\begin{equation}\label{eq:ordinarySuperSign}
[X,Y]_{\rm s}=-(-1)^{\pi(X)\pi(Y)}[Y,X]_{\rm s},\qquad
[X,[Y,Z]_{\rm s}]_{\rm s}
 =[[X,Y]_{\rm s},Z]_{\rm s}
  +(-1)^{\pi(X)\pi(Y)}[Y,[X,Z]_{\rm s}]_{\rm s}.
\end{equation}
Here $\pi(X)\in\Z_2$ is parity \cite{Kac1977}. A compatible $\Gamma$-grading can refine this parity: if a homomorphism $\pi:\Gamma\to\Z_2$ is specified and $\g_\alpha\subseteq\g_{\overline{\pi(\alpha)}}$, then the color factor is
\begin{equation}\label{eq:parityFactor}
\omega_{\rm s}(\alpha,\beta)=(-1)^{\pi(\alpha)\pi(\beta)}.
\end{equation}
An additional grading need not refine parity in this way. If a $\Gamma$-homogeneous component contains both parities, one must keep the simultaneous $\Gamma\times\Z_2$ degrees. The phrase ``$\Z_2^n$-graded Lie superalgebra'' therefore needs a convention for both the grading and the bracket.

In the color-algebra literature, ``$\Z_2^n$-graded Lie superalgebra'' frequently means the color algebra with
\begin{equation}\label{eq:dotFactor}
\omega_{\rm dot}(\alpha,\beta)=(-1)^{\alpha\cdot\beta},\qquad
\alpha\cdot\beta=\sum_{j=1}^n\alpha_j\beta_j\pmod2.
\end{equation}
For $n>1$ this is generally different from \eqref{eq:parityFactor} with $\pi(\alpha)=\sum_j\alpha_j$. This usage occurs in constructions of color superalgebras \cite{Aizawa2018} and in orthosymplectic color algebras \cite{SV2024}. In particular, the word ``superalgebra'' in this terminology does not imply the ordinary super sign rule.

There is a second terminological distinction already for $\Gamma=\Z_2^2$. Following Rittenberg and Wyler, the phrase ``$\Z_2^2$-graded Lie algebra'' is also used for the color factor
\begin{equation}\label{eq:alternatingFactor}
\omega_{\rm alt}(\alpha,\beta)
 =(-1)^{\alpha_1\beta_2-\alpha_2\beta_1}.
\end{equation}
All self-signs are $+1$, but different nonzero sectors can have factor $-1$. Such an algebra need not be an ordinary Lie algebra carrying a group grading. This convention is explicitly distinguished from the dot-product convention in \cite{RW1978b,SV2023}. For larger $n$, the symbol $\Z_2^n$ by itself likewise does not specify a unique commutation factor.

The expressions \emph{Lie color algebra}, \emph{color Lie algebra}, \emph{Lie colour algebra}, and \emph{coloured Lie algebra} usually refer to the same general structure $(\g,\Gamma,\omega)$, with differences of spelling or word order. The expression \emph{graded colour Lie superalgebra}, used for example in \cite{Ryan2025}, can emphasize a particular sign-valued color grading. It does not introduce a new set of axioms solely by its name. We use \emph{color Lie algebra} throughout, and specify $\Gamma$ and $\omega$ whenever a particular algebra is chosen.

\subsection{Self-sign, ordinary parity, and cocycle changes}
\begin{proposition}[Parity records only the diagonal of the factor]\label{prop:colorParity}
There is a homomorphism $\pi_\omega:\Gamma\to\Z_2$ defined by
\begin{equation}
(-1)^{\pi_\omega(\alpha)}=\omega(\alpha,\alpha).
\end{equation}
In general $\omega(\alpha,\beta)$ is not determined by $\pi_\omega(\alpha)$ and $\pi_\omega(\beta)$.
\end{proposition}
\begin{proof}
Equation \eqref{eq:eps} with $\alpha=\beta$ gives $\omega(\alpha,\alpha)^2=1$. Bimultiplicativity gives
\begin{align*}
\omega(\alpha+\beta,\alpha+\beta)
 &=\omega(\alpha,\alpha)\omega(\alpha,\beta)
   \omega(\beta,\alpha)\omega(\beta,\beta)\\
 &=\omega(\alpha,\alpha)\omega(\beta,\beta).
\end{align*}
Thus $\pi_\omega$ is additive. For the dot-product factor on $\Z_2^2$, take $\alpha=[10]$ and $\beta=[01]$. Both have parity one, but $\omega(\alpha,\beta)=1$, whereas $(-1)^{\pi_\omega(\alpha)\pi_\omega(\beta)}=-1$. This proves the second assertion.
\end{proof}

The difference can be seen directly on elements. Let $X\in\g_{[10]}$, $Y\in\g_{[01]}$, and $Z\in\g_{[11]}$. With the dot-product factor,
\begin{equation}\label{eq:mixedColorBrackets}
[X,Y]_\omega=XY-YX,\qquad
[X,Z]_\omega=XZ+ZX,\qquad
[Y,Z]_\omega=YZ+ZY.
\end{equation}
Ordinary super parity would instead use an anticommutator for $X,Y$ and commutators for $X,Z$ and $Y,Z$. The self-sign of $Z$ is even, but its degree is nonzero. For example, an $\omega$-commutative coefficient $z$ of degree $[11]$ is not forced to have $z^2=0$, although it anticommutes with coefficients of degree $[10]$ and $[01]$. These distinctions persist after the fields are differentiated.

For the $\mathfrak{sl}(2)$ extension considered later, $\Gamma=\Z_3^2$ and
\begin{equation}\label{eq:phaseFactorIntro}
\omega(\alpha,\beta)=\zeta^{\alpha_1\beta_2-\alpha_2\beta_1},
\qquad \zeta^3=1,\quad\zeta\ne1.
\end{equation}
Every self-sign is positive and $\pi_\omega=0$, yet $\omega$ is nontrivial. In particular, brackets involving factors $\zeta$ or $\zeta^2$ cannot be described by a boson--fermion sign alone.

The relationship with ordinary superalgebras is nevertheless precise after a change of multiplication. Let $\chi:\Gamma\times\Gamma\to\C^\times$ be a normalized two-cocycle:
\begin{equation}\label{eq:colorTwistCocycle}
\chi(\alpha,\beta)\chi(\alpha+\beta,\gamma)
 =\chi(\beta,\gamma)\chi(\alpha,\beta+\gamma),\qquad
\chi(0,\alpha)=\chi(\alpha,0)=1.
\end{equation}
Define, on homogeneous elements,
\begin{equation}\label{eq:colorTwist}
[X,Y]^\chi=\chi(\alpha,\beta)[X,Y]_\omega,
\qquad
\omega^\chi(\alpha,\beta)
 =\omega(\alpha,\beta)\frac{\chi(\alpha,\beta)}{\chi(\beta,\alpha)}.
\end{equation}
The ratio in \eqref{eq:colorTwist} is a bicharacter for an abelian group: substituting \eqref{eq:colorTwistCocycle} into the ratio with argument $\alpha+\beta$ gives the product of the ratios with arguments $\alpha$ and $\beta$, and the other argument follows in the same way. Thus $\omega^\chi$ is again a commutation factor. Antisymmetry follows directly from \eqref{eq:colorTwist}. For Jacobi, the coefficient of the first nested bracket is
\begin{equation*}
\chi(\beta,\gamma)\chi(\alpha,\beta+\gamma)
 =\chi(\alpha,\beta)\chi(\alpha+\beta,\gamma),
\end{equation*}
and the coefficient of the second nested bracket is
\begin{equation*}
\omega^\chi(\alpha,\beta)\chi(\alpha,\gamma)\chi(\beta,\alpha+\gamma)
 =\omega(\alpha,\beta)\chi(\alpha,\beta)\chi(\alpha+\beta,\gamma).
\end{equation*}
The original element Jacobi identity therefore proves the twisted one.

Over $\C$, Scheunert's theorem gives such a twist to the parity factor for finitely generated abelian grading groups; Pop treats the more general abelian case \cite{Scheunert1979,Pop1997}. For $\omega_{\rm dot}$ on $\Z_2^2$, the explicit choice $\chi(\alpha,\beta)=(-1)^{\alpha_1\beta_2}$ gives
\begin{equation}
\omega^\chi(\alpha,\beta)=(-1)^{(\alpha_1+\alpha_2)(\beta_1+\beta_2)}.
\end{equation}
This is a change of the bracket, not just a relabeling of its degrees. Transporting a hierarchy through it also requires the corresponding changes in the coefficient products, representations, and pairings. We keep the original color multiplication in the calculations below, so that the given spectral problems and homogeneous conserved quantities remain explicit.

\subsection{The braided coefficient envelope}

Let $\A$ be an $\omega$-commutative differential algebra:
\begin{equation}
ab=\omega(|a|,|b|)ba,\qquad |D_x|=|D_y|=|\lambda|=0.
\end{equation}
The tensor product uses the braiding determined by $\omega$. In an associative realization its multiplication is
\begin{equation}\label{eq:braided}
(a\otimes X)(b\otimes Y)=\omega(|X|,|b|)ab\otimes XY.
\end{equation}
Its induced bracket is
\begin{equation}\label{eq:envelope}
[a\otimes X,b\otimes Y]=\omega(|X|,|b|)ab\otimes[X,Y].
\end{equation}
Indeed, in the reverse product one uses $ba=\omega(|b|,|a|)ab$; the remaining factor is exactly $\omega(|X|,|Y|)$ multiplying $YX$.

We use the degree-zero envelope
\begin{equation}
\B=(\A\otimes\g)_0,\qquad
U=U_0(\lambda)+Q,\qquad Q\in\B.
\end{equation}
The bracket of neutral elements is antisymmetric in the ordinary sense, but the coefficient crossings remain colored. For homogeneous $X\in\g_\alpha$, $Y\in\g_\beta$ and coefficients $u\in\A_{-\alpha}$, $v\in\A_{-\beta}$, one calculates $[uX,vY]$ directly by \eqref{eq:envelope}. All element proofs and concrete field calculations below use this rule.

\subsection{Invariant forms and color traces}
First consider a nondegenerate degree-zero invariant form $B$ on $\g$; the nonzero-degree forms essential for the queer and orthosymplectic examples are treated in Section~\ref{sec:Casimir}:
\begin{align}
B(\g_\alpha,\g_\beta)&=0\quad(\alpha+\beta\ne0),\\
B(X,Y)&=\omega(\alpha,\beta)B(Y,X),\\
B([X,Y],Z)&=B(X,[Y,Z]).\label{eq:Binv}
\end{align}
Extend it by
\begin{equation}\label{eq:Bextend}
B_\A(aX,bY)=\omega(|X|,|b|)abB(X,Y).
\end{equation}
On $\B$ this extension is symmetric and invariant. For example, swapping $aX$ and $bY$ introduces three factors, from \eqref{eq:Bextend}, the coefficient swap, and the symmetry of $B$; using $|a|=-|X|$, $|b|=-|Y|$ and \eqref{eq:eps}, their product is the original factor. The invariance follows similarly from \eqref{eq:Binv}. Below $B$ denotes the extended form as well.

For a graded vector space $M=\bigoplus M_\alpha$, put $p(\alpha)=\omega(\alpha,\alpha)\in\{1,-1\}$ and
\begin{equation}
\ctr X=\sum_\alpha p(\alpha)\Tr(X|_{M_\alpha}),
\end{equation}
where only diagonal blocks contribute. Notice that $p(\alpha+\beta)=p(\alpha)p(\beta)$.
\begin{lemma}\label{lem:trace}
For homogeneous endomorphisms $X,Y$,
\begin{equation}
\ctr(XY)=\omega(|X|,|Y|)\ctr(YX).
\end{equation}
Consequently $B(X,Y)=\ctr(\rho(X)\rho(Y))$ is invariant and color symmetric. It may be degenerate on a chosen subalgebra.
\end{lemma}
\begin{proof}
If $|X|+|Y|\ne0$, both traces vanish. Otherwise $|Y|=-|X|$ and the contributions of $XY$ and $YX$ on shifted blocks have weight ratio $p(|X|)=\omega(|X|,-|X|)$. Ordinary trace cyclicity on the rectangular blocks proves the formula. For invariance,
\begin{align*}
\ctr([X,Y]Z)
&=\ctr(XYZ)-\omega(|X|,|Y|)\ctr(YXZ)\\
&=\ctr(XYZ)-\omega(|Y|,|Z|)\ctr(XZY)
=\ctr(X[Y,Z]),
\end{align*}
whenever the total degree is zero; otherwise every term vanishes.
\end{proof}
We write $T$ for the extension of $\ctr$ to the coefficient envelope. Thus $T(PQ)=T(QP)$ for neutral $P,Q$, with multiplication always understood as \eqref{eq:braided}. An ordinary matrix trace of ungraded coefficient matrices cannot be substituted for $T$ without checking the realization.

\subsection{Left variations and adjoints}
We define left partial derivatives by placing the variation on the left:
\begin{equation}
\delta f=\sum_{i,k}(\delta u_i^{(k)})\,
\frac{\partial^L f}{\partial u_i^{(k)}},\qquad
\frac{\delta^L F}{\delta u_i}=\sum_{k\ge0}(-D_x)^k
\frac{\partial^L f}{\partial u_i^{(k)}},\quad F=\int f\,\dd x.
\end{equation}
For two spatial variables replace $(-D_x)^k$ by $(-D_x)^k(-D_y)^\ell$. For shifts $u_{i,j}=E^j u_i$,
\begin{equation}\label{eq:eulerdiscrete}
\frac{\delta^L}{\delta u_i}\sum_n f(n)=\sum_j E^{-j}
\frac{\partial^L f}{\partial u_{i,j}}.
\end{equation}
Even variations commute with differentiation and preserve field degrees. Their components still obey the color commutation rules. This is the element form of the graded variational convention used in super-Hamiltonian calculus \cite{Kupershmidt1985,LP1990}; the conversion between left and right covectors is given in \eqref{eq:leftRightComparison}.

For matrix-valued variations we use the coordinate-free convention
\begin{equation}
\delta F=\int B(\nabla F,\delta U)\,\dd x.
\end{equation}
If $U=U(u,u_x,\ldots;\lambda)$, define $U_*$ and its variational pullback $U_*^\dagger$ by
\begin{equation}\label{eq:pullback}
\delta U=U_*[\delta u],\qquad
\int B(Z,U_*[\delta u])=\int\sum_i(\delta u_i)(U_*^\dagger Z)_i.
\end{equation}
This definition includes every coefficient-order sign. Adjoint identities needed below are
\begin{equation}\label{eq:adjoints}
D_x^\dagger=-D_x,\qquad E^\dagger=E^{-1},\qquad
(\ad_U)^\dagger=-\ad_U\quad (|U|=0).
\end{equation}
For example, $B([U,X],Y)=-B(X,[U,Y])$ follows from symmetry and invariance.

\section{Graded Casimir theory and the loop algebra}\label{sec:Casimir}
\subsection{Homogeneous elements and the four color sectors}
We use the commutation factor $\omega$ and homogeneous-form conventions of Aizawa, Fujii, Segar, and Van der Jeugt \cite{AFSV2026}, within the color-algebra framework of \cite{Scheunert1979,Scheunert1983}. For $\Gamma=\Z_2^2$,
\begin{equation}\label{eq:fourspaces}
\g=\bigoplus_{\hat a\in\Z_2^2}\g_{\hat a}
 =\g_{[00]}\oplus\g_{[10]}\oplus\g_{[01]}\oplus\g_{[11]},\qquad
[\g_{\hat a},\g_{\hat b}]_\omega\subseteq\g_{\hat a+\hat b}.
\end{equation}
The hat denotes a pair. For
$\omega(\hat a,\hat b)=(-1)^{a_1b_1+a_2b_2}$, the complete table is
\begin{equation}\label{eq:omegaTable}
\begin{array}{c|rrrr}
\omega&[00]&[10]&[01]&[11]\\\hline
{[00]}&1&1&1&1\\
{[10]}&1&-1&1&-1\\
{[01]}&1&1&-1&-1\\
{[11]}&1&-1&-1&1
\end{array}
\end{equation}
Thus the bracket is symmetric within each of the $[10]$ and $[01]$ sectors, antisymmetric between those two sectors, and symmetric between either of them and the $[11]$ sector. In an associative realization these cases correspond, respectively, to anticommutators, commutators, and anticommutators. A parity assignment $a_1+a_2$ alone loses this information; see \eqref{eq:mixedColorBrackets}.

Throughout the proofs we take homogeneous elements and coefficients with
\begin{equation}\label{eq:standingdegrees}
X\in\g_\alpha,\quad u\in\A_{-\alpha},\quad |uX|=0,
\qquad |D_x|=|\partial_t|=|\lambda|=0.
\end{equation}
For $Y\in\g_\beta$ and $v\in\A_{-\beta}$, all color signs are contained in the direct rule
\begin{equation}\label{eq:elementbracket}
[uX,vY]=\omega(\alpha,-\beta)uv[X,Y]_\omega.
\end{equation}
One computes the bracket of the actual elements $X,Y$, and then moves their coefficients using this rule. It applies by bilinearity to arbitrary neutral potentials. An unmarked bracket between neutral elements always has this meaning.

\subsection{Homogeneous forms and their direct invariance identities}
Let $\rho:\g\to\End(V)$ be a graded representation. A homogeneous commutant $M^{-\mu}$ satisfies
\begin{equation}
|M^{-\mu}|=-\mu,\qquad
M^{-\mu}\rho(X)=\omega(-\mu,\alpha)\rho(X)M^{-\mu}
\quad(X\in\g_\alpha).
\end{equation}
Following \cite{AFSV2026}, define the form of support degree $\mu$ by
\begin{equation}\label{eq:etaMu}
\eta^\mu(X,Y)=\ctr\bigl(\rho(X)M^{-\mu}\rho(Y)\bigr).
\end{equation}
A constant normalization of this form is allowed.

\begin{proposition}[Homogeneous invariant forms, \cite{AFSV2026}]\label{prop:etaMu}
For $X\in\g_\alpha$, $Y\in\g_\beta$ and $Z\in\g_\gamma$,
\begin{align}
\eta^\mu(X,Y)&=0\quad\text{unless }\alpha+\beta=\mu,\label{eq:etaSupport}\\
\eta^\mu(Y,X)&=\omega(\mu,\mu)\omega(\alpha,\beta)\eta^\mu(X,Y),\label{eq:etaSym}\\
\eta^\mu([X,Y]_\omega,Z)
 &=\omega(\mu,\beta)\eta^\mu(X,[Y,Z]_\omega).\label{eq:etaInv}
\end{align}
Consequently,
\begin{equation}\label{eq:etaAdjoint}
\eta^\mu([X,Y]_\omega,Z)
 =-\omega(\alpha,\beta)\omega(\mu,\alpha)
 \eta^\mu(Y,[X,Z]_\omega).
\end{equation}
\end{proposition}
\begin{proof}
The trace argument has degree $\alpha-\mu+\beta$, proving \eqref{eq:etaSupport}. Put $A=\rho(X)$, $B=\rho(Y)$, $C=\rho(Z)$ and $M=M^{-\mu}$. Moving homogeneous elements through the color trace gives
\begin{align*}
\ctr(BMA)
 &=\omega(\beta,\alpha-\mu)\ctr(MAB)\\
 &=\omega(\beta,\alpha-\mu)\omega(-\mu,\alpha)\ctr(AMB).
\end{align*}
On $\alpha+\beta=\mu$, the factor is
$\omega(\mu,\mu)\omega(\alpha,\beta)$. For invariance, expand the bracket itself:
\begin{align*}
\ctr([A,B]_\omega MC)
 &=\ctr(ABMC)-\omega(\alpha,\beta)\ctr(BAMC)\\
 &=\omega(\mu,\beta)\ctr(AMBC)
 -\omega(\alpha,\beta)\omega(\beta,\alpha-\mu+\gamma)\ctr(AMCB)\\
 &=\omega(\mu,\beta)\ctr\bigl(AM(BC-\omega(\beta,\gamma)CB)\bigr).
\end{align*}
This proves \eqref{eq:etaInv}. Finally apply it to $Y,X,Z$ and use
$[X,Y]_\omega=-\omega(\alpha,\beta)[Y,X]_\omega$; the result is \eqref{eq:etaAdjoint}.
\end{proof}
These are the element versions of Proposition~3.3 of \cite{AFSV2026}
and are the quadratic-form conditions used below. In particular, the factor $\omega(\mu,\beta)$ cannot be omitted for a nonzero support degree.

\subsection{A direct proof of graded centrality}
Assume in this subsection that $\g$ is finite dimensional and $\eta^\mu$ is nondegenerate. For $Z\in\g$ define contraction on a simple tensor by
\begin{equation}
\iota_Z(Y\otimes T)=\eta^\mu(Z,Y)T.
\end{equation}
There is a unique tensor $\Omega_\mu\in\g\otimes\g$ such that
\begin{equation}\label{eq:inverseFormTensor}
\iota_Z\Omega_\mu=Z\qquad\text{for every }Z\in\g.
\end{equation}
Indeed nondegeneracy identifies these tensors with linear maps $\g\to\g$; $\Omega_\mu$ is the tensor corresponding to the identity map. The support condition implies $|\Omega_\mu|=\mu$. Thus the inverse pairing is represented intrinsically by a tensor. Let $\operatorname{mult}:\g\otimes\g\to U(\g)$ be multiplication.

\begin{theorem}[Graded quadratic Casimir, \cite{AFSV2026}]\label{thm:gradedCasimir}
The element
\begin{equation}\label{eq:gradedCasimir}
C_\mu=\operatorname{mult}(\Omega_\mu)\in U(\g)_\mu
\end{equation}
satisfies $[X,C_\mu]_\omega=0$ for every homogeneous $X$. Equivalently,
$C_\mu X=\omega(\mu,|X|)XC_\mu$.
\end{theorem}
\begin{proof}
For homogeneous $X,Y,T$, act on a simple tensor by
\begin{equation}
X\cdot(Y\otimes T)
 =[X,Y]_\omega\otimes T
 +\omega(|X|,|Y|)Y\otimes[X,T]_\omega.
\end{equation}
Fix homogeneous $X,Z$. The invariance identity, applied to $Z,X,Y$, gives
\begin{equation}
\eta^\mu(Z,[X,Y]_\omega)
 =\omega(|X|,\mu)\eta^\mu([Z,X]_\omega,Y).
\end{equation}
In the other tensor term, a nonzero contraction with $Z$ requires
$|Y|=\mu-|Z|$. Hence \eqref{eq:inverseFormTensor} yields
\begin{align}
\iota_Z(X\cdot\Omega_\mu)
 &=\omega(|X|,\mu)[Z,X]_\omega
 +\omega(|X|,\mu-|Z|)[X,Z]_\omega\\
 &=\bigl(-\omega(|X|,\mu)\omega(|Z|,|X|)
       +\omega(|X|,\mu-|Z|)\bigr)[X,Z]_\omega=0.
\end{align}
The last cancellation is the bicharacter identity. The contractions $\iota_Z$ separate tensors, so $X\cdot\Omega_\mu=0$. Finally the direct product rule in $U(\g)$ is
\begin{equation}
[X,YT]_\omega=[X,Y]_\omega T
 +\omega(|X|,|Y|)Y[X,T]_\omega.
\end{equation}
Therefore
$[X,C_\mu]_\omega=\operatorname{mult}(X\cdot\Omega_\mu)=0$.
\end{proof}
This is the invariant-tensor form of Theorem~3.4 of \cite{AFSV2026}.
The degree of the Casimir is retained: for $\mu\ne0$, graded centrality
need not be ordinary centrality.

\subsection{Loop extension and the graded central cocycle}
The color and Laurent degrees are independent:
\begin{equation}\label{eq:loopbigrading}
L(\g)=\bigoplus_{\alpha\in\Gamma}\bigoplus_{m\in\Z}\g_\alpha\lambda^m,
\qquad |X\lambda^m|_\Gamma=|X|,
\qquad \deg_{\rm loop}(X\lambda^m)=m.
\end{equation}
For homogeneous $X\in\g_\alpha$, $Y\in\g_\beta$, define
\begin{equation}\label{eq:centralPairing}
b^\mu(X,Y)=\omega(\alpha,\mu)\eta^\mu(X,Y).
\end{equation}
The element identities above give
\begin{equation}\label{eq:centralPairingIdentities}
b^\mu(X,Y)=\omega(\alpha,\beta)b^\mu(Y,X),\qquad
b^\mu([X,Y]_\omega,Z)=b^\mu(X,[Y,Z]_\omega).
\end{equation}
For the second identity, the two factors
$\omega(\beta,\mu)$ and $\omega(\mu,\beta)$ cancel directly. The first follows from \eqref{eq:etaSym} and $\alpha+\beta=\mu$ whenever the pairing is nonzero.

\begin{theorem}[Graded loop central extension, \cite{AFSV2026}]\label{thm:loopcentral}
Adjoin graded central elements $c_\mu$ of degree $\mu$. The bracket
\begin{align}\label{eq:centralLoop}
[X\lambda^m,Y\lambda^n]_\omega
={}&[X,Y]_\omega\lambda^{m+n}\notag\\
&+m\delta_{m+n,0}\sum_\mu
 \omega(|X|,\mu)\eta^\mu(X,Y)c_\mu
\end{align}
defines a color Lie algebra. Its spectral derivation
$d=\lambda\partial_\lambda$ has color degree zero and obeys
$[d,X\lambda^m]=mX\lambda^m$, $[d,c_\mu]=0$.
\end{theorem}
\begin{proof}
The support condition makes every nonzero central term have degree $|X|+|Y|$. Color skew-symmetry follows from the first identity in \eqref{eq:centralPairingIdentities} and $n=-m$ on the support of the Laurent delta. It remains to check Jacobi for one central degree $\mu$; linearity then proves it for their sum.

Take $X\in\g_\alpha$, $Y\in\g_\beta$, $Z\in\g_\gamma$ and $m+n+\ell=0$. The coefficient of $c_\mu$ in the left side of the color Jacobi identity is
$m\,b^\mu(X,[Y,Z]_\omega)$. The right side is
\begin{align*}
&(m+n)b^\mu([X,Y]_\omega,Z)
 +n\omega(\alpha,\beta)b^\mu(Y,[X,Z]_\omega)\\
&\quad=(m+n)b^\mu([X,Y]_\omega,Z)
 +n\omega(\alpha,\beta)b^\mu([Y,X]_\omega,Z)\\
&\quad=(m+n-n)b^\mu([X,Y]_\omega,Z)
 =m\,b^\mu(X,[Y,Z]_\omega).
\end{align*}
Here only the two direct element identities \eqref{eq:centralPairingIdentities} and color skew-symmetry were used. The derivation statement follows by adding Laurent exponents.
\end{proof}
The loop cocycle is equivalently
$\res_\lambda b^\mu(\partial_\lambda X(\lambda),Y(\lambda))\dd\lambda$.
It is distinct from the spatial current cocycle $\int B(X,D_xY)\dd x$: they differentiate different variables. The Lax equations below use the centerless loop algebra, while the current cocycle enters their Poisson operators.

\subsection{From a homogeneous form to a neutral Hamiltonian pairing}
For a neutral represented element $P$, set
\begin{equation}\label{eq:tauMu}
\tau_\mu(P)=T\bigl((1\otimes M^{-\mu})P\bigr),
\qquad |\tau_\mu(P)|=-\mu.
\end{equation}
The commutant commutes with a neutral element $uX$: crossing $u$ produces
$\omega(-\mu,-|X|)$ and crossing $X$ produces $\omega(-\mu,|X|)$, whose product is one. Thus
$\tau_\mu(PQ)=\tau_\mu(QP)$ for neutral $P,Q$.

For neutral Hamiltonians assume $\omega(\mu,\mu)=1$ and adjoin an invertible constant
\begin{equation}\label{eq:Kleinunit}
|\kappa_\mu|=\mu,\qquad D_x\kappa_\mu=0,\qquad
\kappa_\mu u=\omega(\mu,|u|)u\kappa_\mu.
\end{equation}
For finite-order $\mu$, one may impose $\kappa_\mu^N=1$ when $N\mu=0$. This explicitly extends the coefficient algebra. If $\omega(\mu,\mu)=-1$, an invertible such constant cannot exist because its square would vanish; this construction does not cover that case.

\begin{theorem}[Neutralization of an even homogeneous form]\label{thm:neutralize}
Under \eqref{eq:Kleinunit}, let
\begin{equation}\label{eq:Bkappa}
C^{(\mu)}=\kappa_\mu\otimes M^{-\mu},\qquad
B_{\kappa,\mu}(P,Q)=T(C^{(\mu)}PQ)=\kappa_\mu\tau_\mu(PQ).
\end{equation}
On neutral elements this pairing is symmetric and invariant. If $\eta^\mu$ is nondegenerate, its extension identifies the formal graded coefficient module with its dual. For $X\in\g_\alpha$, $Y\in\g_\beta$, $u\in\A_{-\alpha}$ and $v\in\A_{-\beta}$, the direct formula is
\begin{equation}\label{eq:BkappaElements}
B_{\kappa,\mu}(uX,vY)
 =\omega(\alpha,-\beta)\omega(\mu,\beta)
 \kappa_\mu uv\,\eta^\mu(X,Y).
\end{equation}
All subsequent neutral trace and Hamiltonian identities may use this pairing.
\end{theorem}
\begin{proof}
$C^{(\mu)}$ is neutral and commutes with neutral represented elements. Color cyclicity therefore gives
\begin{align*}
T(C^{(\mu)}PQ)&=T(C^{(\mu)}QP),\\
T(C^{(\mu)}[P,Q]R)&=T(C^{(\mu)}P[Q,R]).
\end{align*}
These are symmetry and invariance. To compute the pairing on the stated elements, first perform the coefficient crossings:
\begin{align*}
B_{\kappa,\mu}(uX,vY)
&=\omega(-\mu,-\alpha)\omega(\alpha-\mu,-\beta)
 \kappa_\mu uv\,\ctr(M^{-\mu}\rho(X)\rho(Y))\\
&=\omega(-\mu,-\alpha)\omega(\alpha-\mu,-\beta)\omega(-\mu,\alpha)
 \kappa_\mu uv\,\eta^\mu(X,Y)\\
&=\omega(\alpha,-\beta)\omega(\mu,\beta)
 \kappa_\mu uv\,\eta^\mu(X,Y).
\end{align*}
Nondegeneracy of $\eta^\mu$ makes contraction an isomorphism to the appropriately graded dual. Extension of scalars, the invertible color crossings, and multiplication by the unit $\kappa_\mu$ preserve that isomorphism. This proves the asserted formal dual identification; variations are taken in an independent graded extension of the coefficient algebra.
\end{proof}
The ordered variation rule is particularly simple. For a neutral element $uX$ and a variation $(\delta v)Y$, \eqref{eq:BkappaElements} gives
\begin{align}\label{eq:elementCovector}
B_{\kappa,\mu}(uX,(\delta v)Y)
 &=\omega(\alpha,-\beta)\omega(\mu,\beta)
 \kappa_\mu u(\delta v)\eta^\mu(X,Y)\notag\\
 &=(\delta v)\kappa_\mu u\,\eta^\mu(X,Y).
\end{align}
Indeed crossing $u$ with $\delta v$ cancels $\omega(\alpha,-\beta)$, and crossing $\kappa_\mu$ with $\delta v$ cancels $\omega(\mu,\beta)$.

Accordingly the Hamiltonian gradient and first operator are defined on elements by
\begin{equation}\label{eq:elementHamiltonian}
\delta F=\int B_{\kappa,\mu}(\nabla F,\delta Q)\dd x,
\qquad J_1(Z)=[H,Z],\qquad Q_t=[H,\nabla F],\quad |H|=0.
\end{equation}
The scalar field equations follow from \eqref{eq:elementCovector}, without an indexed inverse pairing. The order of $\kappa_\mu$ remains fixed by that rule.

The homogeneous Tu identity is
\begin{equation}\label{eq:homogeneousTu}
\delta\int\tau_\mu(WU_\lambda)\dd x
 =\left(\partial_\lambda+\frac\gamma\lambda\right)
 \int\tau_\mu(W\delta U)\dd x,
\end{equation}
for a degree-zero variation, under the multiplier and normalization
hypotheses of Theorem~\ref{thm:continuous}. Both sides have degree
$-\mu$. Its direct proof is the cyclicity and integration-by-parts
argument of that theorem with $\tau_\mu$ in place of the neutral trace.
For a variation of nonzero degree the additional factor is given and
proved in Theorem~\ref{thm:homogeneousTrace}. Multiplication by $\kappa_\mu$ gives the neutral Hamiltonian identity. One may also keep the native nonzero-degree conserved quantities without making that multiplication.

\section{Color zero-curvature equations}\label{sec:colorZC}
\subsection{Homogeneous connections and the full color curvature}
The neutral envelope gives the counterpart of the even-time super zero-curvature formulation in \cite{GO1985,MHQ2008}. A color connection can also have homogeneous directions, as in the color Liouville construction \cite{Liouville}; in that setting the derivations themselves carry degrees. Let $D_a,D_b$ be derivations of degrees $a,b\in\Gamma$ satisfying
\begin{equation}
D_a(fg)=(D_af)g+\omega(a,|f|)fD_ag,\qquad
D_aD_b=\omega(a,b)D_bD_a.
\end{equation}
Let $A_a,A_b$ be homogeneous multiplication operators of degrees $a,b$. Put $\nabla_a=D_a-A_a$ and use the color operator commutator throughout this subsection. Direct expansion gives
\begin{align}
[\nabla_a,\nabla_b]_\omega&=-F_{ab},\\
F_{ab}&=D_aA_b-\omega(a,b)D_bA_a-[A_a,A_b]_\omega.\label{eq:fullcurvature}
\end{align}
Here the right-hand side of the first equation means multiplication by $-F_{ab}$. The two terms in which a derivative acts on the wavefunction cancel by the graded Leibniz rule. In particular,
\begin{equation}
F_{ab}=-\omega(a,b)F_{ba}.
\end{equation}
If $a=b$ and $\omega(a,a)=-1$, flatness is not an antisymmetry tautology: it imposes $2D_aA_a-[A_a,A_a]_\omega=0$ when $[D_a,D_a]_\omega=0$.

\begin{proposition}[Color Bianchi identity and gauge covariance]\label{prop:colorBianchi}
The curvature satisfies
\begin{align}
0={}&\omega(c,a)\bigl(D_aF_{bc}-[A_a,F_{bc}]_\omega\bigr)\notag\\
&+\omega(a,b)\bigl(D_bF_{ca}-[A_b,F_{ca}]_\omega\bigr)\notag\\
&+\omega(b,c)\bigl(D_cF_{ab}-[A_c,F_{ab}]_\omega\bigr).\label{eq:Bianchi}
\end{align}
For a neutral invertible gauge $g$,
\begin{equation}
A_a^g=(D_ag)g^{-1}+gA_ag^{-1},\qquad
F_{ab}^g=gF_{ab}g^{-1}.\label{eq:gaugecurv}
\end{equation}
\end{proposition}
\begin{proof}
Apply the color Jacobi identity to $\nabla_a,\nabla_b,\nabla_c$. Since
\begin{equation}
[\nabla_a,F_{bc}]_\omega=D_aF_{bc}-[A_a,F_{bc}]_\omega,
\end{equation}
substitution of \eqref{eq:fullcurvature} gives \eqref{eq:Bianchi}, including its three prefactors. Neutrality of $g$ gives $g\nabla_ag^{-1}=D_a-A_a^g$. Taking color commutators proves the curvature transformation law.
\end{proof}
When a direction has nonzero color degree, its coefficient and its derivation must have the same degree. Assigning a nonzero degree to a potential while retaining an ordinary degree-zero time derivative does not define a homogeneous color connection.

\subsection{Ordinary evolution times and direct compatibility}
For neutral $x,t$, set $A_x=U$, $A_t=V$. Equation \eqref{eq:fullcurvature} becomes
\begin{equation}\label{eq:colorZCordinary}
U_t-V_x+[U,V]=0.
\end{equation}
The signs in this compact equation are ordinary because $U,V$ are neutral. To see the color factors directly, take one homogeneous term $uX$ in $U$ and one $vY$ in $V$, with $|u|=-|X|$ and $|v|=-|Y|$. Their contribution to the curvature is obtained from
\begin{align}\label{eq:colorZCelements}
(uX)(vY)-(vY)(uX)
 &=\omega(|X|,-|Y|)uvXY
   -\omega(|Y|,-|X|)vuYX\notag\\
 &=\omega(|X|,-|Y|)uv\bigl(XY-\omega(|X|,|Y|)YX\bigr)\notag\\
 &=\omega(|X|,-|Y|)uv[X,Y]_\omega.
\end{align}
The middle equality uses $vu=\omega(|Y|,|X|)uv$.
Bilinearity then proves the compact equation for general $U,V$ without expanding their brackets into structure constants.

For $\lambda_t=f(\lambda,t)$ with $f_x=0$, replace $D_t$ by
$\mathscr X=\partial_t^{\rm exp}+\delta_K+f\partial_\lambda$. Then
\begin{equation}\label{eq:colorZCnoniso}
U_*[K]+U_t^{\rm exp}+fU_\lambda=\D_UV,
\qquad \D_U=D_x-\ad_U.
\end{equation}
For $U=\lambda H+Q$, the additional element is $fH$:
\begin{equation}
Q_t+fH=V_x-[\lambda H+Q,V].
\end{equation}
This term is included before comparing Laurent powers.

\subsection{Linearized flatness and gauge deformations}
Let $P=\delta U$, $S=\delta V$ be an even variation of a flat neutral pair. Differentiating \eqref{eq:colorZCordinary} gives
\begin{equation}\label{eq:linearflat}
P_t-S_x+[P,V]+[U,S]=0.
\end{equation}
With $\D_V=D_t-\ad_V$ this is $\D_VP-\D_US=0$. The curvature identity implies
\begin{equation}
[\D_U,\D_V]=\ad_{U_t-V_x+[U,V]}=0.
\end{equation}
Consequently, for any neutral $Z$,
\begin{equation}
P=\D_UZ,\qquad S=\D_VZ\label{eq:gaugedeform}
\end{equation}
solves \eqref{eq:linearflat}. These are precisely the infinitesimal deformations obtained from $g=1+\tau Z+O(\tau^2)$ in \eqref{eq:gaugecurv}. Equation \eqref{eq:linearflat} is also the equation that controls first-order integrable couplings; Section~\ref{sec:colorquadratic} constructs such a coupling with a nondegenerate invariant form.

For a stationary resolvent $W_x=[U,W]$ evolving by $W_t=[V,W]$, one obtains
\begin{equation}
(W^k)_x=[U,W^k],\qquad (W^k)_t=[V,W^k].
\end{equation}
An invariant trace therefore gives $D_xT(W^k)=D_tT(W^k)=0$. These spectral normalization constants must not be confused with the local Hamiltonian densities $T(WU_\lambda)$, which are usually not pointwise constants.

\subsection{Several compatible times and normalization}
Suppose $U_{t_m}=\D_UV_m$ and $U_{t_n}=\D_UV_n$. Define
\begin{equation}
C_{mn}=(V_n)_{t_m}-(V_m)_{t_n}-[V_m,V_n].
\end{equation}
A direct calculation gives
\begin{equation}\label{eq:timecurvature}
[\partial_{t_m},\partial_{t_n}]U=\D_UC_{mn}.
\end{equation}
It is therefore not enough to show that $C_{mn}$ is stationary: a stationary gauge term can survive. The polynomial-part construction in the color Tu scheme below fixes the normalization and proves $C_{mn}=0$ itself. In the nonisospectral case, the same calculation includes the spectral commutator $f_mf_n'-f_nf_m'$; see Proposition~\ref{prop:triples}.

\section{Gui-zhang Tu's trace identity for color Lie algebras}\label{sec:continuous}
\subsection{Where the commutation factors enter}
The scalar shape of Tu's identity survives on the neutral envelope because
$\omega(0,0)=1$. This fact explains the resemblance to the ordinary trace
identity; it is not, by itself, a new integrability mechanism. The relevant
color information lies in the multiplication before neutralization, the
support degree of the pairing, and the ordering of variations. We first
prove the identities that permit the neutral notation, instead of assuming
ordinary cyclicity for ungraded coefficient matrices.

Throughout this section, an unsubscripted bracket acts in
$\B=(\A\otimes\g)_0$, whereas $[X,Y]_\omega$ acts on homogeneous
elements of $\g$. Let $\mathscr B=B_{\kappa,\mu}$ be the pairing of
Theorem~\ref{thm:neutralize}. The ordinary degree-zero form is included by
putting $\mu=0$, $\kappa_0=1$, and $\eta^0=B$.

\begin{lemma}[The color factors behind invariance and the adjoint]\label{lem:omegaTrilinear}
Let $X\in\g_\alpha$, $Y\in\g_\beta$, $Z\in\g_\chi$ and
$u\in\A_{-\alpha}$, $v\in\A_{-\beta}$, $w\in\A_{-\chi}$. Define
\begin{equation}\label{eq:omegaTripleFactor}
\begin{split}
\Theta_\omega(\alpha,\beta,\chi)
&=\omega(\alpha,-\beta)\omega(\alpha+\beta,-\chi)\\
&=\omega(\beta,-\chi)\omega(\alpha,-\beta-\chi).
\end{split}
\end{equation}
The two orders of evaluating the invariant pairing are
\begin{align}
\mathscr B([uX,vY],wZ)
 &=\Theta_\omega(\alpha,\beta,\chi)\omega(\mu,\chi)
   \kappa_\mu uvw\,\eta^\mu([X,Y]_\omega,Z),\label{eq:omegaTripleLeft}\\
\mathscr B(uX,[vY,wZ])
 &=\Theta_\omega(\alpha,\beta,\chi)\omega(\mu,\beta+\chi)
   \kappa_\mu uvw\,\eta^\mu(X,[Y,Z]_\omega).\label{eq:omegaTripleRight}
\end{align}
They are equal. Moreover,
\begin{equation}\label{eq:omegaTripleAdjoint}
\begin{split}
\mathscr B(vY,[uX,wZ])
={}&\Theta_\omega(\alpha,\beta,\chi)\omega(\alpha,\beta)
       \omega(\mu,\alpha+\chi)\\
&\hspace{8mm}\cdot\kappa_\mu uvw\,\eta^\mu(Y,[X,Z]_\omega),
\end{split}
\end{equation}
so that $\mathscr B([uX,vY],wZ)+\mathscr B(vY,[uX,wZ])=0$.
\end{lemma}
\begin{proof}
First form the bracket
$[uX,vY]=\omega(\alpha,-\beta)uv[X,Y]_\omega$ and then apply
\eqref{eq:BkappaElements}. This gives \eqref{eq:omegaTripleLeft}.
Reversing the order of these two operations gives
\eqref{eq:omegaTripleRight}; the equality in
\eqref{eq:omegaTripleFactor} follows from the bicharacter laws. The remaining
factor is precisely the twisted invariance of the homogeneous form:
\begin{equation}\label{eq:omegaInvariantCancellation}
\omega(\mu,\chi)\eta^\mu([X,Y]_\omega,Z)
 =\omega(\mu,\chi)\omega(\mu,\beta)
     \eta^\mu(X,[Y,Z]_\omega).
\end{equation}
Thus both expressions agree, including when they vanish by their support
condition $\alpha+\beta+\chi=\mu$.

For \eqref{eq:omegaTripleAdjoint}, evaluate the inner bracket first and move
$v$ past $u$. The coefficient is
\begin{equation}
\omega(\alpha,-\chi)\omega(\beta,-\alpha-\chi)
\omega(\beta,\alpha)
=\Theta_\omega(\alpha,\beta,\chi)\omega(\alpha,\beta).
\end{equation}
Equation~\eqref{eq:etaAdjoint} then cancels
\eqref{eq:omegaTripleLeft} against \eqref{eq:omegaTripleAdjoint}.
The cancellation uses both $\omega(\alpha,\beta)$ and
$\omega(\mu,\alpha)$; omitting either before passing to the neutral
envelope would change the calculation.
\end{proof}

In particular, for a neutral potential containing a term $qX$ and a neutral
test element $vY$, the corresponding contribution to the stationary
operator is
\begin{equation}\label{eq:omegaStationaryElement}
\D_{qX}(vY)=v_xY-\omega(\alpha,-\beta)qv[X,Y]_\omega.
\end{equation}
By linearity and Lemma~\ref{lem:omegaTrilinear},
\begin{equation}\label{eq:omegaFormalAdjoint}
\int\mathscr B(P,\D_U R)\,\dd x
 =-\int\mathscr B(\D_U P,R)\,\dd x.
\end{equation}
Only $D_x$ is integrated by parts here. Its degree is zero; the bracket
part is justified by the preceding color calculation.

\subsection{The normalized variational identity}
Put
\begin{equation}
\D_U=D_x-\ad_U,\qquad \D_U W=0.\label{eq:stationary}
\end{equation}
The Lax potential, multiplier, and stationary resolvent are neutral formal
Laurent series. Integration is coefficientwise. In the following theorem
$B$ denotes either the degree-zero extension or $B_{\kappa,\mu}$; its use
as an invariant pairing is justified by Lemma~\ref{lem:omegaTrilinear}.

\begin{theorem}[Continuous variational identity]\label{thm:continuous}
Let $U,W$ depend differentiably in the formal sense on the fields, and suppose that $W$ satisfies \eqref{eq:stationary}. Assume that an admissible multiplier $A$ exists with
\begin{equation}\label{eq:multiplier}
\D_U A=U_\lambda.
\end{equation}
Here admissible means that all products, variations, and integrations by parts below are defined in the chosen differential extension. Suppose, in addition, that
\begin{equation}\label{eq:normalization}
[A,W]-W_\lambda=\frac{\gamma}{\lambda}W
\end{equation}
for a scalar constant $\gamma$ independent of fields and $\lambda$. Then
\begin{equation}\label{eq:traceidentity}
\boxed{\quad
\frac{\delta^L}{\delta u}\int B(W,U_\lambda)\,\dd x
=\left(\partial_\lambda+\frac{\gamma}{\lambda}\right)
U_*^\dagger W.\quad}
\end{equation}
One sufficient condition for \eqref{eq:normalization} uses a compatible
weight grading. Require $[A,W]-W_\lambda$ and $\lambda^{-1}W$ to have
the same weight, and require the admissible stationary space at that
weight to be spanned over the scalar constants by $\lambda^{-1}W$.
\end{theorem}
\begin{proof}
First compute the defect of normalization. Differentiating \eqref{eq:stationary} and using \eqref{eq:multiplier} gives
\begin{align}
\D_U(W_\lambda)&=[U_\lambda,W],\\
\D_U[A,W]&=[\D_U A,W]+[A,\D_U W]=[U_\lambda,W].
\end{align}
Thus $[A,W]-W_\lambda\in\ker\D_U$, proving the sufficient criterion.

For completeness, introduce the constrained functional
\begin{equation}
\Phi(U,W,A)=\int\{B(W,U_\lambda)+B(A,W_x-[U,W])\}\,\dd x.
\end{equation}
Its $A$-variation is $\D_UW$. For its $W$-variation, use
\eqref{eq:omegaFormalAdjoint}, whose color factors have been checked in
Lemma~\ref{lem:omegaTrilinear}. The resulting gradient is
\begin{equation}
\nabla_W\Phi=U_\lambda-A_x+[U,A]=0.
\end{equation}
On the constrained solution $\Phi=\int B(W,U_\lambda)$.
Contributions from the induced variations of $W$ and $A$ vanish. The
remaining bracket rearrangement is
$-B(A,[\delta U,W])=B([A,W],\delta U)$: expand the three neutral
arguments into homogeneous coefficient-dressed elements and apply
\eqref{eq:omegaTripleLeft}--\eqref{eq:omegaTripleAdjoint} to each triple.
Holding $W,A$ fixed and varying $U$ therefore yields
\begin{align}
\delta\Phi
&=\int\{B(W,(\delta U)_\lambda)-B(A,[\delta U,W])\}\,\dd x\\
&=\int\{B(W,(\delta U)_\lambda)+B([A,W],\delta U)\}\,\dd x\\
&=\left(\partial_\lambda+\frac{\gamma}{\lambda}\right)
\int B(W,\delta U)\,\dd x.
\end{align}
In the last line $\delta u$ is independent of $\lambda$. Applying \eqref{eq:pullback} and the defining property of left variational derivatives proves \eqref{eq:traceidentity}.
\end{proof}

\begin{remark}
The rank condition is a condition on a selected normalized space of formal solutions, not on all solutions of a first-order matrix differential equation. The latter usually has a large centralizer. A multiplier may be nonlocal or contain $x$ explicitly; its existence in a larger algebra does not by itself imply locality of the Hamiltonians. They are part of the hypotheses used here to extend \cite{Tu1989,MHQ2008}.
\end{remark}

\begin{proposition}[Normalization coefficient]\label{prop:gamma}
Let $c(\lambda)=B(W,W)$ be invertible in the scalar formal coefficient ring. Under the hypotheses of Theorem~\ref{thm:continuous},
\begin{equation}\label{eq:gamma}
D_xc=0,\qquad \gamma=-\frac{\lambda}{2}c^{-1}c_\lambda.
\end{equation}
In particular $c=c_0\lambda^{-2\gamma}$. If $W$ is replaced by $s(\lambda)W$ with $s$ invertible and field independent, the coefficient $\gamma/\lambda$ changes to $\gamma/\lambda-s'/s$.
\end{proposition}
\begin{proof}
Invariance gives $D_xc=2B([U,W],W)=2B(U,[W,W])=0$. Moreover
\begin{equation}
\frac12c_\lambda=B(W_\lambda,W)
=B([A,W],W)-\frac{\gamma}{\lambda}c
=-\frac{\gamma}{\lambda}c.
\end{equation}
The last assertion follows by differentiating $sW$ in \eqref{eq:normalization}.
\end{proof}
Invertibility, rather than mere nonvanishing, is needed over a color coefficient algebra with nilpotents. An isotropic resolvent can still satisfy the trace identity; only the norm formula \eqref{eq:gamma} is unavailable.

\subsection{A direct proof by linearizing the stationary equation}
The multiplier proof can be supplemented by a useful identity for arbitrary admissible variations. Differentiating $\D_UW=0$ gives
\begin{equation}
\D_U(\delta W)=[\delta U,W].\label{eq:variationW}
\end{equation}
For example, varying a pair $qX,wY$ in the bracket contributes
\begin{equation}
\delta[qX,wY]
 =\omega(|X|,-|Y|)\bigl((\delta q)w+q\delta w\bigr)[X,Y]_\omega.
\end{equation}
Thus \eqref{eq:variationW} includes the coefficient crossing even though
its two total arguments are neutral. By \eqref{eq:omegaFormalAdjoint}
and $\D_UA=U_\lambda$,
\begin{align}
\int B(\delta W,U_\lambda)
&=\int B(\delta W,\D_UA)\\
&=-\int B(\D_U\delta W,A)\\
&=-\int B([\delta U,W],A)
=\int B([A,W],\delta U).\label{eq:directvariation}
\end{align}
Consequently
\begin{equation}\label{eq:tracepremaster}
\delta\int B(W,U_\lambda)
=\int\{B(W,(\delta U)_\lambda)+B([A,W],\delta U)\}.
\end{equation}
This identity holds before a one-dimensional kernel or a constant $\gamma$ is assumed. It displays exactly where a normalization hypothesis enters: the difference $[A,W]-W_\lambda$ must be controlled.

The ordered variational covector can also be read directly from elements. Let $X\in\g_\alpha$, $Y\in\g_\beta$, $|u|=-\alpha$ and $|\delta v|=-\beta$. Then
\begin{align}\label{eq:explicitcovector}
B(uX,(\delta v)Y)
 &=\omega(\alpha,-\beta)u(\delta v)B(X,Y)\notag\\
 &=(\delta v)uB(X,Y).
\end{align}
The exchange of $u$ with $\delta v$ contributes $\omega(\alpha,\beta)$ and cancels the first factor. Extending by linearity gives the covector for a general potential. For the neutralized homogeneous pairing the corresponding rule is \eqref{eq:elementCovector}. Thus the variational derivatives are obtained from actual element pairings in both cases.

\subsection{A trace identity for homogeneous variations and graded charges}\label{sec:homogeneousTrace}
The color factor need not disappear from the variational identity itself.
Keep the native insertion trace
$\tau_\mu(P)=T(M^{-\mu}P)$, without adjoining a neutralizing unit, and
allow a coefficient derivation $\Delta_\sigma$ of degree $\sigma$:
\begin{equation}\label{eq:homogeneousVariationRule}
\Delta_\sigma(ab)
 =(\Delta_\sigma a)b+\omega(\sigma,|a|)a\Delta_\sigma b,
\qquad [\Delta_\sigma,D_x]=[\Delta_\sigma,\partial_\lambda]=0.
\end{equation}
It fixes $\lambda$ and annihilates the constant represented algebra elements. Its variations
can be taken in an independent graded differential extension. The
potential remains neutral as a function of the fields, but
$|\Delta_\sigma U|=\sigma$.

\begin{theorem}[Homogeneous color trace identity]\label{thm:homogeneousTrace}
Suppose the represented $U,W,A$ satisfy
\eqref{eq:stationary}--\eqref{eq:normalization}, and $M^{-\mu}$ is a
constant graded commutant. Set
\begin{equation}
\mathcal F_\mu(\lambda)=\int\tau_\mu(WU_\lambda)\,\dd x,
\qquad |\mathcal F_\mu|=-\mu.
\end{equation}
For every admissible $\Delta_\sigma$,
\begin{equation}\label{eq:homogeneousColorTrace}
\boxed{\quad
\Delta_\sigma\mathcal F_\mu
 =\omega(\sigma,-\mu)
 \left(\partial_\lambda+\frac{\gamma}{\lambda}\right)
 \int\tau_\mu(W\Delta_\sigma U)\,\dd x.
\quad}
\end{equation}
Both sides have degree $\sigma-\mu$. This statement does not require
$\omega(\mu,\mu)=1$ or an invertible constant of degree $\mu$.
\end{theorem}
\begin{proof}
The commutant remains graded central after extending coefficients. For
homogeneous represented elements $P,R$, color cyclicity gives
\begin{align}
\tau_\mu(PR)
 &=\omega(-\mu,|P|)\,T(PM^{-\mu}R)\notag\\
 &=\omega(-\mu,|P|)\omega(|P|,-\mu+|R|)
     T(M^{-\mu}RP)\notag\\
 &=\omega(|P|,|R|)\tau_\mu(RP).\label{eq:nativeColorCyclicity}
\end{align}
Although it is cyclic in this sense, the native trace is a map of degree
$-\mu$, not a degree-zero scalar trace. Differentiating its defining
product therefore yields
\begin{equation}\label{eq:nativeTraceDifferentiation}
\Delta_\sigma\tau_\mu(P)
 =T\bigl(\Delta_\sigma(M^{-\mu}P)\bigr)
 =\omega(\sigma,-\mu)\tau_\mu(\Delta_\sigma P).
\end{equation}
This is the additional factor in the theorem.

Since $U,W$ have total degree zero, their linearized stationary equation is
\begin{equation}
\D_U(\Delta_\sigma W)=[\Delta_\sigma U,W].
\end{equation}
Using the multiplier, integration by parts, and
\eqref{eq:nativeColorCyclicity}, one obtains
\begin{align}
\int\tau_\mu((\Delta_\sigma W)U_\lambda)
 &=-\int\tau_\mu([\Delta_\sigma U,W]A)\notag\\
 &=\int\tau_\mu([A,W]\Delta_\sigma U).\label{eq:homogeneousLinearizedTrace}
\end{align}
Here $A,W,U$ are neutral, so that crossing them with the variation has
factor $\omega(0,\sigma)=1$; crossing the insertion with the derivation
has already been accounted for in
\eqref{eq:nativeTraceDifferentiation}. Consequently,
\begin{align}
\Delta_\sigma\mathcal F_\mu
={}&\omega(\sigma,-\mu)\int\tau_\mu\bigl(
 W(\Delta_\sigma U)_\lambda+[A,W]\Delta_\sigma U\bigr)\notag\\
={}&\omega(\sigma,-\mu)
\left(\partial_\lambda+\frac\gamma\lambda\right)
\int\tau_\mu(W\Delta_\sigma U),
\end{align}
which proves the assertion.
\end{proof}

An elementary example shows that the factor in
\eqref{eq:homogeneousColorTrace} is necessary. Take the dot-product
factor on $\Z_2^2$, put $\mu=[11]$, and let
$V=V_{[00]}\oplus V_{[11]}$ with both summands one dimensional. On the
abelian color algebra generated by $I$ and
$M=\left(\begin{smallmatrix}0&1\\1&0\end{smallmatrix}\right)$, the
degree-$\mu$ matrix $M$ is a graded commutant and $\ctr I=2$. Choose
$U=\lambda vM$, $|v|=[11]$, and $W=I$. The multiplier
$A=(D_x^{-1}v)M$ gives $\gamma=0$ on an admissible formal domain.
For a variation of degree $\sigma=[10]$ with
$\Delta_\sigma v=\xi$, $|\xi|=[01]$, one obtains
\begin{equation}\label{eq:homogeneousTraceExample}
\begin{split}
\tau_{[11]}(WU_\lambda)&=T(MvM)=2v,\\
\tau_{[11]}(W\Delta_{[10]}U)
 &=T(M\lambda\xi M)
   =\omega([11],[01])\,2\lambda\xi=-2\lambda\xi,\\
\Delta_{[10]}(2v)
 &=\omega([10],-[11])\partial_\lambda(-2\lambda\xi)=2\xi.
\end{split}
\end{equation}
Omitting the factor would give the opposite sign. These are pointwise
identities, so they also hold after the admissible formal integration.

If a neutralizing constant is available and
$\Delta_\sigma\kappa_\mu=0$, its own crossing factor cancels the one in
\eqref{eq:homogeneousColorTrace}:
\begin{equation}\label{eq:homogeneousNeutralCancellation}
\begin{split}
\Delta_\sigma(\kappa_\mu\mathcal F_\mu)
 &=\omega(\sigma,\mu)\kappa_\mu\Delta_\sigma\mathcal F_\mu\\
 &=\left(\partial_\lambda+\frac\gamma\lambda\right)
    \int B_{\kappa,\mu}(W,\Delta_\sigma U)\,\dd x.
\end{split}
\end{equation}
The case $\sigma=0$ also recovers \eqref{eq:homogeneousTu}. Thus the
neutral formula and the explicitly colored formula describe compatible
levels of the same construction.

The native left covector contains another indispensable color factor.
For $wX$ in $W$, $X\in\g_\alpha$, and a field variation
$(\delta v)Y$, $Y\in\g_\beta$, of total degree zero, one has
\begin{align}
\tau_\mu((wX)((\delta v)Y))
 &=\omega(\alpha,-\beta)\omega(\mu,\beta)
       w(\delta v)\eta^\mu(X,Y)\notag\\
 &=(\delta v)\omega(\mu,\beta)w\eta^\mu(X,Y).
 \label{eq:nativeLeftCovector}
\end{align}
This contribution vanishes unless $\alpha+\beta=\mu$. Its covector
degree is $\beta-\mu$, and multiplication by $\kappa_\mu$, with the
prescribed ordering, gives the degree-$\beta$ covector
$\kappa_\mu w\eta^\mu(X,Y)$ of \eqref{eq:elementCovector}.
For $\Gamma=\Z_2^2$ with the dot-product factor and $\mu=[11]$,
\begin{equation}
\omega([11],\beta)=(-1)^{\beta_1+\beta_2},\qquad
\omega(\sigma,-[11])=(-1)^{\sigma_1+\sigma_2}.
\end{equation}
The signs on the $[10]$ and $[01]$ covectors therefore differ from those
on the $[00]$ and $[11]$ covectors. This is directly relevant to the queer
and orthosymplectic insertion forms. If $\omega(\mu,\mu)=-1$, the native
identity still gives graded variational data, but it does not by itself
produce the neutral Hamiltonian structure requiring an invertible
$\kappa_\mu$.

\subsection{Gauge invariance of the variational identity}
\begin{proposition}[Gauge invariance modulo total derivatives]\label{prop:tracegauge}
Let $g(u,\lambda)$ be an admissible neutral invertible gauge and set
\begin{equation}
U^g=gUg^{-1}+g_xg^{-1},\quad W^g=gWg^{-1},\quad
\Omega=g_\lambda g^{-1}.
\end{equation}
For a trace realization, or an invariant form preserved by this gauge, one has
\begin{align}
(U^g)_\lambda&=gU_\lambda g^{-1}+\D_{U^g}\Omega,\label{eq:gaugeUlambda}\\
B(W^g,(U^g)_\lambda)&=B(W,U_\lambda)+D_xB(W^g,\Omega).\label{eq:gaugedensity}
\end{align}
Furthermore $A^g=gAg^{-1}+\Omega$ is a multiplier for $U^g$, and
\begin{equation}
[A^g,W^g]-(W^g)_\lambda
=g([A,W]-W_\lambda)g^{-1}.
\end{equation}
Thus the normalization coefficient and the variational identity are gauge invariant in the quotient by total derivatives.
\end{proposition}
\begin{proof}
Differentiate $gUg^{-1}+g_xg^{-1}$ and use $(g^{-1})_\lambda=-g^{-1}g_\lambda g^{-1}$. The resulting terms give \eqref{eq:gaugeUlambda}. Since $\D_{U^g}W^g=0$,
\begin{equation}
B(W^g,\D_{U^g}\Omega)=D_xB(W^g,\Omega),
\end{equation}
which proves \eqref{eq:gaugedensity}. Covariance of $\D_U$ gives
$\D_{U^g}(gAg^{-1})=gU_\lambda g^{-1}$; adding \eqref{eq:gaugeUlambda} proves the multiplier statement. Finally
$(W^g)_\lambda=gW_\lambda g^{-1}+[\Omega,W^g]$, so the $\Omega$ terms cancel.
\end{proof}
When the gauge depends on the fields, one similarly has
\begin{equation}
\delta U^g=g(\delta U)g^{-1}+\D_{U^g}(\delta g\,g^{-1}),
\end{equation}
and $\int B(W^g,\delta U^g)=\int B(W,\delta U)$. Boundary contributions must be retained if the functional setting does not quotient them out.

\subsection{Spectral coordinates and a nonconstant normalization coefficient}
The natural pre-normalized identity is
\begin{equation}\label{eq:hidentity}
\frac{\delta^L}{\delta u}\int B(W,U_\lambda)
=(\partial_\lambda+h(\lambda))U_*^\dagger W,
\end{equation}
provided $[A,W]-W_\lambda=h(\lambda)W$ with field-independent $h$. For a local invertible reparametrization $\lambda=\phi(\mu)$, set
\begin{equation}
\widetilde U=U(\phi(\mu)),\quad \widetilde W=W(\phi(\mu)),\quad
\widetilde A=\phi' A(\phi(\mu)).
\end{equation}
Then $\widetilde h(\mu)=\phi' h(\phi(\mu))$ and
\begin{equation}
\frac{\delta^L}{\delta u}\int B(\widetilde W,\widetilde U_\mu)
=(\partial_\mu+\widetilde h)\widetilde U_*^\dagger\widetilde W.
\end{equation}
This follows immediately from $\widetilde U_\mu=\phi'U_\lambda$ and the chain rule. Rescaling $\widetilde W$ by a field-independent factor $s(\mu)$ changes $\widetilde h$ to $\widetilde h-s'/s$. Thus $h=\gamma/\lambda$ is a homogeneous normalization in a specified spectral coordinate, rather than an invariant property of every representative of the stationary line. In particular $\lambda=\mu^r$ changes $\gamma$ to $r\gamma$ if $W$ itself is not rescaled.

\subsection{The stationary connection on elements}
\begin{theorem}[Stationary connection]\label{thm:multi}
Let $\mathscr S$ be a chosen module of neutral stationary resolvents over field-independent scalar Laurent functions, and let
$\mathcal D_UA=U_\lambda$. Define
\begin{equation}\label{eq:stationaryConnection}
\nabla_\lambda W=W_\lambda-[A,W].
\end{equation}
This operator sends stationary elements to stationary elements. If the chosen module is closed under it, it is a connection on $\mathscr S$. For each $W\in\mathscr S$,
\begin{equation}\label{eq:connectionTrace}
\delta\int B(W,U_\lambda)
 =\partial_\lambda\int B(W,\delta U)
 -\int B(\nabla_\lambda W,\delta U).
\end{equation}
For any two stationary elements $W,Z$,
\begin{equation}\label{eq:connectionPairing}
\partial_\lambda B(W,Z)
 =B(\nabla_\lambda W,Z)+B(W,\nabla_\lambda Z).
\end{equation}
The scalar trace identity follows on a stationary line when its normalization has the form
$\nabla_\lambda W=-\gamma\lambda^{-1}W$ with the stated field-independent constant $\gamma$.
\end{theorem}
\begin{proof}
Differentiate $\mathcal D_UW=0$ in $\lambda$, and use the derivation property of $\mathcal D_U$:
\begin{align*}
\mathcal D_U(W_\lambda)&=[U_\lambda,W],\\
\mathcal D_U[A,W]&=[\mathcal D_UA,W]+[A,\mathcal D_UW]=[U_\lambda,W].
\end{align*}
Their difference is zero. For a field-independent scalar $s(\lambda)$,
\begin{equation}
\nabla_\lambda(sW)=s'W+s\nabla_\lambda W,
\end{equation}
which proves the connection rule.

The pre-normalized variational identity \eqref{eq:tracepremaster} and
$[A,W]=W_\lambda-\nabla_\lambda W$ give \eqref{eq:connectionTrace} directly. To prove compatibility with the pairing, expand both derivatives and cancel
\begin{equation}
B([A,W],Z)+B(W,[A,Z])=0.
\end{equation}
This is \eqref{eq:connectionPairing}. Finally substitute
$\nabla_\lambda W=-\gamma\lambda^{-1}W$ in \eqref{eq:connectionTrace}.
\end{proof}
This formulation applies to any number of stationary generators without writing a connection matrix. The pairing identity alone need not determine the connection: adding an endomorphism $K$ satisfying
$B(KW,Z)+B(W,KZ)=0$ preserves it. Consequently several Cartan directions do not justify one common scalar normalization exponent.

\subsection{Coefficient extraction and resonances}
If
\begin{equation}
U_*^\dagger W=\sum_{j\ge0}g_j\lambda^{-j},\qquad
\int B(W,U_\lambda)=\sum_{j\ge0}F_j\lambda^{-j},
\end{equation}
then comparison at $\lambda^{-j-1}$ gives
\begin{equation}\label{eq:hamcoef}
\frac{\delta^L F_{j+1}}{\delta u}=(\gamma-j)g_j.
\end{equation}
Thus $H_j=F_{j+1}/(\gamma-j)$ has gradient $g_j$ when $\gamma\ne j$. At a resonant index $\gamma=j$, the identity gives $\delta F_{j+1}=0$. Recovering a Hamiltonian at that index requires a separate normalization or variational argument.

\section{The color Tu scheme}\label{sec:colorTu}
\subsection{Semisimple leading element and the stationary recursion}
Let $H\in\g_0$ and assume that $\ad_H$ is semisimple. Write
\begin{equation}
\g=\mathfrak h\oplus\mathfrak m,\qquad
\mathfrak h=\ker\ad_H,\qquad \mathfrak m=\im\ad_H.
\end{equation}
Then $\ad_H$ is invertible on $\mathfrak m$ and
\begin{equation}
[\mathfrak h,\mathfrak h]\subseteq\mathfrak h,\qquad
[\mathfrak h,\mathfrak m]\subseteq\mathfrak m.
\end{equation}
These statements follow by adding eigenvalues in the color Jacobi identity; $|H|=0$ eliminates extra signs in its adjoint action. Extend the splitting to neutral coefficient-dressed elements, and let $\pi_{\mathfrak h},\pi_{\mathfrak m}$ be the projections. For
\begin{equation}
U=\lambda H+Q,\qquad Q\in(\A\otimes\mathfrak m)_0,\qquad
W=\sum_{j\ge0}W_j\lambda^{-j},
\end{equation}
the equation $W_x=[U,W]$ is equivalent to
\begin{align}
[H,W_0]&=0,\\
[H,W_{j+1}]&=D_xW_j-[Q,W_j],\qquad j\ge0.\label{eq:TuRec}
\end{align}
Splitting \eqref{eq:TuRec} gives
\begin{align}
W_{j+1}^{\mathfrak m}
&=(\ad_H|_{\mathfrak m})^{-1}
\pi_{\mathfrak m}(D_xW_j-[Q,W_j]),\label{eq:TuOff}\\
D_xW_j^{\mathfrak h}
&=\pi_{\mathfrak h}[Q,W_j^{\mathfrak m}].\label{eq:TuCartan}
\end{align}
The second equation determines the Cartan part only after integration constants or an algebraic normalization have been fixed. A formal application of $D_x^{-1}$ alone does not establish locality of these coefficients.

The linear operators $D_x$, $\ad_H$, its inverse on $\mathfrak m$,
and the two projections preserve generator color. The nonlinear bracket
combines colors: $[\g_\alpha,\g_\beta]_\omega\subseteq\g_{\alpha+\beta}$.
Its coefficients have the opposite summed degree, so the recursion
preserves total neutrality. More explicitly,
\begin{equation}
\mathcal R(\g_\alpha\cap\mathfrak m)\subseteq\g_\alpha\cap\mathfrak m,
\qquad \mathcal R=(\ad_H|_{\mathfrak m})^{-1}.
\end{equation} For a homogeneous eigenvector $X$ with $[H,X]_\omega=\nu X$ and $\nu\ne0$, the inverse used in \eqref{eq:TuOff} is simply
\begin{equation}\label{eq:TuElementInverse}
(\ad_H|_{\mathfrak m})^{-1}(uX)=\nu^{-1}uX,
\qquad |u|=-|X|.
\end{equation}
For an element commuting with $H$, one uses the Cartan equation instead of dividing by an eigenvalue. The brackets themselves are evaluated on homogeneous elements using \eqref{eq:elementbracket}.

\subsection{Recursion on homogeneous elements}
Write $\mathcal R=(\ad_H|_{\mathfrak m})^{-1}$. To evaluate the
interaction in \eqref{eq:TuRec}, take a term $uX$ of $Q$ and a term
$vY$ of $W_j$, with $X\in\g_\alpha$, $Y\in\g_\beta$ and coefficients
of degrees $-\alpha,-\beta$. Their contribution to the right-hand side
is
\begin{equation}\label{eq:TuOmegaInteraction}
-[uX,vY]=-\omega(\alpha,-\beta)uv[X,Y]_\omega.
\end{equation}
It has generator degree $\alpha+\beta$ and coefficient degree
$-\alpha-\beta$. If $X,Y$ have $\ad_H$ eigenvalues $\nu_X,\nu_Y$,
the color Jacobi identity gives
\begin{equation}\label{eq:TuOmegaWeights}
\begin{split}
[H,[X,Y]_\omega]_\omega
 &=[[H,X]_\omega,Y]_\omega
   +\omega(0,\alpha)[X,[H,Y]_\omega]_\omega\\
 &=(\nu_X+\nu_Y)[X,Y]_\omega.
\end{split}
\end{equation}
Thus the contribution to $W_{j+1}^{\mathfrak m}$ is
\begin{equation}\label{eq:TuOmegaDivision}
-\frac{\omega(\alpha,-\beta)}{\nu_X+\nu_Y}
 uv[X,Y]_\omega\qquad (\nu_X+\nu_Y\ne0).
\end{equation}
If the eigenvalues sum to zero, the corresponding Cartan contribution is
\begin{equation}
\pi_{\mathfrak h}[uX,vY]
 =\omega(\alpha,-\beta)uv\,\pi_{\mathfrak h}[X,Y]_\omega.
\end{equation}
It enters $D_xW_j^{\mathfrak h}$. Differentiation contributes
$\nu_Y^{-1}v_xY$ when $\nu_Y\ne0$. These rules, extended by linearity,
evaluate the entire stationary recursion without structure constants.
They also show that color degrees add during an interaction; the
nonlinear operator does not preserve each generator sector separately.

The distinction is visible already in the first nonlinear stationary
coefficient. For the normalized branch with $W_0=H$, the dressing below
gives
\begin{equation}\label{eq:TuFirstColorCoefficients}
W_1=Q,\qquad W_2^{\mathfrak m}=\mathcal RQ_x,\qquad
W_2^{\mathfrak h}=\tfrac12\pi_{\mathfrak h}[Q,\mathcal RQ].
\end{equation}
The part of $W_2^{\mathfrak h}$ bilinear in two distinct field terms
$uX,vY$ is
\begin{equation}\label{eq:TuPolarizedCartan}
\frac12\left(\frac1{\nu_Y}-\frac1{\nu_X}\right)
\omega(\alpha,-\beta)uv\,\pi_{\mathfrak h}[X,Y]_\omega.
\end{equation}
Indeed the two orders are $[uX,\mathcal R(vY)]$ and
$[vY,\mathcal R(uX)]$. Their coefficient reordering and color skewness
give
\begin{equation}
\begin{split}
[vY,uX]
 &=\omega(\beta,-\alpha)vu[Y,X]_\omega\\
 &=\omega(\beta,-\alpha)\omega(\beta,\alpha)uv[Y,X]_\omega\\
 &=-\omega(\alpha,-\beta)uv[X,Y]_\omega,
\end{split}
\end{equation}
where equivalently one may first use
$vu=\omega(\beta,\alpha)uv$. This proves
\eqref{eq:TuPolarizedCartan}. When $\nu_Y=-\nu_X$, it reduces to
\begin{equation}\label{eq:TuOppositeWeights}
-\frac{\omega(\alpha,-\beta)}{\nu_X}uv[X,Y]_\omega.
\end{equation}

For example, in the orthosymplectic presentation
\eqref{eq:ospRelations}, opposite $K$ roots have degrees $[00],[00]$
and weights $2,-2$, whereas opposite $P$ roots have degrees $[10],[10]$
and weights $1,-1$. Formula~\eqref{eq:TuOppositeWeights} gives
\begin{align}
(W_2^{\mathfrak h})_{qr}
 &=-\tfrac12\omega([00],[00])qr[K_+,K_-]
   =-\tfrac12qrK_0,\notag\\
(W_2^{\mathfrak h})_{\theta_+\theta_-}
 &=-\omega([10],[10])\theta_+\theta_-\{P_+,P_-\}
   =\theta_+\theta_-K_0,\label{eq:TuOspSigns}\\
(W_2^{\mathfrak h})_{\theta_+\psi_-}
 &=-\omega([10],[01])\theta_+\psi_-[P_+,Q_-]
   =-\mathrm i\theta_+\psi_-L_0.\notag
\end{align}
The last two interactions cannot both be computed using a single ordinary
odd parity sign. In the $\Z_3^2$ example, take
$X=E_+^{(0,1)}$, $Y=E_-^{(1,0)}$. Then
\begin{equation}\label{eq:TuCubicRootPhase}
\omega((0,1),-(1,0))=\zeta,\qquad
(W_2^{\mathfrak h})_{q_0r_1}
 =-\tfrac12\zeta q_0r_1H^{(1,1)}.
\end{equation}
This is one of the phases appearing in the six-field equations of
Section~\ref{sec:slcolor}; it survives after all total degrees have become
zero.

\subsection{Formal diagonalization and locality}
\begin{theorem}[Normalized local resolvents]\label{thm:Tudressing}
Assume the above splitting, and work in a completed associative realization, or equivalently in the formal adjoint gauge group. There is a unique formal gauge
\begin{equation}
g=\exp S,\qquad S=\sum_{j\ge1}S_j\lambda^{-j},\quad
S_j\in(\A\otimes\mathfrak m)_0,
\end{equation}
for which
\begin{equation}\label{eq:diagTu}
g^{-1}(D_x-U)g=D_x-\lambda H-h,\qquad
h\in(\A\otimes\mathfrak h)_0[[\lambda^{-1}]].
\end{equation}
Every coefficient of $S,h$ is a differential polynomial in $Q$. For a constant neutral $C$ in the center of $\mathfrak h$,
\begin{equation}
W^C=gCg^{-1}\label{eq:WC}
\end{equation}
is a local stationary resolvent with leading term $C$. Any two such resolvents commute.
\end{theorem}
\begin{proof}
At order $\lambda^0$, the transformed potential is
$Q+[H,S_1]$. Its $\mathfrak m$ part is removed by
$S_1=-(\ad_H|_{\mathfrak m})^{-1}Q$. Suppose $S_1,\ldots,S_j$ have been determined. At the next order the unknown coefficient occurs only as $[H,S_{j+1}]$; all other terms are known differential polynomials obtained from commutators and derivatives. Projecting onto $\mathfrak m$ determines $S_{j+1}$ uniquely, while the $\mathfrak h$ projection defines the next coefficient of $h$. Every nested commutator in this induction is evaluated with the
braided product. For example,
\begin{equation}\label{eq:TuDressingNestedOmega}
\begin{split}
[uX,[vY,wZ]]
={}&\omega(\beta,-\chi)\omega(\alpha,-\beta-\chi)\,
uvw[X,[Y,Z]_\omega]_\omega,
\end{split}
\end{equation}
where $|X|=\alpha$, $|Y|=\beta$, $|Z|=\chi$ and the coefficient degrees
are opposite. Hence all known terms at the next order are differential
polynomials in the same color coefficient algebra. The induction uses
no integration and proves both locality and uniqueness.

For $C=H$, expanding the conjugation gives $W_1=[S_1,H]=Q$ and
\begin{equation}
W_2=[S_2,H]+\tfrac12[S_1,[S_1,H]],\qquad
W_2^{\mathfrak h}=\tfrac12\pi_{\mathfrak h}[Q,\mathcal RQ].
\end{equation}
The stationary recursion supplies $W_2^{\mathfrak m}=\mathcal RQ_x$.
This proves \eqref{eq:TuFirstColorCoefficients}, used in the explicit
color calculations above.

Since $C_x=0$ and $[C,H]=[C,h]=0$, the constant $C$ is stationary for the transformed connection. Conjugating back proves $(W^C)_x=[U,W^C]$. Finally $[W^C,W^{C'}]=g[C,C']g^{-1}=0$ for central $C,C'$.
\end{proof}
A single diagonalizing gauge therefore produces all the selected central branches, even when the centralizer has dimension greater than one.

The same dressing determines the normalization coefficient $\gamma=0$. In the diagonalized frame, solve the admissible auxiliary equation
\begin{equation}
D_xa-[h,a]=H+h_\lambda,\qquad a\in\mathfrak h,
\end{equation}
in a differential extension. Set
\begin{equation}
A=g_\lambda g^{-1}+gag^{-1}.
\end{equation}
Differentiating \eqref{eq:diagTu} gives $\D_UA=H=U_\lambda$, while
\begin{equation}
[A,W^C]-(W^C)_\lambda=g[a,C]g^{-1}=0.
\end{equation}
Thus every central branch satisfies the scalar trace identity with zero normalization coefficient, even if $B(C,C)=0$. The auxiliary $a$ can be nonlocal, whereas the actual resolvent coefficients and Hamiltonian densities remain local by Theorem~\ref{thm:Tudressing}.

\subsection{Polynomial projection, commuting flows, and Hamiltonians}
For one fixed branch suppress the superscript $C$ and define
\begin{equation}
V_n=(\lambda^nW)_+,\qquad
K_n=[H,W_{n+1}],\qquad n\ge0.\label{eq:TuFlow}
\end{equation}
The stationary equation implies
\begin{equation}
\D_UV_n=[H,W_{n+1}].\label{eq:TuZC}
\end{equation}
To see this, write $\lambda^nW=V_n+N_n$ with
$N_n=W_{n+1}\lambda^{-1}+\cdots$. Then
$\D_UV_n=-\D_UN_n$; the left side has no negative powers, and the right side has only the constant term $[H,W_{n+1}]$ and negative powers. Equality proves \eqref{eq:TuZC} and cancellation of the negative terms. In particular $K_n\in\mathfrak m$, so the chosen spectral slice is preserved.

\begin{theorem}[Commutativity of the normalized color Tu flows]\label{thm:Tucommute}
The flows $Q_{t_n}=K_n$ obey
\begin{equation}
W_{t_m}=[V_m,W],\qquad
(V_n)_{t_m}-(V_m)_{t_n}-[V_m,V_n]=0.
\end{equation}
Hence they commute. The same holds between branches corresponding to central $C,C'\in\mathfrak h$.
\end{theorem}
\begin{proof}
Let $g$ be the normalized gauge from Theorem~\ref{thm:Tudressing} and put
$\Omega_m=g^{-1}V_mg-g^{-1}g_{t_m}$. The gauge-transformed zero-curvature equation is
\begin{equation}
h_{t_m}=D_x\Omega_m-[\lambda H+h,\Omega_m].
\end{equation}
Its $\mathfrak m$ part is homogeneous. If $\Omega_m^{\mathfrak m}$ had a highest nonzero Laurent coefficient, the leading term $-\lambda[H,\Omega_m^{\mathfrak m}]$ could not vanish, since $\ad_H$ is invertible on $\mathfrak m$. Therefore $\Omega_m\in\mathfrak h$ and $[\Omega_m,C]=0$. Differentiating $gCg^{-1}$ now gives $W_{t_m}=[V_m,W]$.

Write $\lambda^jW=V_j+N_j$. The projected evolution gives
\begin{equation}
(V_n)_{t_m}=[V_m,V_n]+[V_m,N_n]_+.
\end{equation}
Taking the nonnegative part of $[\lambda^mW,\lambda^nW]=0$ yields
\begin{equation}
[V_m,V_n]+[V_m,N_n]_+-[V_n,N_m]_+=0,
\end{equation}
since $[N_m,N_n]$ has only negative powers. Substitution proves the time zero-curvature equation. For different branches use $[W^C,W^{C'}]=0$ in the same computation.
\end{proof}

If the invariant form is nondegenerate, the splitting is orthogonal: for $X\in\mathfrak h$, $Y=[H,Z]\in\mathfrak m$,
$B(X,Y)=B([X,H],Z)=0$. Both restricted forms are therefore nondegenerate. The constant operator
\begin{equation}
J_1Z=[H,Z],\qquad Z\in\mathfrak m,
\end{equation}
is skew and Poisson. The Jacobi identity follows because its coefficients are constant. By the zero-$\gamma$ trace identity,
\begin{equation}\label{eq:TuHamiltonians}
\mathcal H_n=-\frac1{n+1}\int B(W_{n+2},H),\qquad
\nabla_Q\mathcal H_n=W_{n+1}^{\mathfrak m},\qquad
K_n=J_1\nabla_Q\mathcal H_n.
\end{equation}
Theorem~\ref{thm:involution} proves pairwise involution. This construction supplies a Poisson operator as well as the gradients; the trace identity alone supplies only the latter.

\subsection{Nested color interactions and homogeneous Hamiltonians}
The first nonlinear flow of the normalized $H$ branch is
\begin{equation}\label{eq:TuFirstNonlinearColor}
K_2=\mathcal RQ_{xx}-\pi_{\mathfrak m}[Q,\mathcal RQ_x]
 -\tfrac12[Q,\pi_{\mathfrak h}[Q,\mathcal RQ]].
\end{equation}
It follows by substituting \eqref{eq:TuFirstColorCoefficients} into
\eqref{eq:TuRec}. For homogeneous eigenvectors $X,Y,Z$ of respective
colors $\alpha,\beta,\chi$, its quadratic and cubic terms are evaluated
by the following two element rules:
\begin{align}
[uX,\mathcal R(v_xY)]
 &=\frac{\omega(\alpha,-\beta)}{\nu_Y}
       uv_x[X,Y]_\omega,\label{eq:TuQuadraticOmega}\\
[uX,\pi_{\mathfrak h}[vY,\mathcal R(wZ)]]
 &=\frac{\omega(\beta,-\chi)\omega(\alpha,-\beta-\chi)}{\nu_Z}
       uvw[X,\pi_{\mathfrak h}[Y,Z]_\omega]_\omega.
       \label{eq:TuCubicOmega}
\end{align}
The inner projection in the second expression vanishes unless
$\nu_Y+\nu_Z=0$. Both formulas follow by crossing each coefficient
only once past the homogeneous element immediately to its left. The
cubic factor is the same $\Theta_\omega$ that appears in the trace
proof. Consequently, the variational and Lax calculations use the same
braiding, rather than two independently chosen sign conventions.

The Hamiltonians from an insertion form can also be kept homogeneous.
For a central branch $W^C$ and a constant graded commutant, define
\begin{equation}\label{eq:TuHomogeneousHamiltonians}
\widehat{\mathcal H}_{\mu,n}
 =-\frac1{n+1}\int\tau_\mu(W^C_{n+2}H)\,\dd x,
\qquad |\widehat{\mathcal H}_{\mu,n}|=-\mu.
\end{equation}
Theorem~\ref{thm:homogeneousTrace}, with the normalization $\gamma=0$,
gives the elementwise variational formula
\begin{equation}\label{eq:TuGradedVariation}
\Delta_\sigma\widehat{\mathcal H}_{\mu,n}
 =\omega(\sigma,-\mu)
   \int\tau_\mu\bigl((W^C_{n+1})^{\mathfrak m}
                      \Delta_\sigma Q\bigr)\,\dd x.
\end{equation}
The projection is legitimate because the invariant form pairs the
zero-weight centralizer orthogonally to the nonzero-weight subspace.
When $\eta^\mu$ is nondegenerate and a constant unit of degree $\mu$
exists, $\mathcal H_{\mu,n}=\kappa_\mu\widehat{\mathcal H}_{\mu,n}$
is neutral and satisfies
\begin{equation}\label{eq:TuNeutralizedHamiltonians}
\delta\mathcal H_{\mu,n}
 =\int B_{\kappa,\mu}\bigl((W^C_{n+1})^{\mathfrak m},\delta Q\bigr),
\qquad Q_{t_n}=[H,\nabla\mathcal H_{\mu,n}].
\end{equation}
Although the last operator has the compact form $\ad_H$, its conversion
to field covectors pairs a generator of color $\beta$ with color
$\mu-\beta$, as \eqref{eq:nativeLeftCovector} shows. This is why the
$[11]$ form of $\mathfrak q(n)$ produces complementary-color Hamilton
equations instead of the same-sector pairing of the degree-zero
orthosymplectic form.

\subsection{The reduced second operator in a general splitting}
On a formal domain with a fixed inverse $D_x^{-1}$ on $\mathfrak h$, define
\begin{align}
J_2Z={}&D_xZ-\pi_{\mathfrak m}[Q,Z]\notag\\
&-\pi_{\mathfrak m}\bigl[Q,D_x^{-1}\pi_{\mathfrak h}[Q,Z]\bigr],
\qquad Z\in\mathfrak m.\label{eq:generalJ2}
\end{align}
Unlike a symmetric-space splitting, a general splitting can have
$[\mathfrak m,\mathfrak m]$ with a nonzero $\mathfrak m$ component;
the second term in \eqref{eq:generalJ2} must then be retained.
The nonlocal term also has an explicit element formula. For homogeneous
$X\in\g_\alpha$, $Y\in\g_\beta$, $Z\in\g_\chi$ and neutral
coefficient-dressed elements $uX,vY,wZ$,
\begin{equation}\label{eq:TuNonlocalOmega}
\begin{split}
\pi_{\mathfrak m}[uX,D_x^{-1}\pi_{\mathfrak h}[vY,wZ]]
={}&\omega(\beta,-\chi)\omega(\alpha,-\beta-\chi)\\
&\cdot uD_x^{-1}(vw)
 \pi_{\mathfrak m}[X,\pi_{\mathfrak h}[Y,Z]_\omega]_\omega.
\end{split}
\end{equation}
The inverse derivative has degree zero, so it changes no color factor.
Equation~\eqref{eq:TuNonlocalOmega} and
\eqref{eq:TuOmegaInteraction}, extended by linearity in the two copies
of $Q$, evaluate every term of $J_2$. Its Jacobi identity will follow
from reduction of the current bracket, rather than from skewness alone.

\begin{proposition}\label{prop:generalLenard}
The operator $J_2+zJ_1$ is the formal Dirac reduction of the affine current Poisson pencil to the slice $Q\in\mathfrak m$. With the vacuum-zero normalization of the positive-index coefficients,
\begin{equation}
J_2\nabla\mathcal H_n=J_1\nabla\mathcal H_{n+1}.
\end{equation}
\end{proposition}
\begin{proof}
Restrict $D_x-\ad_{Q+D}+z\ad_H$ to $D=0$, $D\in\mathfrak h$. In $\mathfrak m\oplus\mathfrak h$ blocks it is
\begin{equation}
\begin{pmatrix}
D_x-\pi_{\mathfrak m}\ad_Q|_{\mathfrak m}+z\ad_H&-\ad_Q|_{\mathfrak h}\\
-\pi_{\mathfrak h}\ad_Q|_{\mathfrak m}&D_x
\end{pmatrix}.
\end{equation}
The constraint block is $D_x$ because $[Q,\mathfrak h]\subseteq\mathfrak m$. Its Schur complement is exactly \eqref{eq:generalJ2} plus $zJ_1$. The affine current bracket is Poisson by the invariant-form cocycle argument given in Section~\ref{sec:ham}. Dirac reduction preserves the Jacobi identity on the chosen domain, as detailed for the block example in Proposition~\ref{prop:biham}.

For $j\ge1$, equation \eqref{eq:TuCartan} with its fixed integration constants gives $W_j^{\mathfrak h}=D_x^{-1}\pi_{\mathfrak h}[Q,W_j^{\mathfrak m}]$. Substitute this into the $\mathfrak m$ part of \eqref{eq:TuRec}. The result is $J_2W_j^{\mathfrak m}=J_1W_{j+1}^{\mathfrak m}$, which proves the Lenard relation.
\end{proof}
When zero modes prevent inversion of $D_x$, this proposition is a formal reduction statement, not a Poisson bracket on every periodic field without further reduction. The local hierarchy constructed by diagonalization remains meaningful independently of this analytic issue.

\subsection{An explicit nonisospectral version of the scheme}
Let $f(\lambda,t)=\sum_{r=0}^{N}f_r(t)\lambda^r$ and seek
\begin{equation}
V^{f}=\sum_{j=0}^{N}T_j\lambda^{N-j},\qquad
Q_t+fH=\D_UV^f.
\end{equation}
Power comparison gives the complete finite recursion
\begin{align}
[H,T_0]&=0,\\
[H,T_{j+1}]&=D_xT_j-[Q,T_j]-f_{N-j}H,
&&0\le j<N,\label{eq:TuNonisoRec}\\
Q_t&=D_xT_N-[Q,T_N]-f_0H.\label{eq:TuNonisoFlow}
\end{align}
In addition, preservation of the spectral slice requires
\begin{equation}\label{eq:TuNonisoConstraint}
\pi_{\mathfrak h}(D_xT_j-[Q,T_j])=f_{N-j}H,
\qquad 0\le j\le N.
\end{equation}
Since $T_0\in\mathfrak h$, the first such equation is $(T_0)_x=f_NH$; hence
\begin{equation}
T_0=f_N(t)xH+C(t),\qquad C(t)\in\mathfrak h.
\end{equation}
The explicit spatial dependence of many nonisospectral hierarchies is thus forced by the highest spectral coefficient. The $\mathfrak m$ parts of \eqref{eq:TuNonisoRec} are solved by $\ad_H^{-1}$; their $\mathfrak h$ parts require the remaining equations \eqref{eq:TuNonisoConstraint}. Existence, locality, and normalization must be checked at each order.

For $N=0$, $f_0=1$, choosing $T_0=xH$ gives $Q_t=x[H,Q]$. For $N=1$, $f_1=1$, $f_0=0$, choosing $T_0=xH$, $T_1=xQ$ gives $Q_t=Q+xQ_x$. Both solve the same recursion, but only the first is Hamiltonian for the fixed constant $J_1$; Section~\ref{sec:example} proves the distinction. An inhomogeneous formal resolvent used to generate these coefficients must satisfy the defect formula of Proposition~\ref{prop:defect} rather than an unmodified stationary trace identity.

\subsection{One higher local flow as a check of the scheme}
For the block color AKNS example of Section~\ref{sec:example}, $H^2=1$ and $HQ=-QH$. Besides \eqref{eq:W2}--\eqref{eq:W3}, the recursion gives
\begin{equation}\label{eq:W4offnew}
W_4^{\rm o}=\frac18H\bigl(Q_{xxx}-3(Q_xQ^2+Q^2Q_x)\bigr).
\end{equation}
Indeed
\begin{align*}
D_xW_3^{\rm o}&=\tfrac14Q_{xxx}
-\tfrac12(Q_xQ^2+QQ_xQ+Q^2Q_x),\\
[Q,W_3^{\rm d}]&=\tfrac14(Q^2Q_x-2QQ_xQ+Q_xQ^2).
\end{align*}
The middle products cancel on subtraction. Consequently
\begin{equation}\label{eq:thirdflownew}
Q_{t_3}=\frac14\bigl(Q_{xxx}-3(Q_xQ^2+Q^2Q_x)\bigr).
\end{equation}
Write $A=\sum_i p_i(q_i)_xr_i$ and $B_1=\sum_i p_iq_i(r_i)_x$; then $A+B_1=S_x$. The six component equations are
\begin{align}
(q_i)_{t_3}&=\tfrac14(q_i)_{xxx}-\tfrac34\bigl(Aq_i+S(q_i)_x\bigr),\\
(r_i)_{t_3}&=\tfrac14(r_i)_{xxx}-\tfrac34\bigl((r_i)_xS+r_iB_1\bigr).
\end{align}
A fully local Hamiltonian for this flow is
\begin{equation}\label{eq:H3explicit}
H_3=\frac1{16}\int T\bigl(-HQ_{xx}Q_x+3HQ^3Q_x\bigr)\,\dd x.
\end{equation}
To check it, use cyclicity, integration by parts, and $H\delta Q=-\delta QH$. They give
\begin{align}
\delta\int T(HQ_{xx}Q_x)&=-2\int T(HQ_{xxx}\delta Q),\\
\delta\int T(HQ^3Q_x)&=-2\int T\bigl(H(Q^2Q_x+Q_xQ^2)\delta Q\bigr).
\end{align}
Hence $\nabla H_3=W_4^{\rm o}$ and $J_1\nabla H_3=Q_{t_3}$. The normalization formula $H_3=-\tfrac14\int T(HW_5)$ gives the same functional modulo a total derivative and a field-independent constant.

\section{The color quadratic-form identity for constructing Hamiltonian structures}\label{sec:colorquadratic}
\subsection{Invariant quadratic forms on homogeneous elements}
The quadratic-form identity of Guo and Zhang \cite{GZ2005} and the invariant-form method for integrable couplings \cite{MC2006} use a bilinear pairing in place of a particular representation trace. In the color setting the relevant conditions are imposed directly on homogeneous elements.

Let $B:\g\times\g\to\C$ satisfy, for $X\in\g_\alpha$, $Y\in\g_\beta$ and $Z\in\g_\gamma$,
\begin{align}\label{eq:quadraticElements}
B(X,Y)&=0\quad\text{if }\alpha+\beta\ne0,\\
B(X,Y)&=\omega(\alpha,\beta)B(Y,X),\notag\\
B([X,Y]_\omega,Z)&=B(X,[Y,Z]_\omega).\notag
\end{align}
The adjoint relation follows directly:
\begin{align}\label{eq:quadraticAdjoint}
B([X,Y]_\omega,Z)
 &=-\omega(\alpha,\beta)B([Y,X]_\omega,Z)\notag\\
 &=-\omega(\alpha,\beta)B(Y,[X,Z]_\omega).
\end{align}
Thus one can specify the pairings of homogeneous generators and determine the remaining pairings from their actual brackets. The examples below use this procedure with named generators or homogeneous matrix elements.

Extend the form to coefficient-dressed elements by
\begin{equation}\label{eq:quadraticExtension}
B(uX,vY)=\omega(\alpha,-\beta)uvB(X,Y),
\qquad |u|=-\alpha,\quad |v|=-\beta.
\end{equation}
For a neutral element $P$, define
\begin{equation}
\mathcal Q_B(P)=\tfrac12B(P,P).
\end{equation}
Neutral symmetry gives the polarization and variation formulas
\begin{align}\label{eq:quadraticPolarization}
\mathcal Q_B(P+R)-\mathcal Q_B(P)-\mathcal Q_B(R)&=B(P,R),\\
\delta\mathcal Q_B(P)&=B(P,\delta P).\notag
\end{align}
Indeed expansion produces the two cross terms $B(P,R)$ and $B(R,P)$, which are equal in the neutral coefficient envelope. The color coefficient rule \eqref{eq:quadraticExtension} is part of this calculation.

\begin{proposition}[Admissible forms and their radicals]\label{prop:admissibleForms}
A nondegenerate form satisfying \eqref{eq:quadraticElements} gives an admissible pairing for the trace identity and Hamiltonian reconstruction. If it is degenerate, its radical
\begin{equation}
\operatorname{rad}B=\{R\in\g:B(R,Y)=0\text{ for every }Y\in\g\}
\end{equation}
is a graded ideal, and the induced form on $\g/\operatorname{rad}B$ is nondegenerate.
\end{proposition}
\begin{proof}
The adjoint relation \eqref{eq:quadraticAdjoint} and $|D_x|=0$ give all skew-adjointness identities used in the trace proof. Nondegeneracy identifies gradients with variational covectors.

For homogeneous $R\in\operatorname{rad}B$ and homogeneous $X,Y$,
\begin{equation}
B([X,R]_\omega,Y)
 =-\omega(|X|,|R|)B(R,[X,Y]_\omega)=0.
\end{equation}
Thus $[X,R]_\omega$ lies in the radical. The degree support makes the radical graded. The quotient form is well-defined, and a class pairing to zero with every class has a representative in the radical; hence that class is zero.
\end{proof}
For example, in the ordinary algebra $[h,e]=e$, invariance gives
$B(e,e)=B(h,[e,e])=0$ and
$B(e,h)=B(h,[e,h])=-B(h,e)$. Symmetry then gives $B(e,h)=0$, so no such form is nondegenerate. Passing to the quotient removes the element $e$ and changes the spectral model.

For a form of support degree $\mu$, one uses the direct identities
\eqref{eq:etaSupport}--\eqref{eq:etaAdjoint}. When $p(\mu)=1$, the associated neutral quadratic expression is
\begin{equation}\label{eq:homogeneousQuadratic}
\mathcal Q_{\kappa,\mu}(P)
 =\tfrac12B_{\kappa,\mu}(P,P)
 =\tfrac12T(C^{(\mu)}P^2),\qquad |P|=0.
\end{equation}
Its polarization and variation follow by expanding $(P+R)^2$ and using the cyclicity proved in Theorem~\ref{thm:neutralize}. This includes the degree-$11$ queer form, even though its degree-zero defining trace vanishes.

\subsection{The quadratic-form variational identity}
\begin{theorem}[Color quadratic-form identity]\label{thm:colorquadratic}
Let $B$ be a constant degree-zero invariant color-symmetric form, extended by \eqref{eq:quadraticExtension}, or the neutralized homogeneous pairing $B_{\kappa,\mu}$ of Theorem~\ref{thm:neutralize}. Suppose neutral $U,W,A$ satisfy
\begin{equation}
\D_UW=0,\qquad \D_UA=U_\lambda,\qquad
[A,W]-W_\lambda=\frac{\gamma}{\lambda}W,
\end{equation}
with admissible integrations by parts and field-independent constant $\gamma$. Then
\begin{equation}\label{eq:quadraticidentity}
\boxed{\quad
\frac{\delta^L}{\delta u}\int B(W,U_\lambda)
=\lambda^{-\gamma}\partial_\lambda
\left(\lambda^\gamma U_{*,B}^{\dagger}W\right).\quad}
\end{equation}
Here $U_{*,B}^{\dagger}$ is the variational pullback relative to $B$. For a potential linear in its fields, it is the ordered covector obtained directly from \eqref{eq:explicitcovector}. For a stationary module of any rank, the element identity \eqref{eq:connectionTrace} replaces the scalar normalization.
\end{theorem}
\begin{proof}
Use \eqref{eq:variationW} and the invariant-form skew-adjointness $\D_U^\dagger=-\D_U$. They give
\begin{align}
\delta\int B(W,U_\lambda)
&=\int\{B(W,(\delta U)_\lambda)+B(\delta W,U_\lambda)\}\\
&=\int\{B(W,(\delta U)_\lambda)+B([A,W],\delta U)\}\\
&=\left(\partial_\lambda+\frac{\gamma}{\lambda}\right)
\int B(W,\delta U).
\end{align}
This proves \eqref{eq:quadraticidentity} directly from invariance and color symmetry. For a general stationary element, retain $-B(\nabla_\lambda W,\delta U)$ as in Theorem~\ref{thm:multi}.
\end{proof}
The variational identity itself still makes sense for a degenerate $B$ if the multiplier equations are supplied independently. Nondegeneracy is needed when one uses the form to identify covectors with vectors and to build the Hamiltonian operators. The pairing is assumed independent of the fields and of the spectral parameter; differentiating a varying pairing would produce additional terms.

The phrase ``quadratic-form identity'' in \eqref{eq:quadraticidentity} refers to this variational identity under $B$. The related equation $D_xB(W,W)=0$ provides normalization data, whose role is analyzed next.

\subsection{Quadratic normalization and mixed pairings for isotropic resolvents}
For a stationary $W$,
\begin{equation}
D_x\mathcal Q_B(W)=B([U,W],W)=B(U,[W,W])=0.
\end{equation}
If $W=\sum_{j\ge0}W_j\lambda^{-j}$, this yields the coefficient constraints
\begin{equation}\label{eq:quadraticcoeff}
D_x\sum_{i+j=n}B(W_i,W_j)=0,\qquad n\ge0.
\end{equation}
For a gauge-normalized $W=gCg^{-1}$ these constants are fixed by
\begin{equation}
\sum_{i+j=n}B(W_i,W_j)=
\begin{cases}B(C,C),&n=0,\\0,&n>0.\end{cases}
\end{equation}
In a higher-rank stationary module these scalar equations need not determine all Cartan coefficients. For instance, in an abelian two-dimensional algebra with Euclidean form, both
$W=E_1$ and $\widetilde W=\cos(\lambda^{-1})E_1+\sin(\lambda^{-1})E_2$ are stationary, have the same leading term and unit norm, but are different formal series. A complete normalization needs more information than one scalar norm.

\begin{proposition}[Mixed normalization formula]\label{prop:mixedgamma}
Let stationary neutral $W,Z$ share a multiplier $A$ and satisfy
\begin{equation}
[A,W]-W_\lambda=h_WW,\qquad
[A,Z]-Z_\lambda=h_ZZ.
\end{equation}
Then $b=B(W,Z)$ obeys
\begin{equation}\label{eq:mixedgamma}
D_xb=0,\qquad b_\lambda=-(h_W+h_Z)b.
\end{equation}
If $b$ is invertible and $h_Z$ is known, then
\begin{equation}
h_W=-b^{-1}b_\lambda-h_Z.
\end{equation}
In particular, if $h_W=\gamma_W/\lambda$ and $h_Z=\gamma_Z/\lambda$,
\begin{equation}
\gamma_W=-\lambda b^{-1}b_\lambda-\gamma_Z.
\end{equation}
\end{proposition}
\begin{proof}
The $x$ derivative vanishes because
$B([U,W],Z)+B(W,[U,Z])=0$. Similarly,
\begin{align*}
b_\lambda
&=B([A,W]-h_WW,Z)+B(W,[A,Z]-h_ZZ)\\
&=-(h_W+h_Z)b.
\end{align*}
The remaining assertions follow by division by the unit $b$.
\end{proof}
This gives an alternative normalization formula when $B(W,W)=0$ and a suitable reference resolvent exists. Scalar proportionality of the normalization defect remains a separate hypothesis. In the four-sector color AKNS example, take $Z=I$. Then $h_Z=0$ and
\begin{equation}
T(W^2)=0,\qquad T(WI)=T(H)=2.
\end{equation}
The mixed formula confirms $\gamma_W=0$, although the self-pairing formula cannot be divided by $T(W^2)$.

For any two stationary elements, the normalization relation is the direct identity \eqref{eq:connectionPairing}. A skew-adjoint change of the connection preserves that identity, so pairings alone do not remove the normalization choices described in Theorem~\ref{thm:multi}.

\subsection{A nonsemisimple color algebra with a nondegenerate form}
Let $\g$ be a quadratic color Lie algebra with form $B$, and adjoin a neutral nilpotent parameter $\theta$ satisfying $\theta^2=0$. The first Takiff algebra is
\begin{equation}
\widehat\g=\g\otimes\C[\theta]/(\theta^2),
\end{equation}
with
\begin{equation}\label{eq:Takiffbracket}
[X+\theta P,Y+\theta R]
=[X,Y]+\theta\bigl([X,R]+[P,Y]\bigr).
\end{equation}
Here $X,P$ have the same degree when their sum is homogeneous, and similarly for $Y,R$. The subspace $\theta\g$ is an abelian ideal.

For scalars $\kappa,\ell$, define
\begin{equation}\label{eq:Takiffmetric}
\widehat B_{\kappa,\ell}(X+\theta P,Y+\theta R)
=\kappa B(X,Y)+\ell\bigl(B(X,R)+B(P,Y)\bigr).
\end{equation}
\begin{proposition}\label{prop:Takiffmetric}
The form \eqref{eq:Takiffmetric} is degree-zero, invariant, and color symmetric. It is nondegenerate if and only if $\ell\ne0$ (for nonzero $\g$). The color Killing form of $\widehat\g$ is degenerate on $\theta\g$.
\end{proposition}
\begin{proof}
Color symmetry follows term by term from that of $B$. Invariance follows by expanding \eqref{eq:Takiffbracket}; the coefficient of $1$ is the invariance identity for $B(X,Y)$, and each coefficient of $\theta$ is one of the same identities with one input replaced by its tangent component. Equivalently, define a linear functional $\varphi(1)=\kappa$, $\varphi(\theta)=\ell$. Then
\begin{equation}
\widehat B_{\kappa,\ell}(X\otimes a,Y\otimes b)=B(X,Y)\varphi(ab),
\end{equation}
and invariance follows from $\varphi((ab)c)=\varphi(a(bc))$.

If $X+\theta P$ is orthogonal to every $\theta R$, then $\ell B(X,R)=0$. For $\ell\ne0$ this implies $X=0$. Pairing next with every $Y$ gives $P=0$. If $\ell=0$, the whole ideal $\theta\g$ is in the radical. Finally, the adjoint representation has blocks
\begin{equation}
\ad_{X+\theta P}=\begin{pmatrix}\ad_X&0\\\ad_P&\ad_X\end{pmatrix}.
\end{equation}
The color trace of the product of two such matrices is $2\ctr(\ad_X\ad_Y)$, independent of $P,R$. Hence the Killing pairing annihilates $\theta\g$.
\end{proof}
The standard upper-triangular representation
\begin{equation}
X+\theta P\longmapsto\begin{pmatrix}\rho(X)&\rho(P)\\0&\rho(X)\end{pmatrix}
\end{equation}
also has an ordinary color trace product depending only on $X,Y$. It therefore pairs only the base fields. The form \eqref{eq:Takiffmetric} with $\ell\ne0$ also detects the coupling fields and is the appropriate input for their Hamiltonian construction. This comparison concerns the specified representation; a larger representation may provide a trace realization of the same form.

\subsection{The coupled color Tu hierarchy and its Hamiltonians}
Start with the color AKNS hierarchy of Section~\ref{sec:example} and set
\begin{equation}
\widehat U=\lambda H+Q+\theta P,\qquad
\widehat W=W(Q)+\theta W_*[P],\label{eq:TakiffLax}
\end{equation}
where $P$ is an off-diagonal field with the same component degrees as $Q$. Differentiation of the stationary equation shows
\begin{equation}
D_x(W_*[P])=[U,W_*[P]]+[P,W].
\end{equation}
Thus $\widehat W_x=[\widehat U,\widehat W]$. Also
\begin{equation}
W(W_*[P])+(W_*[P])W=0
\end{equation}
by differentiating $W^2=1$. Consequently $\widehat W^2=1$ modulo $\theta^2$ and its normalization is inherited from the base hierarchy. Polynomial projection yields
\begin{equation}\label{eq:TakiffFlow}
Q_{t_n}=K_n(Q),\qquad P_{t_n}=K_n'(Q)[P].
\end{equation}
The flows commute: differentiate $K_n'[K_m]-K_m'[K_n]=0$ in the direction $P$ and use equality of the two even directional second derivatives.

The quadratic-form identity for \eqref{eq:Takiffmetric} produces
\begin{equation}\label{eq:TakiffHamiltonians}
\widehat H_n(Q,P)=\kappa H_n(Q)+\ell\,\dd H_n(Q)[P].
\end{equation}
Indeed its generating density is
\begin{equation}
\widehat B_{\kappa,\ell}(\widehat W,H)
=\kappa T(WH)+\ell T((W_*[P])H),
\end{equation}
and coefficient extraction commutes with the directional derivative. If $g_n=\nabla_QH_n$, the covectors relative to the direct-sum base pairing are
\begin{equation}
\nabla_Q\widehat H_n=\kappa g_n+\ell g_n'[P],\qquad
\nabla_P\widehat H_n=\ell g_n.\label{eq:Takiffgrad}
\end{equation}
The first formula uses symmetry of the Hessian on neutral variations, obtained by commuting two directional variations of $H_n$.

\begin{theorem}[Hamiltonian color coupling]\label{thm:TakiffHamiltonian}
For $\ell\ne0$, the constant operator
\begin{equation}\label{eq:TakiffJ}
\widehat J_1=
\begin{pmatrix}
0&\ell^{-1}J_1\\
\ell^{-1}J_1&-\kappa\ell^{-2}J_1
\end{pmatrix}
\end{equation}
is Poisson and satisfies
\begin{equation}
\binom{Q}{P}_{t_n}=\widehat J_1
\binom{\nabla_Q\widehat H_n}{\nabla_P\widehat H_n}.
\end{equation}
On the formal domain of the reduced second operator, the pencil extends to
\begin{equation}\label{eq:TakiffJ2}
\widehat J_2=
\begin{pmatrix}
0&\ell^{-1}J_2\\
\ell^{-1}J_2&\ell^{-1}J_2'[P]-\kappa\ell^{-2}J_2
\end{pmatrix},
\end{equation}
and $\widehat J_2\nabla\widehat H_n=\widehat J_1\nabla\widehat H_{n+1}$.
\end{theorem}
\begin{proof}
The block coefficients in \eqref{eq:TakiffJ} are constant and symmetric as a two-by-two scalar matrix; $J_1$ is skew. Thus $\widehat J_1$ is skew and has zero Jacobi expression. Applying it to \eqref{eq:Takiffgrad} gives
\begin{equation}
\binom{J_1g_n}{J_1g_n'[P]}
=\binom{K_n}{K_n'[P]},
\end{equation}
because $J_1$ is constant.

For the second statement perform the same affine current-algebra Dirac reduction as in Proposition~\ref{prop:biham}, now on the Takiff algebra with its nondegenerate form \eqref{eq:Takiffmetric}. In Takiff coordinates the reduced action on a covector $Z+\theta Y$ is
\begin{equation}
J_2Z+\theta\bigl(J_2Y+J_2'[P]Z\bigr).
\end{equation}
A direct-sum covector $(f_Q,f_P)$ corresponds, by the metric, to
$Z=\ell^{-1}f_P$, $Y=\ell^{-1}f_Q-\kappa\ell^{-2}f_P$. Substitution gives exactly \eqref{eq:TakiffJ2}. The reduced Jacobi identity and compatibility with \eqref{eq:TakiffJ} follow from the affine pencil and the same invertible constraint block as before. Differentiating $J_2g_n=J_1g_{n+1}$ in the direction $P$ gives its tangent Lenard equation and proves the displayed relation.
\end{proof}
For the block AKNS operator of \eqref{eq:secondJ}, the derivative appearing here is explicitly
\begin{equation}
J_2'[P]Z=-[P,D_x^{-1}[Q,Z]]-[Q,D_x^{-1}[P,Z]].
\end{equation}
This expression makes the second coupled operator explicit.

\subsection{A twelve-field nonlinear color coupling}
Write $P=\sum_i(a_iE_{0i}+b_iE_{i0})$, where $|a_i|=|b_i|=\alpha_i$, and define
\begin{equation}
S_1=\sum_i p_i(a_ir_i+q_ib_i).
\end{equation}
The $n=2$ member of \eqref{eq:TakiffFlow} is
\begin{align}
(q_i)_t&=\tfrac12(q_i)_{xx}-Sq_i,&
(r_i)_t&=-\tfrac12(r_i)_{xx}+r_iS,\\
(a_i)_t&=\tfrac12(a_i)_{xx}-Sa_i-S_1q_i,&
(b_i)_t&=-\tfrac12(b_i)_{xx}+b_iS+r_iS_1,\label{eq:12fields}
\end{align}
for $1\le i\le3$. Every term has the degree of its left-hand side. The corresponding Hamiltonian is
\begin{align}\label{eq:12Hamiltonian}
\widehat H_2=-\frac14\int\Bigl\{
&\kappa\Bigl(\sum_i p_i(q_i)_x(r_i)_x+S^2\Bigr)\notag\\
&+\ell\Bigl(\sum_i p_i\bigl((a_i)_x(r_i)_x+(q_i)_x(b_i)_x\bigr)
+2SS_1\Bigr)\Bigr\}\,\dd x.
\end{align}
The density is obtained by taking the directional derivative of \eqref{eq:componentH}. The proof of Theorem~\ref{thm:TakiffHamiltonian} verifies all twelve equations simultaneously. The reduction $a_i=b_i=0$ recovers the six-field color AKNS system, while $\kappa=0$, $\ell=1$ gives the simplest nondegenerate coupling form and the off-diagonal block Poisson tensor.

Equations \eqref{eq:12fields}--\eqref{eq:12Hamiltonian} show the full chain of constructions: color flatness gives the triangular evolution, the normalized Tu recursion gives local coefficients, the quadratic-form identity gives their Hamiltonians, and the independent Poisson proof supplies the Hamiltonian structure. For the second operator, the Jacobi identity follows from the Poisson reduction.

\section{Hamiltonian reconstruction and involution}\label{sec:ham}
\subsection{The Poisson step}
A degree-zero color Poisson bracket on homogeneous functionals satisfies
\begin{align}
\{F,G\}&=-\omega(|F|,|G|)\{G,F\},\\
\{F,\{G,H\}\}&=\{\{F,G\},H\}
+\omega(|F|,|G|)\{G,\{F,H\}\}.
\end{align}
All evolution Hamiltonians explicitly constructed below are neutral. On neutral functionals the identities have the ordinary signs. If $J$ maps variational covectors to evolutionary vectors, our convention is
\begin{equation}
X_H=J\,\frac{\delta^L H}{\delta u},\qquad
\{F,H\}=\dd F[X_H].
\end{equation}
Skew-adjointness is necessary but not sufficient for the Jacobi identity.

The current algebra provides a systematic construction of Poisson operators. For neutral currents and an invariant form, set
\begin{equation}
c_B(X,Y)=\int B(X,D_xY)\,\dd x.
\end{equation}
Integration by parts makes $c_B$ antisymmetric. Its cocycle identity follows by expanding $D_x[Y,Z]=[D_xY,Z]+[Y,D_xZ]$, using invariance, and cancelling the three cyclic pairs. More explicitly, the cyclic sum of $B([X,Y],Z_x)$ is the derivative of $B(X,[Y,Z])$, and its integral vanishes. The corresponding affine Lie--Poisson operator, with the convention used here, is
\begin{equation}\label{eq:affinepoisson}
P_U=\ad_U-D_x=-\D_U.
\end{equation}
Indeed $\int B(F_U,P_UG_U)=-\int B(U,[F_U,G_U])-\int B(F_U,D_xG_U)$; it is the negative of a centrally extended Lie--Poisson bracket. Changing $U$ to $U+zH$ shows that $P_U+z\ad_H$ is a Poisson pencil. This is a statement on the full current space; restriction to a chosen spectral slice requires tangency or a valid Poisson/Dirac reduction.

\begin{theorem}[Reconstruction and involution]\label{thm:involution}
Suppose the trace identity produces neutral Hamiltonians $H_j$ with gradients $g_j$, and a verified Poisson operator $J$ satisfies
\begin{equation}
K_j=Jg_j,\qquad U_*[K_j]=\D_U V_j.
\end{equation}
Assume, for each spectral value in the formal generating series, the gradients are coefficients of $U_*^\dagger W$ with $\D_UW=0$. Then
\begin{equation}
\{H_i,H_j\}=0,\qquad [X_{H_i},X_{H_j}]=0.
\end{equation}
\end{theorem}
\begin{proof}
For every $j$,
\begin{align}
\int\sum_i(K_j)_i(U_*^\dagger W)_i
&=\int B(W,U_*[K_j])\\
&=\int B(W,D_xV_j-[U,V_j])\\
&=-\int B(D_xW-[U,W],V_j)=0.
\end{align}
Here the first equality means the ordered covector--vector pairing of \eqref{eq:pullback}; if components are reordered their color factors must be inserted. Coefficient extraction proves $\dd H_i[K_j]=0$. The commutator of Hamiltonian derivations vanishes by the Jacobi identity.
\end{proof}
This proof extends the generating-function involution argument of \cite{Tu1990} without claiming functional independence. An infinite list of commuting integrals may contain zero, dependent, or Casimir elements.

\subsection{A split-algebra construction}
Let $\mathcal L=\mathcal L_+\oplus\mathcal L_-$ be an associative operator algebra split into Lie subalgebras, with a cyclic nondegenerate pairing $\pair{X}{Y}=\mathcal T(XY)$. Set $R=P_+-P_-$. For neutral elements,
\begin{equation}
[X,Y]_R=\tfrac12([RX,Y]+[X,RY])=[X_+,Y_+]-[X_-,Y_-].
\end{equation}
The same formula holds with color brackets for homogeneous elements because the projections preserve degree. The two summands have their own Jacobi identities and no mixed terms remain, so $[\ ,\ ]_R$ is a color Lie bracket. Hence
\begin{equation}\label{eq:Rpoisson}
\{F,G\}_R(L)=\tfrac12\pair{L}{[R\nabla F,\nabla G]+[\nabla F,R\nabla G]}
\end{equation}
is a Lie--Poisson bracket.

\begin{proposition}\label{prop:R}
For $\mathcal H_m=(m+1)^{-1}\mathcal T(L^{m+1})$, $m\ge1$, one has
\begin{equation}
\nabla\mathcal H_m=L^m,\qquad
L_{t_m}=[(L^m)_+,L],\qquad
\{\mathcal H_m,\mathcal H_n\}_R=0.
\end{equation}
\end{proposition}
\begin{proof}
Cyclicity makes the $m+1$ terms in $\delta\mathcal T(L^{m+1})$ equal. Since $[L,L^m]=0$, the first term in \eqref{eq:Rpoisson} paired against $L^m$ vanishes. The other term gives
\begin{equation}
\{F,\mathcal H_m\}_R=\tfrac12\pair{\nabla F}{[RL^m,L]}
=\pair{\nabla F}{[(L^m)_+,L]}.
\end{equation}
Applying this to $F=\mathcal H_n$ proves involution, again by cyclicity.
\end{proof}
The argument establishes the Poisson structure on the ambient split algebra. A constrained KP or Toda realization requires the corresponding reduction.

\section{Comparison with Lie superalgebras and super-Hamiltonian hierarchies}\label{sec:supercompare}
\subsection{What the super-integrable literature establishes}
Several distinct results from the super-integrable literature enter the present construction. G\"urses and O\u{g}uz \cite{GO1985} introduced a super-AKNS scheme, while Manin and Radul \cite{MR1985} constructed a supersymmetric KP hierarchy with conservation laws and formal integrability. Kupershmidt \cite{Kupershmidt1985} studied the distinction between odd and even Poisson brackets. Van der Lende and Pijls \cite{LP1990} related linear super-Hamiltonian operators to Lie-superalgebra structures on reduced variational one-forms, and related cocycles to Hamiltonian operators. These results explain why a graded Lax representation and a super-Hamiltonian structure are separate parts of the construction.

For the trace method, the closest result is Theorem~2.1 of Ma, He,
and Qin \cite{MHQ2008}, whose hypotheses include a nondegenerate Killing
form and uniqueness at a fixed homogeneous rank. Their paper proves the
supertrace identity; it also acknowledges earlier uses of the identity,
so no priority claim is needed here. With $B_{\rm s}$ the invariant pairing given by the supertrace in the adjoint representation, its form in our variation convention is
\begin{equation}\label{eq:comparisonSuperTrace}
\frac{\delta^L}{\delta u}\int B_{\rm s}(W,U_\lambda)\,\dd x
 =\left(\partial_\lambda+\frac{\gamma}{\lambda}\right)U_*^\dagger W.
\end{equation}
Their applications use $B(0,1)$ to obtain the super-AKNS and super-Dirac Hamiltonian hierarchies. Their normalization formula expresses $\gamma$ through the quadratic self-pairing of the stationary solution. They also explicitly raise the question of how to determine $\gamma$ when that self-pairing vanishes. Proposition~\ref{prop:gamma} and Theorem~\ref{thm:Tudressing} distinguish these two situations: the norm formula requires an invertible norm, whereas a normalized central dressing branch gives $\gamma=0$ without this requirement. The latter conclusion concerns the stated semisimple-leading-element construction; it is not a formula for every unnormalized stationary solution.

The multicomponent construction in \cite{WZL2023} uses Lie superalgebras and the supertrace identity to obtain coupled and multicomponent generalized super-AKNS Hamiltonian hierarchies. Lu and Zhang \cite{LZ2021} construct isospectral and nonisospectral super hierarchies using loop algebras and spectral evolution. Their work motivates the color recursions, but increasing the number of superfields and replacing parity by a color group are different operations. Additional superfields retain the common sign $(-1)^{\pi(X)\pi(Y)}$; additional color sectors require their own pairwise factors $\omega(\alpha,\beta)$.

Superspace constructions require a further distinction. Oevel and Popowicz \cite{OP1991} derive bi-Hamiltonian formulations of supersymmetric KdV systems from Lax operators; some formulations use presymplectic operators rather than two directly specified Poisson tensors. Our residue calculus in Section~\ref{sec:pdo} uses an even derivation $D_y$. It is therefore not obtained from the superspace KP calculus merely by replacing ``super'' with ``color'': an odd superderivative with $\mathscr D^2=D_x$ has different Leibniz and residue rules. Likewise, the use of a Lie superalgebra does not by itself establish a physical supersymmetry of an evolution equation. Such a claim would require odd symmetry generators and their action on the fields.

\subsection{Recovery of the ordinary supertrace construction}
\begin{proposition}[Specialization to an ordinary Lie superalgebra]\label{prop:superSpecialization}
Set $\Gamma=\Z_2$ and $\omega(a,b)=(-1)^{ab}$. Take a supercommutative coefficient algebra, an even invariant form of support degree zero, and neutral Lax potentials with even spatial and evolution derivatives. Under the multiplier and normalization hypotheses of Theorem~\ref{thm:continuous}, its trace identity becomes \eqref{eq:comparisonSuperTrace}. Under the additional dressing and Poisson-reduction hypotheses, the color Tu construction becomes the corresponding super-Hamiltonian construction, with the same locality, commutativity, and involution statements.
\end{proposition}
\begin{proof}
For homogeneous $X,Y$ of parities $a,b$, the bracket is $[X,Y]_{\rm s}=XY-(-1)^{ab}YX$. Since $-a=a$ in $\Z_2$, coefficients $u,v$ making $uX,vY$ neutral have parities $a,b$, and
\begin{equation}\label{eq:superEnvelopeComparison}
[uX,vY]=(-1)^{ab}uv[X,Y]_{\rm s}.
\end{equation}
This is the usual tensor product of a Lie superalgebra with a supercommutative coefficient algebra. The color trace is
\begin{equation}
\ctr X=\Tr(X|_{M_{\bar0}})-\Tr(X|_{M_{\bar1}})
 =\operatorname{str}X.
\end{equation}
Thus color symmetry and invariance of the degree-zero form reduce to supersymmetry and super-invariance. On the neutral envelope the pairing is symmetric and invariant, and $\D_U^\dagger=-\D_U$. The proof of Theorem~\ref{thm:continuous} therefore gives \eqref{eq:comparisonSuperTrace} with exactly the same integrations by parts.

The stationary recursion, homogeneous splitting, and formal dressing use brackets, projections, and even derivatives. Under this specialization they are the corresponding super operations, so the recursive locality and projection proofs apply unchanged. Finally, the affine current cocycle and its Dirac reduction use the same specialized invariant form. Their Jacobi identities supply the super-Hamiltonian operators. Involution then follows from the stationary pairing argument in Theorem~\ref{thm:involution}. Each conclusion retains its own hypotheses.
\end{proof}

The same argument applies to a color subalgebra whose degrees lie in a subgroup $\Delta\subseteq\Gamma$ for which $\omega|_{\Delta\times\Delta}$ is a parity factor, provided the spectral slice and the selected form restrict appropriately. For example, the dot-product factor on $\Delta=\{[00],[10]\}$ is the ordinary super factor. By contrast, it is not the ordinary super factor on the full four-sector algebra.

The notation $B(0,1)$ in \cite{MHQ2008} means the ordinary orthosymplectic Lie superalgebra $\mathfrak{osp}(1|2)$, with three even and two odd generators. In conventional notation it is distinct from $\mathfrak{sl}(2|1)$, which has four even and four odd generators \cite{Kac1977}. The ten-generator $\mathfrak{osp}_\omega(1|2)$ used in Section~\ref{sec:ospcolor} is a color extension, with four sectors and two different odd colors. Equality of similar algebra names in different conventions is therefore not assumed.

\subsection{Variational signs and Hamiltonian operators}
The distinction between the super and color cases becomes especially visible when a variation is moved through a coefficient. Let a homogeneous functional $F$ have degree $d$ and let the field $u$ have degree $\beta$. Define left and right covectors by
\begin{equation}
\delta F=\int(\delta u)g_u^L\,\dd x
 =\int g_u^R(\delta u)\,\dd x,
\qquad |g_u^L|=d-\beta.
\end{equation}
The commutation rule gives
\begin{equation}\label{eq:leftRightComparison}
g_u^R=\omega(\beta,d-\beta)g_u^L.
\end{equation}
For $d=0$, this factor is $\omega(\beta,\beta)$. In the ordinary super case it is the familiar minus sign for an odd field. Equation \eqref{eq:leftRightComparison} explains why component Hamiltonian operators written with different ordering conventions must be converted before they are compared.

For an elementary example, let $|\theta|=[10]$ and $|\psi|=[01]$. With the dot-product color rule,
\begin{equation}
\delta(\theta\psi)=(\delta\theta)\psi+(\delta\psi)\theta,
\qquad \frac{\partial^L(\theta\psi)}{\partial\psi}=\theta.
\end{equation}
If both variables are instead declared odd in an ordinary supercommutative algebra, the second term is $-(\delta\psi)\theta$ and the derivative is $-\theta$. Conversely, within a single odd color,
\begin{equation}
\frac{\partial^L(\theta_+\theta_-)}{\partial\theta_+}=\theta_-,\qquad
\frac{\partial^L(\theta_+\theta_-)}{\partial\theta_-}=-\theta_+,
\end{equation}
just as in the ordinary super case. The distinction concerns mixed colors, not the loss of the familiar odd-variable rule within each sector.

For a degree-zero color Poisson bracket, homogeneous functionals obey
\begin{equation}\label{eq:poissonComparison}
\{F,G\}=-\omega(|F|,|G|)\{G,F\}.
\end{equation}
Thus the bracket of two functionals of degree $[10]$ is symmetric, whereas the bracket between degrees $[10]$ and $[01]$ is antisymmetric. If both degrees were replaced by ordinary odd parity, the latter symmetry would change. This explains the symmetric odd blocks in \eqref{eq:osp8J}, as well as the need to retain the mixed-color coefficient rules. On neutral Hamiltonians, \eqref{eq:poissonComparison} has the ordinary antisymmetric sign in both theories. The color dependence is then carried by the ordered gradients, the multiplication inside the operators, and the permitted field degrees.

\subsection{Homogeneous forms, loop cocycles, and the additional color data}
For an even, degree-zero invariant form in the ordinary super case, the loop extension has the familiar form
\begin{equation}
[X\lambda^m,Y\lambda^n]_{\rm s}
 =[X,Y]_{\rm s}\lambda^{m+n}
  +m\delta_{m+n,0}B_{\rm s}(X,Y)c,\qquad |c|=\bar0.
\end{equation}
The color extension in \eqref{eq:centralLoop} also allows homogeneous forms of nonzero support degree $\mu$, with a central generator of the corresponding degree. Its coefficient $\omega(|X|,\mu)\eta^\mu(X,Y)$ is fixed by the twisted element invariance identity, not by the diagonal parity alone. In particular, a graded-central element of degree $[11]$ can anticommute with the $[10]$ and $[01]$ sectors in the associative realization while its color bracket with them vanishes.

This distinction also changes the passage to ordinary evolution times. A native conserved functional of degree $d$ generates a derivation of degree $d$ under a degree-zero Poisson bracket. Theorem~\ref{thm:neutralize} gives neutral Hamiltonians from a form of support degree $\mu$ by adjoining a constant invertible element $\kappa_\mu$ when $\omega(\mu,\mu)=1$. In an ordinary supercommutative algebra an odd element $\kappa$ satisfies $\kappa^2=0$ in characteristic zero and cannot be invertible. In the color case, degree $[11]$ is nonzero but has positive self-sign, so the degree-shifting unit used for $\mathfrak q_\omega(n)$ is allowed. Its mixed commutation relations remain part of the coefficient algebra. This construction should therefore be distinguished both from an ordinary even supertrace pairing and from an odd Poisson bracket.

The comparison establishes both continuity with the super theory and the need for the additional color data. The ordinary supertrace construction is recovered by a precise specialization. The mixed-color interactions, nonreal phase factors, and nonzero-degree pairings require the more general setting. Section~\ref{sec:ospSuperReduction} demonstrates this relationship on a Hamiltonian system rather than only at the level of definitions.

\section{Two spatial variables and residue traces}\label{sec:pdo}
\subsection{The color Adler trace}
Adler's residue trace \cite{Adler} provides the pairing used in the pseudodifferential construction. Let $D=D_y$ have degree zero. On the associative color coefficient algebra, define formal pseudodifferential multiplication by
\begin{equation}\label{eq:pdo}
D^m a=\sum_{k\ge0}\binom{m}{k}(D_y^k a)D^{m-k},\qquad m\in\Z,
\end{equation}
and put
\begin{equation}
\res_D\sum_{j\le N}a_jD^j=a_{-1},\qquad
\mathcal T(P)=\iint T(\res_D P)\,\dd x\,\dd y.
\end{equation}
Series are bounded above in $D$ so every residue coefficient is a finite sum.

\begin{lemma}[Residue cyclicity]\label{lem:res}
For homogeneous $P,Q$,
\begin{equation}\label{eq:rescyclic}
\mathcal T(PQ)=\omega(|P|,|Q|)\mathcal T(QP).
\end{equation}
Consequently $\pair{P}{Q}=\mathcal T(PQ)$ is invariant, and $D_x$ is skew-adjoint for this pairing.
\end{lemma}
\begin{proof}
It suffices to take $P=aD^m$, $Q=bD^n$. A residue occurs at $k=m+n+1\ge0$, and
\begin{equation}
\mathcal T(PQ)=\binom{m}{k}\iint T(aD_y^kb).
\end{equation}
After $k$ integrations by parts and color cyclicity of $T$, this becomes
\begin{equation}
(-1)^k\binom{m}{k}\omega(|a|,|b|)\iint T(bD_y^ka).
\end{equation}
The elementary identity $\binom{n}{k}=(-1)^k\binom{m}{k}$ for $n=k-1-m$ proves \eqref{eq:rescyclic}. The invariant-pairing identity follows by expanding a commutator, and the $x$-adjoint statement is ordinary integration by parts.
\end{proof}

\begin{theorem}[Two-spatial-variable trace identity]\label{thm:pdo}
Let $U,W,A$ be neutral pseudodifferential operators with
\begin{equation}
W_x=[U,W],\qquad A_x-[U,A]=U_\lambda,\qquad
[A,W]-W_\lambda=\frac{\gamma}{\lambda}W.
\end{equation}
Then
\begin{equation}\label{eq:pdotrace}
\frac{\delta^L}{\delta u}\mathcal T(WU_\lambda)
=\left(\partial_\lambda+\frac{\gamma}{\lambda}\right)U_*^\dagger W,
\end{equation}
where the adjoint includes the residue trace and integration in both variables. The stationary-connection identity \eqref{eq:connectionTrace} also holds with the residue pairing.
\end{theorem}
\begin{proof}
Use $\Phi=\mathcal T(WU_\lambda+A(W_x-[U,W]))$. Lemma~\ref{lem:res} gives, term by term,
\begin{align*}
\nabla_W\Phi&=U_\lambda-A_x+[U,A],\\
\delta_U\Phi&=\mathcal T(W(\delta U)_\lambda+[A,W]\delta U).
\end{align*}
The argument of Theorem~\ref{thm:continuous} now applies without change. Every extra sign has already been accounted for in the braided product and in Lemma~\ref{lem:res}.
\end{proof}
If $U=\sum_j u_jD^j$ in matrix-free notation, the covector conjugate to $u_j$ is read from $\mathcal T(W\delta u_jD^j)$; moving $D^j$ cyclically shows that it is the appropriate ordered coefficient of $\res_D(D^jW)$, not simply $W_{-j-1}$ in normal order. Derivatives of coefficients are therefore essential.

\subsection{Color KP and its first two flows}
For this subsection write $D=D_x$ and use $y=t_2$, $t=t_3$. Let
\begin{equation}
L=D+uD^{-1}+vD^{-2}+wD^{-3}+\cdots
\end{equation}
with neutral color-matrix coefficients. The split into nonnegative and negative powers of $D$ gives
\begin{equation}
L_{t_m}=[B_m,L],\qquad B_m=(L^m)_+.
\end{equation}
Proposition~\ref{prop:R} supplies the ambient Poisson formulation and commuting trace Hamiltonians. Direct multiplication yields
\begin{align}
B_2&=D^2+2u,\\
B_3&=D^3+3uD+3(v+u_x).
\end{align}
The $D^{-1}$ and $D^{-2}$ coefficients of the $t_2$ equation and the $D^{-1}$ coefficient of the $t_3$ equation give
\begin{align}
u_y&=u_{xx}+2v_x,\label{eq:KPy1}\\
v_y&=v_{xx}+2w_x+2u u_x+2[u,v],\label{eq:KPy2}\\
u_t&=u_{xxx}+3v_{xx}+3w_x+3(u u_x+u_xu).\label{eq:KPt}
\end{align}
For example, $[2u,uD^{-1}]$ contributes $2u u_x$ at $D^{-2}$, while $[2u,vD^{-2}]$ contributes $2[u,v]$. These terms must not be omitted for color-matrix coefficients.

Fixing an integration convention, \eqref{eq:KPy1} gives $v=\tfrac12(D_x^{-1}u_y-u_x)$. Eliminating $v,w$ from \eqref{eq:KPy2}--\eqref{eq:KPt} gives
\begin{equation}\label{eq:colorKP}
\boxed{\quad
\bigl(4u_t-u_{xxx}-6(u u_x+u_xu)
+6[u,D_x^{-1}u_y]\bigr)_x=3u_{yy}.\quad}
\end{equation}
For scalar commuting $u$ this reduces to $(4u_t-u_{xxx}-12uu_x)_x=3u_{yy}$. In a color realization each product in \eqref{eq:colorKP} means \eqref{eq:braided}, so the matrix equation contains nontrivial color component interactions.

Commutativity can also be checked without invoking Hamiltonian reduction. From $L_{t_m}=[B_m,L]$,
\begin{equation}
\partial_{t_m}L^n=[B_m,L^n],\qquad
\partial_{t_m}B_n-\partial_{t_n}B_m-[B_m,B_n]=0.
\end{equation}
The second identity follows by writing $L^n=B_n+(L^n)_-$, projecting, and using $[L^m,L^n]=0$. It implies $[\partial_{t_m},\partial_{t_n}]L=0$. The first integrals are
\begin{equation}
\mathcal I_1=\int T(u),\qquad
\mathcal I_2=\int T(v),\qquad
\mathcal I_3=\int T(w+u^2),
\end{equation}
obtained respectively from $\Tr L$, $\tfrac12\Tr L^2$, and $\tfrac13\Tr L^3$ modulo total derivatives.

\subsection{The DS operator and a second two-dimensional spectral input}
The DS input of \cite{TAH1991} has the operator form
\begin{equation}\label{eq:DSinput}
U=\begin{pmatrix}\lambda+aD_y&q\\r&-\lambda-aD_y\end{pmatrix},\qquad
W=\sum_{n\ge0}\lambda^{-n}
\begin{pmatrix}A_n&B_n\\C_n&F_n\end{pmatrix},
\end{equation}
where $a$ is a scalar constant. Blocks can be color linear maps between graded spaces; products are operator compositions in the neutral envelope. The stationary equation is exactly
\begin{align}
(A_n)_x&=a[D_y,A_n]+qC_n-B_nr,\label{eq:DSrec1}\\
(F_n)_x&=-a[D_y,F_n]+rB_n-C_nq,\\
2B_{n+1}&=(B_n)_x-a(D_yB_n+B_nD_y)-qF_n+A_nq,\\
-2C_{n+1}&=(C_n)_x+a(D_yC_n+C_nD_y)-rA_n+F_nr.\label{eq:DSrec4}
\end{align}
These equations, supplemented with normalization for the diagonal parts, constitute a color DS-type recursion. No commutation of $q$ with $r$ has been used. They are obtained by taking the four blocks of $W_x=[U,W]$; for instance the $(1,2)$ block is
\begin{equation}
(B)_x=2\lambda B+a(D_yB+BD_y)+qF-Aq.
\end{equation}
The variational data are particularly simple:
\begin{equation}\label{eq:DSgradient}
\mathcal T(WU_\lambda)=\mathcal T(A-F),\qquad
\delta_U\mathcal T(WU)=\mathcal T(C\delta q+B\delta r),
\end{equation}
with block trace weights understood in $\mathcal T$. Thus the residues of $C$ and $B$, with the prescribed variation ordering, supply the Hamiltonian covectors through \eqref{eq:pdotrace}. The diagonal equations \eqref{eq:DSrec1} contain $D_x\mp aD_y$; their inverses require a choice of kernel and boundary convention. A local DS reduction therefore requires an additional analysis of these equations.

The other two-dimensional spectral matrix used in \cite{TAH1991} can likewise be embedded as
\begin{equation}\label{eq:thirdinput}
\widehat U=\begin{pmatrix}0&q\\r&\lambda+D_y+r-q\end{pmatrix},\qquad
\widehat W=\begin{pmatrix}A&B\\C&F\end{pmatrix}.
\end{equation}
Here the block identifications must make all terms type-compatible and neutral; for general graded blocks this requirement restricts allowable fields. Direct variation gives
\begin{equation}
\widehat U_\lambda=E_{22},\qquad
\mathcal T(\widehat W\delta\widehat U)
=\mathcal T((C-F)\delta q+(B+F)\delta r).
\end{equation}
Consequently the same theorem yields the ordered gradients from $\mathcal T(F)$. This establishes the trace construction for the spectral input. Any further reduction must preserve the degrees, the stationary recursion, and the selected Poisson bracket.

\section{The discrete color trace identity}\label{sec:discrete}
\subsection{Shift calculus and the correct stationary variable}
Let $E f(n)=f(n+1)$, with $|E|=0$. Formal lattice functionals are classes modulo $(E-1)\A$, and
\begin{equation}
\sum_n T((EX)Y)=\sum_n T(XE^{-1}Y).
\end{equation}
For $E\psi=U\psi$ the usual stationary matrix $W$ satisfies
\begin{equation}\label{eq:usualdiscrete}
(EW)U=UW.
\end{equation}
When $U$ is invertible define $V=WU^{-1}$. Then \eqref{eq:usualdiscrete} is equivalent to
\begin{equation}\label{eq:discretestationary}
(EV)(EU)-UV=0.
\end{equation}
The variable paired with $U_\lambda$ in the discrete trace identity is therefore $V=WU^{-1}$.

\begin{theorem}[Discrete variational identity]\label{thm:discrete}
Let neutral $U,V$ satisfy \eqref{eq:discretestationary}. Suppose an admissible neutral multiplier $A$ satisfies
\begin{equation}\label{eq:discretemult}
U_\lambda+U(E^{-1}A)-AU=0.
\end{equation}
Set $G=(E^{-1}A)V-VA$ and assume
\begin{equation}\label{eq:discretegamma}
G-V_\lambda=\frac{\gamma}{\lambda}V.
\end{equation}
Then
\begin{equation}\label{eq:discretetrace}
\boxed{\quad
\frac{\delta^L}{\delta u}\sum_n T(VU_\lambda)
=\left(\partial_\lambda+\frac{\gamma}{\lambda}\right)U_*^\dagger V.\quad}
\end{equation}
The adjoint is the lattice adjoint from \eqref{eq:eulerdiscrete}. A one-dimensional normalized kernel at the relevant weight is sufficient for \eqref{eq:discretegamma}.
\end{theorem}
\begin{proof}
Consider
\begin{equation}
\Phi=\sum_n T\{VU_\lambda+A((EV)(EU)-UV)\}.
\end{equation}
Cyclicity and a backward shift give the coefficient of $\delta V$ as
\begin{equation}
U_\lambda+U(E^{-1}A)-AU,
\end{equation}
which vanishes by \eqref{eq:discretemult}. The $A$-variation vanishes by the stationary equation. The remaining variation is
\begin{align}
\delta\Phi
&=\sum_n T\{V(\delta U)_\lambda
+A(EV)E(\delta U)-A(\delta U)V\}\\
&=\sum_n T\{V(\delta U)_\lambda+
((E^{-1}A)V-VA)\delta U\}.
\end{align}
This proves \eqref{eq:discretetrace} once \eqref{eq:discretegamma} is inserted.

To justify the kernel criterion, direct substitution yields
\begin{align}
(EG)(EU)-UG
&=A(EV)(EU)-(EV)(EA)(EU)-U(E^{-1}A)V+UVA\\
&=(AU-U(E^{-1}A))V
 +(EV)((EU)A-(EA)(EU))\\
&=U_\lambda V-(EV)E(U_\lambda).
\end{align}
Differentiating \eqref{eq:discretestationary} gives exactly
\begin{equation}
(EV_\lambda)(EU)-UV_\lambda
=U_\lambda V-(EV)E(U_\lambda).
\end{equation}
Their difference is stationary. The normalized kernel assumption therefore implies \eqref{eq:discretegamma}.
\end{proof}

For invertible $U$, writing $W=VU$ gives a useful consistency check:
\begin{equation}
[E^{-1}A,W]-W_\lambda=(G-V_\lambda)U
=\frac{\gamma}{\lambda}W.
\end{equation}
Thus the norm formula \eqref{eq:gamma} uses $T(W^2)=T((VU)^2)$ in the lattice setting. The quantity $T(V^2)$ generally has a different spectral derivative.

\subsection{Discrete zero curvature and involution}
The evolution equation $\psi_t=T_m\psi$ implies
\begin{equation}\label{eq:latticezc}
U_*[K_m]=(ET_m)U-UT_m.
\end{equation}
For a stationary $V$,
\begin{align}
\sum_n T(VU_*[K_m])
&=\sum_n T(UV\,ET_m-VU\,T_m)\\
&=\sum_n T(E(VU)\,ET_m-VU\,T_m)=0.\label{eq:discreteinv}
\end{align}
The second equality uses $UV=E(VU)$. Hence Hamiltonians reconstructed from \eqref{eq:discretetrace} are in involution whenever a verified Poisson operator realizes these Lax flows. This is the discrete counterpart of Theorem~\ref{thm:involution}; summation by parts replaces integration by parts at precisely one step.

\subsection{Difference-operator realization: a color Toda hierarchy}
For formal difference operators $P=\sum_j p_jE^j$, multiplication is
\begin{equation}
(aE^i)(bE^j)=a(E^i b)E^{i+j},\qquad
\mathcal T_E(P)=\sum_n T(p_0(n)).
\end{equation}
The color product of $a,b$ is still \eqref{eq:braided}. On homogeneous monomials with $i+j=0$,
\begin{align}
\sum_n T(aE^ib)
&=\sum_n T((E^{-i}a)b)\\
&=\omega(|a|,|b|)\sum_n T(bE^{-i}a),
\end{align}
proving color cyclicity. The nonnegative and negative powers form Lie subalgebras, so Proposition~\ref{prop:R} applies.

Take
\begin{equation}
L=E+b+aE^{-1},\qquad L_{t_m}=[(L^m)_+,L].
\end{equation}
For $m=1$, comparing coefficients gives
\begin{equation}\label{eq:Toda}
\boxed{\qquad b_t=a_+-a,\qquad a_t=ba-a b_-,\qquad}
\end{equation}
where $a_+=Ea$, $b_-=E^{-1}b$. The coefficients $a,b$ may be neutral color matrices with noncommuting matrix products. The first trace integrals are
\begin{align}
I_1&=\sum_n T(b),\\
I_2&=\sum_n T\left(\tfrac12b^2+a\right),\\
I_3&=\sum_n T\left(\tfrac13b^3+ab+a b_-\right).
\end{align}
For example,
\begin{align*}
\frac{\dd I_2}{\dd t}
&=\sum_n T\{b(a_+-a)+ba-a b_-\}\\
&=\sum_n T(ba_+-a b_-)=0
\end{align*}
after shifting and cycling. In general $\dd\mathcal T_E(L^k)/\dd t_m=\mathcal T_E([(L^m)_+,L^k])=0$, and the projection proof used for KP proves commuting flows. The ambient $R$-Poisson bracket is explicit; a coordinate Poisson bracket on the finite-band Toda slice requires the corresponding reduction.

The distinction between the shift $E$ and a derivative is essential. For example, $D_x^\dagger=-D_x$ but $(E-1)^\dagger=E^{-1}-1$. The lattice recursion must therefore be derived with the shift adjoint and summation by parts.

\section{Nonisospectral color zero curvature}\label{sec:noniso}
\subsection{Compatibility and the spectral vector-field algebra}
Let $\lambda_t=f(\lambda,t)$, with $f$ neutral and independent of the fields and spatial variables. Write $\delta_K$ for the evolutionary derivation with characteristic $K$ and define
\begin{equation}
\mathscr X=\partial_t^{\rm exp}+\delta_K+f\partial_\lambda.
\end{equation}
Explicit time differentiation is separated from the field variation. Compatibility of $\psi_x=U\psi$ and $\mathscr X\psi=V\psi$ yields
\begin{equation}\label{eq:nonisozc}
\boxed{\quad U_*[K]+U_t^{\rm exp}+fU_\lambda
=V_x-[U,V].\quad}
\end{equation}
Indeed $\mathscr X(U\psi)=(\mathscr XU)\psi+UV\psi$ whereas $D_x(V\psi)=V_x\psi+VU\psi$. For the lattice problem the same calculation gives
\begin{equation}\label{eq:nonisodiscrete}
U_*[K]+U_t^{\rm exp}+fU_\lambda=(EV)U-UV.
\end{equation}
The hypothesis $Ef=f$ is needed to commute the spectral derivative with the shift. The pseudodifferential version of \eqref{eq:nonisozc} is valid provided $f_x=f_y=0$.

\begin{proposition}[Bracket of Lax triples]\label{prop:triples}
Suppose $\mathscr X_aU=\D_UV_a$ and $\mathscr X_bU=\D_UV_b$, with spatially constant spectral velocities. Then
\begin{equation}
[\mathscr X_a,\mathscr X_b]U=\D_U V_{ab},\qquad
V_{ab}=\mathscr X_aV_b-\mathscr X_bV_a-[V_a,V_b].\label{eq:triplebracket}
\end{equation}
For autonomous, field-independent $f_a,f_b$, the spectral velocity of the commutator is
\begin{equation}
f_{ab}=f_a f_b'-f_b f_a'.\label{eq:Witt}
\end{equation}
\end{proposition}
\begin{proof}
Since $\mathscr X_a\D_UZ=\D_U\mathscr X_aZ-[\mathscr X_aU,Z]$, subtraction gives
\begin{align*}
[\mathscr X_a,\mathscr X_b]U
&=\D_U(\mathscr X_aV_b-\mathscr X_bV_a)
-[\D_UV_a,V_b]+[\D_UV_b,V_a]\\
&=\D_U(\mathscr X_aV_b-\mathscr X_bV_a-[V_a,V_b]).
\end{align*}
The coefficient of $\partial_\lambda$ in the commutator gives \eqref{eq:Witt}. With explicit multiple times it is instead $\mathscr X_af_b-\mathscr X_bf_a$.
\end{proof}
For $f_m=\lambda^{m+1}$, $[f_m\partial_\lambda,f_n\partial_\lambda]=(n-m)f_{m+n}\partial_\lambda$. This is an algebraic spectral statement. A corresponding Witt algebra of field flows requires existence and compatible normalization of the chosen $V_m$; stationary gauge terms can otherwise remain.

\subsection{Why the stationary trace identity needs a correction}
Nonisospectral recursion often introduces an inhomogeneous auxiliary series
\begin{equation}\label{eq:inhomogeneous}
\D_U Z=fU_\lambda.
\end{equation}
This $Z$ is not a stationary resolvent. The next proposition identifies the exact difference.

\begin{proposition}[Inhomogeneous variational defect]\label{prop:defect}
Suppose \eqref{eq:inhomogeneous} holds, $f$ is field independent, and $A$ satisfies \eqref{eq:multiplier}. Then
\begin{equation}\label{eq:defectvariation}
\boxed{\quad
\delta\int B(Z,U_\lambda)
=\int\{B(Z-fA,(\delta U)_\lambda)+B([A,Z],\delta U)\}.\quad}
\end{equation}
Moreover,
\begin{equation}\label{eq:defecteq}
\D_U([A,Z]-Z_\lambda)
=f[A,U_\lambda]-f_\lambda U_\lambda-fU_{\lambda\lambda}.
\end{equation}
Thus the normalization argument of Theorem~\ref{thm:continuous} does not apply to $Z$ unless the right-hand side and the extra variation term are dealt with.
\end{proposition}
\begin{proof}
Use the constrained functional
\begin{equation}
\Phi_f=\int\{B(Z,U_\lambda)+B(A,\D_UZ-fU_\lambda)\}.
\end{equation}
The $Z$-variation is $U_\lambda-\D_UA=0$. Holding $A,Z$ fixed in the remaining variation gives
\begin{align*}
\delta\Phi_f&=\int\{B(Z,(\delta U)_\lambda)
-B(A,[\delta U,Z])-fB(A,(\delta U)_\lambda)\},
\end{align*}
which is \eqref{eq:defectvariation}. Next,
\begin{align*}
\D_U[A,Z]&=[U_\lambda,Z]+f[A,U_\lambda],\\
\D_UZ_\lambda&=[U_\lambda,Z]+f_\lambda U_\lambda+fU_{\lambda\lambda}.
\end{align*}
Subtracting proves \eqref{eq:defecteq}.
\end{proof}
The proof works also with the residue trace. It gives a direct test for a proposed nonisospectral super/color Hamiltonian formula: replacing $W$ by an inhomogeneous $Z$ in \eqref{eq:traceidentity} is justified only after the defect has been shown to vanish or has been incorporated explicitly. Constructions with independently verified correction terms are consistent with this criterion.

\subsection{Poisson preservation and nonautonomous Hamiltonians}
For a time-independent Poisson operator $J$, every Hamiltonian vector field preserves $J$. A necessary condition for $K=J\delta H$ is
\begin{equation}\label{eq:Poissonpreserve}
\mathcal L_KJ=J'[K]-K'J-JK'^\dagger=0.
\end{equation}
When $J$ is invertible on a specified leaf, $\eta=J^{-1}K$ must additionally be a variational gradient. In coordinates, this is the color Helmholtz condition on $\eta'$; in a contractible formal setting a closed variational one-form can be integrated by a scaling homotopy. For degenerate $J$, membership in $\im J$ and the leafwise exactness problem must be checked separately. A Lax representation establishes neither condition automatically.

If a nonautonomous equation is Hamiltonian, $K(t)=J(t)\delta H(t)$, then a candidate integral $I(t)$ obeys
\begin{equation}
\frac{\dd I}{\dd t}=\partial_t I+\{I,H\}_{J(t)}.
\end{equation}
Thus pairwise involution of autonomous trace Hamiltonians alone does not prove that they remain conserved under a nonisospectral deformation.

\subsection{Transport of monodromy invariants}
On a finite periodic lattice let $M=U_{N-1}\cdots U_0$. Summing the product derivative using \eqref{eq:nonisodiscrete} gives the telescoping identity
\begin{equation}
(\partial_t+f\partial_\lambda)M=V_NM-MV_0.
\end{equation}
If $V_N=V_0$, then for every positive integer $k$,
\begin{equation}\label{eq:transport}
(\partial_t+f\partial_\lambda)T(M^k)=0.
\end{equation}
The continuous monodromy satisfies the analogous formula with endpoint values of $V$. Periodicity of the auxiliary matrix is essential; the explicit-$x$ examples below need not satisfy it.

For $I(\lambda,t)=\sum_{j\in\Z}I_j(t)\lambda^{-j}$ and $f=\lambda^{m+1}$, \eqref{eq:transport} becomes
\begin{equation}
\dot I_j=(j+m)I_{j+m}.\label{eq:transportcoeff}
\end{equation}
Coefficients are therefore generally mixed, not individually conserved. Along a characteristic $\dot\lambda=f(\lambda,t)$, $I(\lambda(t),t)$ is constant. This is the natural nonisospectral replacement for fixed-spectral-parameter conservation.

\section{A four-sector \texorpdfstring{$\Z_2^2$}{Z2 x Z2}-graded AKNS hierarchy}\label{sec:example}
\subsection{Four degree sectors and the Lax matrix}
Take $\Gamma=\Z_2^2$ and
\begin{equation}
\omega(\alpha,\beta)=(-1)^{\alpha_1\beta_1+\alpha_2\beta_2}.
\end{equation}
Let $M$ have four homogeneous basis vectors with degrees
\begin{equation}
\alpha_0=(0,0),\quad \alpha_1=(1,1),\quad
\alpha_2=(1,0),\quad \alpha_3=(0,1).
\end{equation}
Write $p_i=\omega(\alpha_i,\alpha_i)$, so $(p_1,p_2,p_3)=(1,-1,-1)$, and assign $|q_i|=|r_i|=\alpha_i$. The relevant signs are
\begin{equation}
\begin{array}{c|rrr}
\omega&11&10&01\\\hline
11&1&-1&-1\\
10&-1&-1&1\\
01&-1&1&-1
\end{array}.
\end{equation}
Thus the $10$ and $01$ fields commute with one another, while each anticommutes with the $11$ fields. This cannot be represented by merely declaring all $10$ and $01$ fields to have one common ordinary super parity. Squares of an individual $10$ or $01$ generator vanish, but products of distinct generators and their jets need not vanish.

In $\A\otimes\End(M)$ define
\begin{equation}\label{eq:AKNSU}
H=E_{00}-E_{11}-E_{22}-E_{33},\qquad
Q=\sum_{i=1}^3(q_i\otimes E_{0i}+r_i\otimes E_{i0}),\qquad
U=\lambda H+Q.
\end{equation}
Here $H^2=1$, $HQ=-QH$, and $|Q|=0$. All products below are braided products. In particular,
\begin{equation}\label{eq:S}
(Q^2)_{00}=S:=\sum_{i=1}^3p_iq_ir_i
=q_1r_1-q_2r_2-q_3r_3,
\end{equation}
while
\begin{equation}
(Q^2)_{ij}=\omega(\alpha_i,\alpha_j)r_iq_j\quad(i,j\ge1).
\end{equation}
The degree-zero scalar $S$ commutes with all coefficients. The off-diagonal blocks of $Q^3$ are therefore $Sq_i$ and $r_iS$.

\subsection{A normalized local stationary resolvent}
\begin{proposition}\label{prop:AKNSres}
There is a unique formal resolvent
\begin{equation}
W=H+\sum_{j\ge1}W_j\lambda^{-j},\qquad
W_x=[U,W],\qquad W^2=1,
\end{equation}
whose coefficients are differential polynomials in $Q$. If $X^{\rm d}$ commutes with $H$ and $X^{\rm o}$ anticommutes with $H$, its recursion is
\begin{align}
W_{n+1}^{\rm o}&=\tfrac12H(D_xW_n-[Q,W_n])^{\rm o},\label{eq:AKNSrec1}\\
W_{n+1}^{\rm d}&=-\tfrac12H\left(\sum_{k=1}^{n}W_kW_{n+1-k}\right)^{\rm d}.\label{eq:AKNSrec2}
\end{align}
\end{proposition}
\begin{proof}
For off-diagonal blocks $[H,X]=2HX$, which gives \eqref{eq:AKNSrec1} by comparing $\lambda^{-n}$ in the stationary equation. The coefficient of $\lambda^{-n-1}$ in $W^2=1$ gives \eqref{eq:AKNSrec2}. One can justify simultaneous consistency by induction. If $R=W_x-[U,W]$, then
\begin{equation}
WR+RW=D_x(W^2)-[U,W^2]=0.
\end{equation}
At the first potentially nonzero coefficient of $R$, the off-diagonal recursion has killed its off-diagonal part, while this anticommutation equation kills its diagonal part. The identical lowest-order argument for the normalization defect completes the induction. Equivalently, one may first recursively block-diagonalize $D_x-U$ by a formal gauge $1+O(\lambda^{-1})$ and conjugate $H$ back. No inverse derivative is required in \eqref{eq:AKNSrec1}--\eqref{eq:AKNSrec2}, so every $W_j$ is local.
\end{proof}
The first coefficients are
\begin{align}
W_1&=Q,\\
W_2&=\tfrac12H(Q_x-Q^2),\label{eq:W2}\\
W_3^{\rm o}&=\tfrac14Q_{xx}-\tfrac12Q^3,\qquad
W_3^{\rm d}=\tfrac14[Q,Q_x].\label{eq:W3}
\end{align}
For example $[Q,-\tfrac12HQ^2]=HQ^3$, which accounts for the nonlinear coefficient in $W_3^{\rm o}$.

The multiplier equation $\D_UA=H$ has a formal solution in a differential extension with $A_0=xH$. The off-diagonal recursion determines successive coefficients algebraically using $\ad_H^{-1}$, while the diagonal equations are solved by adjoining antiderivatives. Let $Z=[A,W]-W_\lambda$. Then $\D_UZ=0$ and $WZ+ZW=0$, the latter following from $W^2=1$. If $Z$ were nonzero, its highest Laurent coefficient would commute with $H$ by stationarity and anticommute with $H$ by the second equation, hence would vanish. This contradiction proves $Z=0$ and therefore \eqref{eq:traceidentity} with $\gamma=0$.

This example has $T(H^2)=1+1-1-1=0$. Hence the scalar norm test \eqref{eq:gamma} is unavailable, but the trace identity remains valid. The trace pairing on the full color matrix algebra is nondegenerate; isotropy of one element is not degeneracy of the pairing.

\subsection{Hierarchy and Hamiltonians}
Set $V_n=(\lambda^nW)_+$. The stationary equation gives
\begin{equation}\label{eq:AKNShierarchy}
Q_{t_n}=(V_n)_x-[U,V_n]=[H,W_{n+1}],\qquad n\ge0.
\end{equation}
Indeed applying $\D_U$ to the negative tail starts with $-[H,W_{n+1}]$ at power zero and contains no positive powers. In particular,
\begin{align}
Q_{t_0}&=[H,Q],\\
Q_{t_1}&=Q_x,\\
Q_{t_2}&=\tfrac12HQ_{xx}-HQ^3.\label{eq:AKNSnonlinear}
\end{align}
A time matrix for the nonlinear flow is
\begin{equation}\label{eq:V2}
V_2=\lambda^2H+\lambda Q+\tfrac12H(Q_x-Q^2).
\end{equation}
The coefficient of $\lambda$ in $\D_UV_2$ vanishes because $[H,W_2]=Q_x$; the diagonal constant coefficient vanishes because
\begin{equation}
-\tfrac12H(Q^2)_x-[Q,\tfrac12HQ_x]=0.
\end{equation}
Its remaining off-diagonal constant coefficient is exactly \eqref{eq:AKNSnonlinear}.

On the off-diagonal $Q$-space take the constant Poisson operator
\begin{equation}\label{eq:AKNSJ}
JZ=[H,Z].
\end{equation}
It is skew for the trace pairing by invariance. Its coefficients are field independent, so the Jacobi expression on coordinate fields is zero, and the biderivation extension proves the color Jacobi identity on differential polynomials and local functionals. This proves the Poisson property of the operator.

Define
\begin{equation}\label{eq:AKNSHgeneral}
H_n=-\frac1{n+1}\int T(HW_{n+2})\,\dd x,\qquad n\ge0.
\end{equation}
The trace identity with $\gamma=0$ gives
\begin{equation}
\nabla_QH_n=W_{n+1}^{\rm o},\qquad Q_{t_n}=J\nabla_QH_n.
\end{equation}
The first three Hamiltonians, modulo total derivatives, are
\begin{align}
H_0&=\frac12\int T(Q^2),\label{eq:H0}\\
H_1&=\frac14\int T(HQ_xQ),\label{eq:H1}\\
H_2&=-\frac18\int T(Q_x^2+Q^4).\label{eq:H2}
\end{align}
Here and below omitted integration measures are $\dd x$. To verify \eqref{eq:H2} directly,
\begin{align}
\delta H_2
&=-\tfrac14\int T(Q_x(\delta Q)_x)
-\tfrac12\int T(Q^3\delta Q)\\
&=\int T\left((\tfrac14Q_{xx}-\tfrac12Q^3)\delta Q\right).
\end{align}
Applying $J$ gives \eqref{eq:AKNSnonlinear}. Similarly, $\nabla H_1=\tfrac12HQ_x$ and $\nabla H_0=Q$.

For an independent normalization check, \eqref{eq:AKNSrec2} gives
\begin{equation}
\int T(HW_4)=\frac38\int T(Q_x^2+Q^4),
\end{equation}
so \eqref{eq:AKNSHgeneral} at $n=2$ agrees with \eqref{eq:H2}. This checks the index shift and the factor $1/(n+1)$.

Theorem~\ref{thm:involution} gives $\{H_m,H_n\}=0$ for this constant Poisson bracket. Independently, the normalized resolvent obeys $(W)_{t_m}=[V_m,W]$: the difference is stationary, anticommutes with $W$, and has zero leading term, hence vanishes by the same leading-coefficient argument. Projecting $(\lambda^nW)_{t_m}$ gives the zero-curvature identities for $V_m,V_n$, and proves commuting flows directly.

\subsection{A reduced Poisson pencil and the Lenard chain}
The example also admits a second Hamiltonian operator. We work in the formal differential setting with a fixed inverse $D_x^{-1}$ on the diagonal sector; analytic use requires removing the constant kernel or prescribing compatible boundary data. For an off-diagonal covector $Z$, set
\begin{equation}\label{eq:secondJ}
J_2Z=D_xZ-[Q,D_x^{-1}[Q,Z]],\qquad J_1Z=[H,Z].
\end{equation}
The inner bracket is diagonal and the outer bracket is off-diagonal, so this formula is type-consistent.

\begin{proposition}[Reduced Poisson pencil]\label{prop:biham}
On the indicated formal domain, $J_2+zJ_1$ is a Poisson pencil. The Hamiltonians \eqref{eq:AKNSHgeneral} satisfy
\begin{equation}\label{eq:Lenard}
J_2\nabla H_n=J_1\nabla H_{n+1},\qquad n\ge0.
\end{equation}
Consequently $Q_{t_n}=J_1\nabla H_n=J_2\nabla H_{n-1}$ for $n\ge1$.
\end{proposition}
\begin{proof}
On the full current space $S=Q+D$ with diagonal $D$, the affine operator $D_x-\ad_S+z\ad_H$ is Poisson by the current-algebra argument of Section~\ref{sec:ham}. On the constraint $D=0$, its blocks relative to off-diagonal and diagonal components are
\begin{equation}
\begin{pmatrix}
D_x+z\ad_H&-\ad_Q\\
-\ad_Q&D_x
\end{pmatrix}.
\end{equation}
For a covector with off-diagonal part $Z$, the condition that its Hamiltonian vector be tangent to $D=0$ determines its diagonal extension $Y$ by
\begin{equation}
-[Q,Z]+D_xY=0,\qquad Y=D_x^{-1}[Q,Z].
\end{equation}
The off-diagonal component of the extended Hamiltonian vector is then $(J_2+zJ_1)Z$. This is precisely the Dirac Schur complement of the invertible constraint block $D_x$.

To verify the reduced Jacobi identity, extend each reduced functional so that its full Hamiltonian vector annihilates the constraints on the slice. The reduced bracket is the restriction of the full bracket of these extensions. The Hamiltonian vector of the bracket is the commutator of tangent Hamiltonian vectors and is again tangent. Applying the full Jacobi identity and restricting therefore proves the reduced Jacobi identity. This construction is valid for every $z$ because the constraint block is independent of $z$.

Finally split the stationary recursion into its diagonal and off-diagonal parts:
\begin{align}
D_xW_j^{\rm d}&=[Q,W_j^{\rm o}],\\
D_xW_j^{\rm o}-[Q,W_j^{\rm d}]&=[H,W_{j+1}^{\rm o}].
\end{align}
For $j\ge1$ the vacuum-zero normalization fixes the integration constants, so substitution of the first equation into the second gives $J_2W_j^{\rm o}=J_1W_{j+1}^{\rm o}$. Set $j=n+1$ to obtain \eqref{eq:Lenard}.
\end{proof}
On off-diagonal matrices $J_1^{-1}Z=\tfrac12HZ$. Hence
\begin{equation}
\mathcal R=J_2J_1^{-1},\qquad K_{n+1}=\mathcal R K_n,
\end{equation}
is a concrete recursion operator. Although $J_2$ contains $D_x^{-1}$, its action on this normalized Lenard sequence is local by Proposition~\ref{prop:AKNSres}. An arbitrary input to $J_2$ need not produce a local vector field.

\subsection{Component equations and left gradients}
In the coefficient convention of \eqref{eq:braided}, the nonlinear flow is
\begin{equation}\label{eq:components}
\boxed{\quad
(q_i)_{t_2}=\tfrac12(q_i)_{xx}-Sq_i,\qquad
(r_i)_{t_2}=-\tfrac12(r_i)_{xx}+r_iS,\qquad 1\le i\le3.\quad}
\end{equation}
The Hamiltonians become
\begin{align}
H_0&=\int S,\\
H_1&=\tfrac12\int\sum_i p_i(q_i)_x r_i,\\
H_2&=-\tfrac14\int\left(\sum_i p_i(q_i)_x(r_i)_x+S^2\right).\label{eq:componentH}
\end{align}
For $H_1$ an integration by parts has been used. The nonzero basic brackets are
\begin{align}
\{q_i(x),r_j(y)\}&=2\delta_{ij}\delta(x-y),\\
\{r_i(x),q_j(y)\}&=-2p_i\delta_{ij}\delta(x-y).
\end{align}
The second relation is forced by color skew-symmetry. In terms of the left gradients defined in Section~\ref{sec:color},
\begin{equation}\label{eq:componentJ}
(q_i)_t=2\frac{\delta^L H}{\delta r_i},\qquad
(r_i)_t=-2p_i\frac{\delta^L H}{\delta q_i}.
\end{equation}
For example
\begin{equation}
\frac{\delta^L H_2}{\delta r_i}=\tfrac14(q_i)_{xx}-\tfrac12Sq_i,\qquad
\frac{\delta^L H_2}{\delta q_i}=p_i\left(\tfrac14(r_i)_{xx}-\tfrac12r_iS\right),
\end{equation}
which reproduces \eqref{eq:components}. The factor $p_i$ in the second formula follows from moving $\delta r_i$ or $\delta q_i$ to the left; it is fixed by the variation convention.

As a further check,
\begin{equation}
S_{t_2}=\tfrac12D_x\sum_i p_i\bigl((q_i)_xr_i-q_i(r_i)_x\bigr).
\end{equation}
The nonlinear terms cancel pairwise because $S$ is neutral. Thus $H_0$ is directly conserved by the nonlinear flow.

\subsection{Two nonisospectral deformations with different Hamiltonian behavior}
For spectral translation, take
\begin{equation}
f_0=1,\qquad V^{(0)}=xH.
\end{equation}
Then
\begin{equation}
\D_U(xH)=H+x[H,Q],\qquad
\lambda_t=1,\qquad Q_t=\sigma_0:=x[H,Q].
\end{equation}
This flow is Hamiltonian for \eqref{eq:AKNSJ}:
\begin{equation}
\sigma_0=J\nabla\left(\tfrac12\int xT(Q^2)\right).
\end{equation}
In components $q_{i,t}=2xq_i$, $r_{i,t}=-2xr_i$.

For spectral dilation, take
\begin{equation}
f_1=\lambda,\qquad V^{(1)}=xU.
\end{equation}
A direct calculation gives
\begin{equation}
\D_U(xU)=\lambda H+Q+xQ_x,\qquad
\lambda_t=\lambda,\qquad Q_t=\sigma_1:=Q+xQ_x.\label{eq:dilation}
\end{equation}
Its linearization and adjoint are
\begin{equation}
\sigma_1'=1+xD_x,\qquad (\sigma_1')^\dagger=-xD_x.
\end{equation}
Since $J$ is constant and commutes with $D_x$,
\begin{equation}\label{eq:notHamilton}
\mathcal L_{\sigma_1}J=-(1+xD_x)J+JxD_x=-J\ne0.
\end{equation}
Therefore $\sigma_1$ is not Hamiltonian for this fixed Poisson tensor, even allowing an explicitly time-dependent Hamiltonian. It still satisfies the nonisospectral zero-curvature equation. A transported tensor can be chosen as $J(t)=e^tJ$, which satisfies $\partial_tJ+\mathcal L_{\sigma_1}J=0$; this transport statement by itself is not a claim that $\sigma_1$ has become Hamiltonian for $J(t)$.

Using $[\delta_K,\delta_L]=\delta_{L'[K]-K'[L]}$, one finds
\begin{equation}
[\delta_{\sigma_0},\delta_{\sigma_1}]=\delta_{\sigma_0}.
\end{equation}
Indeed $(1+xD_x)(x[H,Q])-x[H,Q+xQ_x]=x[H,Q]$. This agrees with $[\partial_\lambda,\lambda\partial_\lambda]=\partial_\lambda$. Also, under \eqref{eq:dilation},
\begin{equation}
S_t=2S+xS_x,\qquad \frac{\dd}{\dd t}\int S=\int S,
\end{equation}
for decaying fields. Hence $H_0$ is not conserved, but $e^{-t}H_0$ is. The explicit solution is $Q(x,t)=e^tQ(xe^t,0)$ with $\lambda(t)=e^t\lambda(0)$, confirming both formulas.

Finally, for any scalar function $c(t)$, adding the spectral-translation flow to an isospectral AKNS flow gives
\begin{equation}
Q_t=[H,W_{n+1}]+c(t)x[H,Q],\qquad \lambda_t=c(t),
\end{equation}
with time matrix $V_n+c(t)xH$. It is Hamiltonian with
\begin{equation}
H(t)=H_n+c(t)\int xS.
\end{equation}
Adding $c(t)xU$ instead gives $Q_t=[H,W_{n+1}]+c(t)(Q+xQ_x)$ and $\lambda_t=c(t)\lambda$, but generally loses Hamiltonianity for the fixed $J$. These two explicit families explain the distinction made in Section~\ref{sec:noniso}.

\section{Insertion traces and graded conserved quantities}\label{sec:gradedcharges}
\subsection{Insertion traces}
A degree-zero invariant form detects neutral scalar densities. It does not by itself exhaust the nonzero-degree conserved quantities found in \cite{AFI2026}. The graded-commutant construction of \cite{AFSV2026} suggests the following compatible extension.

\begin{proposition}\label{prop:insertion}
Let $C$ be a fixed homogeneous element of the extended associative algebra, independent of the fields and spectral parameter, which commutes with all neutral $U,W,A,\delta U$ used in Theorem~\ref{thm:continuous}. Then
\begin{equation}
\delta\int T(CWU_\lambda)
=\left(\partial_\lambda+\frac{\gamma}{\lambda}\right)
\int T(CW\delta U).
\end{equation}
The same statement holds for the pseudodifferential and discrete traces under their respective hypotheses. These functionals have degree $|C|$.
\end{proposition}
\begin{proof}
Repeat the constrained proof with $T(C\,\cdot)$ in place of $T$. Moving $C$ through a neutral element contributes $\omega(|C|,0)=1$. Thus every cancellation in the original proof remains valid; nondegeneracy of the inserted pairing is not required since the multiplier equations are already assumed.
\end{proof}
If $M\in\End(M)$ is a homogeneous graded commutant of the underlying color representation, then $1\otimes M$ commutes with every neutral coefficient-dressed representation element: the factor from crossing the coefficient cancels the factor from crossing the representation matrix. This supplies the hypothesis of Proposition~\ref{prop:insertion} when the Lax algebra lies in that representation.

Similarly, if $L_t=[B,L]$ and $[C,B]=[C,L]=0$, then
\begin{equation}
\frac{\dd}{\dd t}\mathcal T(CL^k)=\mathcal T(C[B,L^k])=0.
\end{equation}
A degree-$\mu$ Hamiltonian for a degree-zero Poisson bracket generates a degree-$\mu$ derivation. Unless $\mu=0$, it is not automatically an evolution with an ordinary neutral time. Graded conservation and neutral-time Hamiltonian generation are therefore different assertions.

\section{The \texorpdfstring{$\Z_3^2$}{Z3 squared}-graded color extension of \texorpdfstring{$\mathfrak{sl}(2)$}{sl(2)}}\label{sec:slcolor}
\subsection{The grading and commutation factor}
Following Section~4.2 of \cite{AFSV2026}, we take
\begin{equation}
\Gamma=\Z_3^2=\Z_3\times\Z_3.
\end{equation}
The color algebra has nine homogeneous generators and a cubic-root commutation factor.

Put $\zeta=e^{2\pi\mathrm i/3}$ and
\begin{equation}\label{eq:slomega}
\omega(\alpha,\beta)=\zeta^{\alpha_1\beta_2-\alpha_2\beta_1},\qquad
\sigma(\alpha,\beta)=\zeta^{\alpha_1\beta_2},\qquad
e_\alpha e_\beta=\sigma(\alpha,\beta)e_{\alpha+\beta}.
\end{equation}
All indices in this subsection are modulo three. Write
$D=\{(a,a):a\in\Z_3\}$, $A_+=\{(a,a+1):a\in\Z_3\}$,
and $A_-=\{(a,a-1):a\in\Z_3\}$. Then
\begin{equation}
\g=\bigoplus_{\alpha\in D}\C H^\alpha
 \oplus\bigoplus_{\alpha\in A_+}\C E_+^\alpha
 \oplus\bigoplus_{\alpha\in A_-}\C E_-^\alpha,
\qquad X^\alpha=e_\alpha\otimes X,
\end{equation}
where $H=\diag(1,-1)$, $E_+=e_{12}$, $E_-=e_{21}$. Its nonzero brackets are
\begin{equation}\label{eq:slcolorbrackets}
[H^\alpha,E_\pm^\beta]_\omega
 =\pm2\sigma(\alpha,\beta)E_\pm^{\alpha+\beta},\qquad
[E_+^\alpha,E_-^\beta]_\omega
 =\sigma(\alpha,\beta)H^{\alpha+\beta}.
\end{equation}
These are not obtained by selecting only commutators and anticommutators.

\subsection{The forms, Casimir, and loop extension}
On the six-dimensional graded representation with upper weights $D$ and lower weights $A_-$, the normalized forms of \cite{AFSV2026} can all be written in one formula:
\begin{equation}\label{eq:slthreeforms}
\eta^\mu(X^\alpha,Y^\beta)
 =c_\mu\sigma(\alpha,-\mu)\sigma(\alpha-\mu,\beta)
 \frac{\Tr_2(XY)}2\,\delta_{\alpha+\beta,\mu},
\quad \mu\in D,
\end{equation}
where $c_{00}=1$ and $c_{11}=c_{22}=\zeta$. In this normalization the graded commutants are $M^{-\mu}=c_\mu(e_{-\mu}\otimes I_2)$ acting on that representation. For example,
\begin{align}
\eta^{00}(H^{00},H^{00})&=1,&
\eta^{00}(H^{11},H^{22})&=\zeta^2,\\
\eta^{00}(E_+^{01},E_-^{02})&=\tfrac12,&
\eta^{00}(E_+^{12},E_-^{21})&=\tfrac\zeta2,&
\eta^{00}(E_+^{20},E_-^{10})&=\tfrac12.
\end{align}
All three forms are nondegenerate: each homogeneous generator has a unique complementary generator with a nonzero pairing. For the degree-zero form, Theorem~\ref{thm:gradedCasimir} gives
\begin{align}
C_{00}={}&(H^{00})^2+\zeta\{H^{11},H^{22}\}
 +2\{E_+^{01},E_-^{02}\}\notag\\
&+2\zeta^2\{E_+^{12},E_-^{21}\}
 +2\{E_+^{20},E_-^{10}\},
\end{align}
where braces here denote ordinary symmetrization. The other two Casimirs are obtained from the contraction characterization \eqref{eq:inverseFormTensor} using \eqref{eq:slthreeforms}; they have degrees $11$ and $22$, respectively. The loop central terms are fully specified by
\begin{equation}
\Omega_\mu(X^{\alpha}\lambda^m,Y^{\beta}\lambda^n)
 =m\delta_{m+n,0}\zeta^{\alpha_1\mu_2-\alpha_2\mu_1}
 \eta^\mu(X^\alpha,Y^\beta)c_\mu^{\rm cen}.
\end{equation}
The symbol $c_\mu^{\rm cen}$ denotes a central generator and is distinct from the numerical normalization $c_\mu$ in \eqref{eq:slthreeforms}.

\subsection{Six fields, resolvents, and explicit nonlinear equations}
For neutral coefficient-dressed color-group elements define the associative convolution
\begin{equation}\label{eq:slstar}
(a\star b)_\delta
 =\sum_{\alpha+\beta=\delta}
 \underbrace{\omega(\alpha,-\beta)\sigma(\alpha,\beta)}_{\sigma(\beta,\alpha)}
 a_\alpha b_\beta
 =\sum_{\alpha+\beta=\delta}\zeta^{\beta_1\alpha_2}a_\alpha b_\beta,
\quad |a_\alpha|=-\alpha.
\end{equation}
The neutral color-group coefficient algebra with this product is commutative. Indeed, coefficient reordering supplies the inverse commutation factor, and the two expressions in the reverse product agree. This commutativity does not imply that the separate $a_\alpha,b_\beta$ commute.

Set $\alpha_a=(a,a+1)$, $\beta_a=(a,a-1)$ and
\begin{equation}\label{eq:slLax}
U=\lambda H^{00}+Q,\qquad
Q=\sum_{a=0}^2(q_aE_+^{\alpha_a}+r_aE_-^{\beta_a}),
\quad |q_a|=-\alpha_a,\quad |r_a|=-\beta_a.
\end{equation}
With products interpreted through \eqref{eq:slstar}, the normalized stationary coefficients are
\begin{align}\label{eq:slW}
W_0&=H^{00},& W_1&=Q,\\
W_2&=\tfrac12H^{00}(Q_x-Q^2),&
W_3&=\tfrac14Q_{xx}-\tfrac12Q^3+\tfrac14[Q,Q_x].\notag
\end{align}
They follow by equating powers in $W_x=[U,W]$, with $W^2=I$. In particular, $W_2$ has Cartan degrees in $D$ and root degrees in $A_\pm$; the recursion stays inside the nine-dimensional color algebra. The polynomial Lax operator $V_2=\lambda^2H^{00}+\lambda Q+W_2$ gives
\begin{equation}
Q_{t_2}=\tfrac12H^{00}Q_{xx}-H^{00}Q^3.
\end{equation}
Write $S=q\star r=\sum_{c=0}^2S_ce_{(c,c)}$. Direct evaluation gives
\begin{align}\label{eq:slS}
S_0&=q_0r_0+\zeta q_1r_2+q_2r_1,\\
S_1&=\zeta q_0r_1+q_1r_0+q_2r_2,\\
S_2&=\zeta^2q_0r_2+\zeta^2q_1r_1+q_2r_0.
\end{align}
Here $|S_c|=-(c,c)$. The six component equations, with their multiplication order fixed, are
\begin{align}\label{eq:slSix}
(q_0)_{t_2}&=\tfrac12q_{0,xx}-S_0q_0-\zeta^2S_1q_2-\zeta^2S_2q_1,\\
(q_1)_{t_2}&=\tfrac12q_{1,xx}-S_0q_1-S_1q_0-\zeta S_2q_2,\\
(q_2)_{t_2}&=\tfrac12q_{2,xx}-S_0q_2-\zeta S_1q_1-S_2q_0,\\
(r_0)_{t_2}&=-\tfrac12r_{0,xx}+r_0S_0+\zeta r_2S_1+r_1S_2,\\
(r_1)_{t_2}&=-\tfrac12r_{1,xx}+r_1S_0+\zeta^2r_0S_1+\zeta^2r_2S_2,\\
(r_2)_{t_2}&=-\tfrac12r_{2,xx}+r_2S_0+r_1S_1+\zeta r_0S_2.
\end{align}
The factors $\zeta$ and $\zeta^2$ are indispensable color data.

Use $B=2\eta^{00}$, extended to coefficients; equivalently, take the coefficient of $e_{00}$ in the ordinary $2\times2$ matrix trace after the braided product. Put $d_0=1,d_1=\zeta,d_2=1$, with indices modulo three. The first three Hamiltonians are
\begin{align}\label{eq:slHamiltonians}
\mathcal H_0&=\int S_0\,\dd x,\\
\mathcal H_1&=\tfrac12\int\sum_{a=0}^2d_a q_{a,x}r_{-a}\,\dd x,\\
\mathcal H_2&=-\tfrac14\int\left(
 \sum_{a=0}^2d_aq_{a,x}r_{-a,x}+S_0^2+2\zeta^2S_1S_2\right)\dd x.
\end{align}
Every density has degree $00$. The constant color Poisson operator is explicitly
\begin{equation}\label{eq:slJ}
(q_a)_t=2d_a^{-1}\frac{\delta^L\mathcal H}{\delta r_{-a}},\qquad
(r_{-a})_t=-2d_a^{-1}\frac{\delta^L\mathcal H}{\delta q_a}.
\end{equation}
It is the coordinate form of $\ad_{H^{00}}$ under $B$, so it is skew with the color convention and satisfies Jacobi. Left variation of \eqref{eq:slHamiltonians}, using \eqref{eq:slomega}, gives respectively $(2q_a,-2r_a)$, $(q_{a,x},r_{a,x})$, and all six equations \eqref{eq:slSix}. For example,
\begin{equation}
(q_0)_{t_2}=2\frac{\delta^L\mathcal H_2}{\delta r_0}
 =\tfrac12q_{0,xx}-S_0q_0-\zeta^2S_1q_2-\zeta^2S_2q_1.
\end{equation}
In the variation of $S_1S_2$, moving the variation to the left accounts for the displayed cubic-root factors. Theorem~\ref{thm:Tudressing} constructs all higher local flows; \eqref{eq:generalJ2} supplies their formal compatible second bracket. The $\eta^{11}$ and $\eta^{22}$ insertion traces give additional charges of coefficient degrees $22$ and $11$, respectively, or neutral Hamiltonian descriptions after Theorem~\ref{thm:neutralize}.

\section{The \texorpdfstring{$\Z_2^2$}{Z2 squared}-graded extension of \texorpdfstring{$\mathfrak q(n)$}{q(n)}}\label{sec:qcolor}
\subsection{Four sectors, the commutant, and the degree-\texorpdfstring{$[11]$}{11} form}
Let $\Gamma=\Z_2^2$ with \eqref{eq:omegaTable}. Following \cite{AFSV2026}, let
\begin{equation}
\Theta_\alpha|\gamma\rangle=|\gamma+\alpha\rangle,
\qquad\Theta_\alpha\Theta_\beta=\Theta_{\alpha+\beta}.
\end{equation}
For an ordinary matrix $A\in M_n(\C)$ write
\begin{equation}
E^\alpha(A)=\Theta_\alpha\otimes A,\qquad
\g_\alpha=\{E^\alpha(A):A\in M_n(\C)\},\qquad
\mathfrak q_\omega(n)=\bigoplus_{\alpha\in\Gamma}\g_\alpha.
\end{equation}
This is the $4n^2$-dimensional color extension of \cite{AFSV2026}. Its element bracket is
\begin{equation}\label{eq:qbracket}
[E^\alpha(A),E^\beta(B)]_\omega
 =E^{\alpha+\beta}\bigl(AB-\omega(\alpha,\beta)BA\bigr).
\end{equation}
Indeed the forward and reverse matrix products are
$\Theta_{\alpha+\beta}\otimes AB$ and
$\Theta_{\alpha+\beta}\otimes BA$; subtracting with the color factor proves the formula directly.

Define $T_\nu|\gamma\rangle=\omega(\nu,\gamma)|\gamma+\nu\rangle$ and $M^\nu=T_\nu\otimes I_n$. Acting on $|\gamma\rangle$ gives
$\Theta_\alpha T_\nu=\omega(\alpha,\nu)T_\nu\Theta_\alpha$.
The nonzero normalized form is
\begin{equation}\label{eq:qeta}
\eta^{11}(E^\alpha(A),E^\beta(B))
 =\tfrac14\ctr(E^\alpha(A)M^{11}E^\beta(B))
 =\begin{cases}
 \omega(\alpha,11)\Tr(AB),&\alpha+\beta=11,\\
 0,&\alpha+\beta\ne11.
 \end{cases}
\end{equation}
To compute it, note that a diagonal color block occurs only for
$\alpha+\beta=11$. On that support,
$\frac14\ctr(\Theta_\alpha T_{11}\Theta_\beta)=\omega(\alpha,11)$,
while the ordinary matrix factor contributes $\Tr(AB)$.
The defining-representation forms $\eta^{00},\eta^{10},\eta^{01}$ vanish. The defining color trace alone therefore gives no Hamiltonians for this model.

Nondegeneracy follows directly on each sector. If $E^\alpha(A)$ pairs to zero with every element $E^{11-\alpha}(B)$, then
$\Tr(AB)=0$ for every matrix $B$, hence $A=0$. This proves nondegeneracy of the whole form.
For an explicit description of its Casimir, let $\Omega_{\rm tr}\in M_n(\C)\otimes M_n(\C)$ be characterized by
\begin{equation}
(\Tr(A\,\cdot)\otimes\id)\Omega_{\rm tr}=A
\qquad(A\in M_n(\C)).
\end{equation}
Then
\begin{align}\label{eq:qCasimirTensor}
\Omega_{11}={}&\bigl(E^{00}\otimes E^{11}+E^{11}\otimes E^{00}
 -E^{10}\otimes E^{01}-E^{01}\otimes E^{10}\bigr)\Omega_{\rm tr},\\
C_{11}={}&\operatorname{mult}(\Omega_{11}).\notag
\end{align}
Contracting the first tensor leg with $E^\alpha(A)$ through \eqref{eq:qeta} retains just the complementary sector. Its two signs multiply to
$\omega(\alpha,11)^2=1$, and the result is $E^\alpha(A)$.
Thus \eqref{eq:inverseFormTensor} holds; Theorem~\ref{thm:gradedCasimir} proves graded centrality by its element calculation.

The loop bracket is equally direct:
\begin{align}\label{eq:qLoopElements}
[E^\alpha(A)\lambda^m,E^\beta(B)\lambda^n]_\omega
={}&E^{\alpha+\beta}\bigl(AB-\omega(\alpha,\beta)BA\bigr)\lambda^{m+n}\notag\\
&+m\delta_{m+n,0}\delta_{\alpha+\beta,11}\Tr(AB)c_{11}.
\end{align}
Here the central factor is
$\omega(\alpha,11)\eta^{11}(E^\alpha(A),E^\beta(B))$;
its two color signs cancel on the supported degrees.
Changing $c_{11}$ to $-c_{11}$ gives the convention with $n$ in place of $m$ used for this example in \cite{AFSV2026}.

\subsection{A rectangular matrix hierarchy for arbitrary \texorpdfstring{$n\ge2$}{n at least 2}}
Choose $n=p+r$ with $p,r\ge1$ and
\begin{equation}
H=\Theta_{00}\otimes\diag(I_p,-I_r),\qquad
Q=\sum_{\alpha\in\Gamma}\Theta_\alpha\otimes
 \begin{pmatrix}0&A_\alpha\\B_\alpha&0\end{pmatrix},
\quad |A_\alpha|=|B_\alpha|=\alpha.
\end{equation}
Each coefficient is understood to stand to the left of its homogeneous generator, as in \eqref{eq:braided}; the display specifies the matrix entries and not an unbraided tensor multiplication. Here $A_\alpha$ is $p\times r$, $B_\alpha$ is $r\times p$. Introduce
\begin{equation}\label{eq:qstar}
(A\star B)_\delta
 =\sum_{\alpha+\beta=\delta}\omega(\alpha,\beta)A_\alpha B_\beta.
\end{equation}
This is an associative product, but in contrast with \eqref{eq:slstar} it is generally noncommutative. Let $S=A\star B$ and $R=B\star A$. Then \eqref{eq:slW}, interpreted in the associative color matrix envelope, yields
\begin{align}\label{eq:qflows}
(A_\delta)_{t_2}&=\tfrac12 A_{\delta,xx}
 -\sum_{\beta+\gamma=\delta}\omega(\beta,\gamma)S_\beta A_\gamma,\\
(B_\delta)_{t_2}&=-\tfrac12 B_{\delta,xx}
 +\sum_{\beta+\gamma=\delta}\omega(\beta,\gamma)R_\beta B_\gamma.
\end{align}
No relation $S=R$ is imposed. The constraints $H^2=I$ and $HQ+QH=0$ ensure that all resolvent coefficients remain in the color matrix algebra. For $n=1$ this nontrivial two-block slice does not exist; the construction is stated for $n\ge2$.

Take $\mu=11$, $\kappa=\kappa_{11}$ with $\kappa^2=1$, and
\begin{equation}
B_\kappa(X,Y)=\tfrac14T((\kappa M^{11})XY).
\end{equation}
For neutral matrices, $\frac14T(M^{11}P)$ is the ordinary matrix trace of the $[11]$ coefficient of $P$ after all products have been performed. Therefore
\begin{align}\label{eq:qHamiltonians}
\mathcal H_0&=\kappa\int\Tr_p S_{11}\,\dd x,\\
\mathcal H_1&=\tfrac\kappa2\int\Tr_p(A_x\star B)_{11}\,\dd x,\\
\mathcal H_2&=-\tfrac\kappa4\int\Tr_p\bigl((A_x\star B_x)_{11}
 +(S\star S)_{11}\bigr)\dd x.
\end{align}
The expressions without $\kappa$ have degree $11$; those displayed have degree $00$. Define left matrix gradients by
\begin{equation}
\delta\mathcal H=\int\sum_{\alpha\in\Gamma}
\left\{\Tr_p\bigl((\delta A_\alpha)\nabla^L_{A_\alpha}\mathcal H\bigr)
 +\Tr_r\bigl((\delta B_\alpha)\nabla^L_{B_\alpha}\mathcal H\bigr)\right\}\dd x.
\end{equation}
Thus the gradients have the transposed rectangular sizes, and every varied entry stands to the left. Put $p_\alpha=\omega(\alpha,11)$. The first Hamiltonian operator is
\begin{align}\label{eq:qJ}
(A_\alpha)_t&=2p_\alpha\kappa^{-1}
 \nabla^L_{B_{\alpha+11}}\mathcal H,\\
(B_\alpha)_t&=-2p_\alpha\kappa^{-1}
 \nabla^L_{A_{\alpha+11}}\mathcal H.
\end{align}
To derive it, pair an upper off-diagonal element with a lower off-diagonal variation using \eqref{eq:qeta} and \eqref{eq:elementCovector}. Only complementary color degrees contribute. The commutator with $H$ then multiplies the upper block by $2$ and the lower block by $-2$, giving \eqref{eq:qJ}. No degree-zero defining trace form has been assumed. Since $\kappa$ is a constant, the operator is constant; its Poisson property follows equivalently from the neutral invariant pairing and $\ad_H$. Equations \eqref{eq:qHamiltonians} generate the scaling flow, translation flow, and \eqref{eq:qflows}, respectively. All higher Hamiltonians and the reduced second operator follow from \eqref{eq:TuHamiltonians} and \eqref{eq:generalJ2} with this same $B_\kappa$.
The normalized leading element is isotropic for this pairing: $B_\kappa(H,H)=0$. Hence the normalization coefficient $\gamma=0$ is obtained from the dressing argument in Theorem~\ref{thm:Tudressing}, not by dividing by $B_\kappa(W,W)$.

\subsection{The complete eight-field \texorpdfstring{$\mathfrak q_\omega(2)$}{q(2)} calculation}
Set $p=r=1$, $A_\alpha=q_\alpha$, $B_\alpha=r_\alpha$. For compactness write $0=00$, $a=10$, $b=01$, $c=11$. Then
\begin{align}\label{eq:qS}
S_0&=q_0r_0-q_ar_a-q_br_b+q_cr_c,\\
S_a&=q_0r_a+q_ar_0-q_br_c-q_cr_b,\\
S_b&=q_0r_b+q_br_0-q_ar_c-q_cr_a,\\
S_c&=q_0r_c+q_cr_0+q_ar_b+q_br_a.
\end{align}
Define $R_\alpha$ by the same formulas with $q$ and $r$ interchanged in the displayed order. The four components of the product needed for the nonlinear equations are
\begin{equation}\label{eq:qPi}
\begin{pmatrix}\Pi_0(S,q)\\\Pi_a(S,q)\\\Pi_b(S,q)\\\Pi_c(S,q)\end{pmatrix}
=
\begin{pmatrix}
S_0q_0-S_aq_a-S_bq_b+S_cq_c\\
S_0q_a+S_aq_0-S_bq_c-S_cq_b\\
S_0q_b+S_bq_0-S_aq_c-S_cq_a\\
S_0q_c+S_cq_0+S_aq_b+S_bq_a
\end{pmatrix}.
\end{equation}
Consequently all eight equations are explicitly
\begin{equation}
q_{\alpha,t_2}=\tfrac12q_{\alpha,xx}-\Pi_\alpha(S,q),\qquad
r_{\alpha,t_2}=-\tfrac12r_{\alpha,xx}+\Pi_\alpha(R,r),
\quad \alpha\in\{0,a,b,c\}.
\end{equation}
Their nonlinear Hamiltonian becomes
\begin{equation}\label{eq:qH2eight}
\mathcal H_2=-\tfrac\kappa4\int
\left(\sum_{\alpha\in\Gamma}q_{\alpha,x}r_{\alpha+c,x}
 +2S_0S_c+2S_aS_b\right)\dd x.
\end{equation}
The $a$ and $b$ sectors commute with each other, so the last term is $2S_aS_b$, not zero. In particular these eight fields cannot be treated as four ordinary bosons and four indistinguishable fermions. Direct ordered left differentiation gives
\begin{equation}
2p_\alpha\kappa^{-1}\frac{\delta^L\mathcal H_2}{\delta r_{\alpha+c}}
 =\tfrac12q_{\alpha,xx}-\Pi_\alpha(S,q),\qquad
-2p_\alpha\kappa^{-1}\frac{\delta^L\mathcal H_2}{\delta q_{\alpha+c}}
 =-\tfrac12r_{\alpha,xx}+\Pi_\alpha(R,r).
\end{equation}
These identities check both the complementary-degree pairing and the placement of $\kappa$ in the Hamiltonian operator.
\section{The orthosymplectic color family}\label{sec:ospcolor}
\subsection{The four homogeneous blocks of \texorpdfstring{$\mathfrak{osp}_\omega(m|2n)$}{osp(m|2n)}}
We use the particular doubled color extension in Section~5 of \cite{AFSV2026}, with $m,n\ge1$ and $\omega$ from \eqref{eq:omegaTable}. The defining space has degree order $00,11,01,10$ and block sizes $m,m,2n,2n$. Its homogeneous decomposition is encoded by
\begin{equation}\label{eq:ospBlock}
X=\begin{pmatrix}
A^{00}&A^{11}&A^{01}&A^{10}\\
A^{11}&A^{00}&A^{10}&A^{01}\\
C^{01}&C^{10}&C^{00}&C^{11}\\
C^{10}&C^{01}&C^{11}&C^{00}
\end{pmatrix}
 =X^{00}+X^{10}+X^{01}+X^{11}.
\end{equation}
Here $A^{00},A^{11}$ are orthogonal blocks, $C^{00},C^{11}$ are symplectic blocks, and the odd rectangular blocks satisfy
\begin{align}\label{eq:ospConstraints}
A^\nu B_m+B_m(A^\nu)^T&=0,&
C^\nu G_{2n}+G_{2n}(C^\nu)^T&=0,&&\nu=00,11,\\
C^{01}&=-G_{2n}(A^{01})^TB_m,&
C^{10}&=G_{2n}(A^{10})^TB_m,\notag
\end{align}
where
\begin{equation}
B_{2\ell}=\begin{pmatrix}0&I_\ell\\I_\ell&0\end{pmatrix},\quad
B_{2\ell+1}=\begin{pmatrix}0&I_\ell&0\\I_\ell&0&0\\0&0&1\end{pmatrix},\quad
G_{2n}=\begin{pmatrix}0&-I_n\\I_n&0\end{pmatrix}.
\end{equation}
Each sector is obtained by retaining only blocks of that degree. In particular
\begin{align}
\dim\g_{00}=\dim\g_{11}&=\tfrac12m(m-1)+n(2n+1),\\
\dim\g_{10}=\dim\g_{01}&=2mn.
\end{align}
The full dimension is $(m+2n)^2-m+2n$, twice the dimension of the ordinary Lie superalgebra. The two odd sectors have different lower-left signs in \eqref{eq:ospConstraints}; identifying them destroys color closure.

The nontrivial commutant and the normalized forms from \cite{AFSV2026} are
\begin{equation}\label{eq:ospM}
M^{11}=\begin{pmatrix}
0&I_m&0&0\\I_m&0&0&0\\0&0&0&-I_{2n}\\0&0&-I_{2n}&0
\end{pmatrix},\qquad
\eta^{00}(X,Y)=\tfrac14\ctr(XY),\quad
\eta^{11}(X,Y)=\tfrac14\ctr(XM^{11}Y).
\end{equation}
Both forms are nondegenerate in this family. The $00$ form pairs each sector with itself; it is symmetric on $00,11$ and skew-symmetric on $10,01$. The $11$ form pairs $00$ with $11$ and $10$ with $01$; the resulting pairings are symmetric by \eqref{eq:etaSym}. Their contraction tensors give $C_{00},C_{11}$ by \eqref{eq:gradedCasimir}, and their loop algebra has the two central terms
\begin{equation}\label{eq:ospCocycle}
m\delta_{m+\ell,0}\left(
 \eta^{00}(X_\alpha,Y_\beta)c_{00}
 +(-1)^{\alpha_1+\alpha_2}\eta^{11}(X_\alpha,Y_\beta)c_{11}
 \right).
\end{equation}
In this formula $m,\ell$ are Laurent exponents, unrelated to the orthogonal dimension parameter.

\subsection{Element formulas for arbitrary orthosymplectic rank}
Choose a regular degree-$00$ Cartan matrix $H$ whose $A^{00}$ block is
$\diag(h_1,\ldots,h_\ell,-h_1,\ldots,-h_\ell)$, with one additional zero for odd $m$, and whose $C^{00}$ block is
$\diag(k_1,\ldots,k_n,-k_1,\ldots,-k_n)$. Repeat these blocks as in \eqref{eq:ospBlock}. Regularity means that every nonzero root has nonzero value on $H$. Let
\begin{equation}
\mathfrak h=\ker\ad_H,\quad \mathfrak m=\im\ad_H,\quad
\mathcal R=(\ad_H|_{\mathfrak m})^{-1},\qquad
U=\lambda H+Q,\quad Q\in(\A\otimes\mathfrak m)_0.
\end{equation}
For each homogeneous root element $X$ with $[H,X]_\omega=\nu X$, the inverse acts as $\mathcal R(uX)=\nu^{-1}uX$ when $\nu\ne0$. The first coefficients of the normalized $H$ branch are
\begin{align}\label{eq:ospWgeneral}
W_0&=H,&W_1&=Q,\\
W_2^{\mathfrak m}&=\mathcal RQ_x,&
D_2:=W_2^{\mathfrak h}&=\tfrac12\pi_{\mathfrak h}[Q,\mathcal RQ],\notag\\
W_3^{\mathfrak m}
 &=\mathcal R\left(\mathcal RQ_{xx}
 -\pi_{\mathfrak m}[Q,\mathcal RQ_x]-[Q,D_2]\right).\notag
\end{align}
In particular,
\begin{equation}\label{eq:ospGeneralFlow}
Q_{t_2}=\mathcal RQ_{xx}
 -\pi_{\mathfrak m}[Q,\mathcal RQ_x]-[Q,D_2].
\end{equation}
The middle term generally does not vanish in an orthosymplectic algebra. Keeping only the cubic nonlinearities of an ordinary two-block AKNS formula would miss the odd quadratic derivative terms.

These are explicit finite element formulas at every rank. For example, take homogeneous eigenvectors $X,Y$ with nonzero weights $\nu,\sigma$ and neutral elements $uX,vY$. Then
\begin{align}\label{eq:ospElementProducts}
[uX,\mathcal R(vY)]
 &=\frac{\omega(|X|,-|Y|)}{\sigma}uv[X,Y]_\omega,\\
[uX,\mathcal R(v_xY)]
 &=\frac{\omega(|X|,-|Y|)}{\sigma}uv_x[X,Y]_\omega.\notag
\end{align}
The Cartan projection retains this bracket only when $\nu+\sigma=0$; the complementary projection retains the nonzero-weight part. Applying these two rules directly to the four blocks \eqref{eq:ospBlock} evaluates $D_2$ and the entire nonlinear flow. Closure follows because brackets and the spectral projections preserve the specified orthosymplectic color algebra.

Use $B=-2\eta^{00}=-\tfrac12\ctr(XY)$ with its braided extension. In an arbitrary invariant pairing notation, the first Hamiltonians can be written without unsolved integrals as
\begin{align}\label{eq:ospHgeneral}
\mathcal H_0={}&\tfrac12\int B(Q,Q)\,\dd x,\\
\mathcal H_1={}&\tfrac12\int B(Q,\mathcal RQ_x)\,\dd x,\\
\mathcal H_2={}&\int\left\{
 \tfrac12B(Q,\mathcal R^2Q_{xx})
 -\tfrac13B\bigl(Q,\mathcal R\pi_{\mathfrak m}[Q,\mathcal RQ_x]\bigr)
 \right.\notag\\
&\left.\hspace{23mm}
 -\tfrac18B\bigl(Q,\mathcal R[Q,\pi_{\mathfrak h}[Q,\mathcal RQ]]\bigr)
 \right\}\dd x.
\end{align}
The pairing in these formulas is evaluated on homogeneous elements by
\begin{equation}
B(uX,vY)=-\tfrac12\omega(|X|,-|Y|)uv\,\ctr(XY),
\qquad |u|=-|X|,\quad |v|=-|Y|,
\end{equation}
and extended by bilinearity. Thus every product is calculated with its color factor while the Hamiltonians are expressed directly in terms of $Q$. Their gradients are $Q$, $\mathcal RQ_x$, and $W_3^{\mathfrak m}$, respectively.

\begin{proof}[Derivation of the coefficients and Hamiltonians]
At orders $\lambda^0$ and $\lambda^{-1}$ of the stationary equation one finds $W_1=Q$ and $W_2^{\mathfrak m}=\mathcal RQ_x$. In the normalized dressing, $S_1=-\mathcal RQ$. Expanding $e^SHe^{-S}$ to second order gives
$W_2^{\mathfrak h}=\frac12\pi_{\mathfrak h}[Q,\mathcal RQ]$.
Equivalently, the Cartan part of
$[Q_x,\mathcal RQ]$ equals that of $[Q,\mathcal RQ_x]$ because the contributing root weights are opposite; hence differentiating this expression gives the stationary Cartan equation. The next coefficient immediately yields \eqref{eq:ospWgeneral}.

The trace identity establishes that $W_3^{\mathfrak m}$ is an exact variational gradient. Its parts have degrees one, two, and three in the fields. Apply the variational homotopy formula
$\mathcal H_2=\int\!\int_0^1B(Q,W_3^{\mathfrak m}[sQ])\dd s\,\dd x$.
The integrals $1/2,1/3,1/4$ give \eqref{eq:ospHgeneral}, with the additional $1/2$ from $D_2$. This also explains why an ordinary cubic AKNS density is insufficient for the general root splitting.
\end{proof}
The first Poisson operator acts directly as $J_1(Z)=[H,Z]$, with gradients characterized by \eqref{eq:elementHamiltonian} for $\mu=0$. The second is \eqref{eq:generalJ2}, including its local $-\pi_{\mathfrak m}\ad_Q$ term. Theorem~\ref{thm:Tucommute} and Proposition~\ref{prop:generalLenard} give locality, commutativity, involution, and the formal compatible Poisson pencil. The same matrix flows have a second Hamiltonian description using $-2\kappa_{11}\eta^{11}$ in the precise inserted sense of \eqref{eq:Bkappa}; their unneutralized Hamiltonians have degree $11$.

\subsection{The two Hamiltonian pencils in common covector coordinates}
\label{subsec:osp-common-pencils}

Retain the homogeneous slice and the fixed formal inverse derivative of
\eqref{eq:generalJ2}. Adjoin the constant unit
\(\kappa=\kappa_{11}\) as in \eqref{eq:Kleinunit}, with \(\kappa^2=1\).
Use \(M=M^{11}\) from \eqref{eq:ospM} and set \(C=\kappa\otimes M\).
For neutral elements, use the same trace normalization on both forms:
\begin{equation}\label{eq:osp-common-forms}
 B_0(X,Y)=-\tfrac12 T(XY),\qquad
 B_{11}(X,Y)=-\tfrac12 T(CXY).
\end{equation}
These are the braided extensions of the two forms of
\eqref{eq:ospM}, with the common factor \(-2\) relative to the
normalized \(\eta^{00},\eta^{11}\). The second one uses the
insertion prescription \eqref{eq:Bkappa}, not scalar extension of an
ungraded form without crossings.

\begin{proposition}\label{prop:osp-common-pencils}
On the neutral extended slice, the two Hamiltonian descriptions,
expressed in the covector coordinates of \(B_0\), use \(J_i\) and
\(J_iS\), respectively, where \(S(X)=CX\) and \(i=1,2\).
The projections \(E_\pm=(1\pm S)/2\) separate two commuting
ideals and decompose \(J_i\) into two operators \(J_{i,\pm}\).
For any constants \(a,b,c,d\), the operator
\begin{equation}\label{eq:osp-four-combination}
 aJ_1+bJ_2+cJ_1S+dJ_2S
\end{equation}
is Poisson on that same formal domain. On the two factors it is
\((a\pm c)J_{1,\pm}+(b\pm d)J_{2,\pm}\).
If both factors of the slice are nonzero, the pairing
\(aB_0+bB_{11}\) is nondegenerate precisely when
\((a+b)(a-b)\ne0\).
\end{proposition}

\begin{proof}
Let \(X_\alpha\) have color \(\alpha\) and let \(u\) have degree
\(-\alpha\). In the braided product,
\begin{align*}
 C(uX_\alpha)
   &=\omega(11,-\alpha)\kappa u(MX_\alpha)
     =\kappa u(X_\alpha M),\\
 (uX_\alpha)C
   &=\omega(\alpha,11)u\kappa(X_\alpha M)
     =\kappa u(X_\alpha M).
\end{align*}
The first cancellation uses the commutation factor of \(M\) with
\(X_\alpha\), and the second uses that of \(\kappa\) with \(u\).
Thus \(C\) commutes with neutral elements. Left multiplication by
\(M\) exchanges \(A^{00},A^{11}\), and exchanges \(C^{00},C^{11}\)
with a minus sign. These operations preserve the two even
constraints in \eqref{eq:ospConstraints}. In the odd sectors the
upper blocks \(A^{01},A^{10}\) are exchanged, while the lower
blocks \(C^{01},C^{10}\) are exchanged with a minus sign.
For instance, the lower block accompanying an original
\(A^{01}\) becomes \(-C^{01}=G_{2n}(A^{01})^TB_m\), exactly
the relation for the new \(10\) sector. The reverse exchange
gives \(-C^{10}=-G_{2n}(A^{10})^TB_m\).
The coefficient \(\omega(11,-\alpha)\kappa u\) multiplies the
entire matrix in either case and gives a neutral result.

Now \(C^2=1\) because \(\omega(11,11)=1\), \(\kappa^2=1\)
and \(M^2=I\). Trace cyclicity and centrality on neutral
elements give
\[
 B_{11}(X,Y)=B_0(SX,Y)=B_0(X,SY),\qquad
 S[X,Y]=[SX,Y]=[X,SY].
\]
In particular \(S\) is self-adjoint for \(B_0\).
For \(X_\pm=E_\pm X\), \(Y_\pm=E_\pm Y\), the identities
give \(S[X_+,Y_-]=[X_+,Y_-]=-[X_+,Y_-]\);
hence the mixed bracket is zero. The same identities give
\([X_\pm,Y_\pm]\in\operatorname{im} E_\pm\), and
self-adjointness gives \(B_0(X_+,Y_-)=0\).
The restrictions of \(B_0\) are nondegenerate, with
\(B_{11}=\pm B_0\) on the respective factors. This proves
the pairing criterion.

As \(S\) commutes with \(\ad_H\), both its kernel and its
image are \(S\)-stable and their projections commute with
\(E_\pm\). The projections are constant, so they also commute
with \(D_x\) and with the fixed \(D_x^{-1}\) on the constraint
space, using the same integration convention on each factor.
It follows separately for the local and nonlocal terms that
\begin{align*}
 E_\pm D_xZ &= D_xZ_\pm,\\
 E_\pm\pi_{\mathfrak m}[Q,Z]
     &=\pi_{\mathfrak m}[Q_\pm,Z_\pm],\\
 E_\pm\pi_{\mathfrak m}
       [Q,D_x^{-1}\pi_{\mathfrak h}[Q,Z]]
     &=\pi_{\mathfrak m}
       [Q_\pm,D_x^{-1}\pi_{\mathfrak h}[Q_\pm,Z_\pm]] .
\end{align*}
Also \(E_\pm[H,Z]=[H,Z_\pm]\). Thus each projected operator
depends only on the fields on its own factor, with no mixed
variational term.

Write the two gradients of the same functional \(F\) as
\(\nabla_0 F,\nabla_{11}F\). Since the variation can be arbitrary
on the extended slice, \eqref{eq:osp-common-forms} gives
\[
 \int B_0(\nabla_0 F,\delta Q)\,\dd x
   =\int B_0(S\nabla_{11}F,\delta Q)\,\dd x
 \quad\Longrightarrow\quad
 \nabla_{11}F=S\nabla_0F .
\]
Consequently \(J_i\nabla_{11}F=J_iS\nabla_0F\), as required.
To verify the Poisson assertion, pull back functionals of
one factor along \(Q\mapsto Q_\pm\). By the displayed
operator formulas the bracket of pullbacks for \(J_2+zJ_1\)
is the pullback of the bracket on that factor.
Thus Proposition~\ref{prop:generalLenard} gives Jacobi
for each factor pencil; the same restriction applies to
the constant \(J_1\). Since the coefficients on one factor
have zero variation with respect to the other, the mixed
terms in the Jacobi identity of the sum vanish.
This proves \eqref{eq:osp-four-combination}.
\end{proof}

In particular the projected tensors \(J_iE_\pm\) are defined
even at the singular choices \(a=\pm b\) of the combined
pairing; one does not invert that pairing. Equivalently,
\(B_\pm=(B_0\pm B_{11})/2\) retains only the corresponding
factor. These conclusions concern neutral functionals on
the extended formal domain. They neither imply a bracket
on periodic fields with untreated zero modes nor establish
a degree-\([11]\) Poisson bracket over the unextended
coefficient algebra.

\subsection{The ten-generator algebra and its two quadratic Casimirs}
For $m=n=1$, use the basis of the super-Liouville and loop-extension constructions \cite{Liouville,AFI2026}:
\begin{equation}\label{eq:ospDegreeBasis}
\begin{array}{c|c|c}
\text{color sector}&\text{basis}&\ad_{K_0}\text{ weights}\\\hline
\g_{00}&K_0,K_+,K_-&0,2,-2\\
\g_{11}&L_0,L_+,L_-&0,2,-2\\
\g_{10}&P_+,P_-&1,-1\\
\g_{01}&Q_+,Q_-&1,-1
\end{array}
\end{equation}
Besides the $\mathfrak{sl}(2)$ relations, the nonzero brackets are
\begin{align}\label{eq:ospRelations}
[L_0,L_\pm]&=\pm2K_\pm,&[L_+,L_-]&=K_0,\\
[K_0,L_\pm]&=\pm2L_\pm,&[K_\pm,L_\mp]&=\pm L_0,&
[L_0,K_\pm]&=\pm2L_\pm,\notag\\
[K_0,P_\pm]&=\pm P_\pm,&[K_\pm,P_\mp]&=-P_\pm,\notag\\
[K_0,Q_\pm]&=\pm Q_\pm,&[K_\pm,Q_\mp]&=-Q_\pm,\notag\\
\{P_\pm,L_0\}&=\pm\mathrm iQ_\pm,&
\{P_\pm,L_\mp\}&=-\mathrm iQ_\mp,\notag\\
\{Q_\pm,L_0\}&=\mp\mathrm iP_\pm,&
\{Q_\pm,L_\mp\}&=\mathrm iP_\mp,\notag\\
\{P_\pm,P_\pm\}&=\pm2K_\pm,&
\{P_+,P_-\}&=K_0,\notag\\
\{Q_\pm,Q_\pm\}&=\pm2K_\pm,&
\{Q_+,Q_-\}&=K_0,\notag\\
[P_\pm,Q_\pm]&=\pm2\mathrm iL_\pm,&
[P_\pm,Q_\mp]&=\mathrm iL_0.\notag
\end{align}
Braces occur exactly where $\omega=-1$; brackets occur where $\omega=1$. The full homogeneous relation is always $[X,Y]_\omega=XY-\omega(|X|,|Y|)YX$.

To relate this presentation directly to \eqref{eq:ospBlock}, use $C^{00}=\sigma_3,\sigma_+,\sigma_-$ for $K_0,K_+,K_-$, use their negatives in $C^{11}$ for $L_0,L_+,L_-$, use $A^{10}=\mathrm i(0,1),\mathrm i(1,0)$ for $P_+,P_-$, and use $A^{01}=(0,1),(1,0)$ for $Q_+,Q_-$. The remaining blocks are fixed by \eqref{eq:ospConstraints}. This gives a concrete $6\times6$ realization of every relation in \eqref{eq:ospRelations}.

With $B=-\frac12\ctr$ in this realization, its nonzero pairings are
\begin{equation}\label{eq:ospMetric}
\begin{gathered}
B(K_0,K_0)=B(L_0,L_0)=2,\qquad
B(K_+,K_-)=B(L_+,L_-)=1,\\
B(P_+,P_-)=B(Q_+,Q_-)=2,\qquad
B(P_-,P_+)=B(Q_-,Q_+)=-2,
\end{gathered}
\end{equation}
together with the symmetric partners of the even entries. For example, invariance requires
$B(P_+,P_-)=B([K_0,P_+],P_-)=B(K_0,\{P_+,P_-\})=2$,
which fixes a frequently consequential factor of two. Its quadratic Casimir is
\begin{align}\label{eq:ospCasimir0}
C_0={}&\tfrac12(K_0^2+L_0^2)
 +\{K_+,K_-\}+\{L_+,L_-\}\notag\\
&+\tfrac12(P_-P_+-P_+P_-+Q_-Q_+-Q_+Q_-).
\end{align}
For the degree-$11$ form $\widetilde B^{11}(X,Y)=-\frac12\ctr(XM^{11}Y)$, the independent nonzero entries are
\begin{equation}\label{eq:ospMetric11}
\begin{gathered}
\widetilde B^{11}(K_0,L_0)=2,\qquad
\widetilde B^{11}(K_+,L_-)=\widetilde B^{11}(K_-,L_+)=1,\\
\widetilde B^{11}(P_+,Q_-)=-2\mathrm i,\qquad
\widetilde B^{11}(P_-,Q_+)=2\mathrm i.
\end{gathered}
\end{equation}
All their reverse pairings are equal. Thus a corresponding graded Casimir is
\begin{align}\label{eq:ospCasimir11}
C_{11}={}&\tfrac12\{K_0,L_0\}
 +\{K_+,L_-\}+\{K_-,L_+\}\notag\\
&+\tfrac{\mathrm i}2\bigl(\{P_+,Q_-\}-\{P_-,Q_+\}\bigr).
\end{align}
Here, as in \eqref{eq:ospCasimir0}, braces denote products symmetrized in the enveloping algebra. The element \eqref{eq:ospCasimir11} graded-commutes with $P_\pm,Q_\pm$, meaning that it anticommutes with them. The loop central extensions follow by inserting \eqref{eq:ospMetric} and \eqref{eq:ospMetric11} into \eqref{eq:centralLoop}.

\subsection{An explicit eight-field Hamiltonian hierarchy}
Take the homogeneous spectral slice
\begin{equation}\label{eq:osp8Lax}
U=\lambda K_0+Q,\qquad
Q=qK_++rK_-+sL_++tL_-
 +\theta_+P_++\theta_-P_-+\psi_+Q_++\psi_-Q_-.
\end{equation}
The letter $Q$ on the left denotes the whole potential; $Q_\pm$ on the right denote basis generators. The field degrees are
\begin{equation}
|q|=|r|=00,\quad |s|=|t|=11,\quad
|\theta_\pm|=10,\quad |\psi_\pm|=01.
\end{equation}
All jets have their field's degree. Thus $\theta_\pm^2=\psi_\pm^2=0$,
$\theta_\epsilon\psi_\delta=\psi_\delta\theta_\epsilon$, and
$s\theta_\epsilon=-\theta_\epsilon s$, $s\psi_\epsilon=-\psi_\epsilon s$; the same holds with $t$.

On this slice the projections can be seen directly in the fields.
For a homogeneous coefficient \(u\) dressing the indicated generator,
the matrices in \eqref{eq:ospM} and the block presentation above give
\begin{align*}
 S(uK_j)&=\kappa uL_j,& S(uL_j)&=\kappa uK_j,
          &&j=0,+,-,\\
 S(uP_\epsilon)&=-\mathrm i\kappa uQ_\epsilon,&
 S(uQ_\epsilon)&=\mathrm i\kappa uP_\epsilon,
          &&\epsilon=+,- .
\end{align*}
For example, at the matrix level \(MP_\epsilon=\mathrm iQ_\epsilon\)
and \(MQ_\epsilon=-\mathrm iP_\epsilon\). In the neutral products
the additional crossing factor is \(\omega(11,10)=\omega(11,01)=-1\),
so both signs are reversed. By contrast, the crossings in the
\(K_j,L_j\) calculation are \(+1\).
Thus the \(K_+\)-coefficient of \(E_\pm Q\) is
\((q\pm\kappa s)/2\), while its \(P_\epsilon\)-coefficient is
\((\theta_\epsilon\pm\mathrm i\kappa\psi_\epsilon)/2\).
The new coordinates therefore depend on the color commutation
factor, even though the projected operator formulas are written
with neutral brackets.

The same ten-generator algebra is used in
\cite[\S5, Theorems~1--2]{AFIVCH2026} for a four-field
Camassa--Holm momentum system. There the Hamiltonian pair
has degree \([00]\), and functionals of degrees \([00]\)
and \([11]\) are shown to be in mutual involution for that pair.
A Poisson bracket of degree \([11]\) is proposed in their
concluding remarks, not established there. Proposition~\ref{prop:osp-common-pencils}
instead compares two neutral descriptions of the present
homogeneous hierarchy over the extended coefficient algebra.
It asserts neither a reduction to their momentum system
nor a construction of the proposed \([11]\) bracket.

Introduce the homogeneous quadratic expressions
\begin{align}\label{eq:ospABEF}
A&=qr+st,& |A|&=00,& B_1&=qt+rs,& |B_1|&=11,\\
E&=\theta_+\theta_-+\psi_+\psi_-,&|E|&=00,&
F_1&=\mathrm i(\theta_-\psi_+-\theta_+\psi_-),&|F_1|&=11,\notag\\
h&=-\tfrac12A+E,& |h|&=00,&
\ell&=-\tfrac12B_1+F_1,&|\ell|&=11.\notag
\end{align}
These names are local to this example. The exact second resolvent coefficient is
\begin{align}\label{eq:ospW2eight}
W_2={}&\tfrac12q_xK_+-\tfrac12r_xK_-
 +\tfrac12s_xL_+-\tfrac12t_xL_-\notag\\
&+\theta_{+,x}P_+-\theta_{-,x}P_-
 +\psi_{+,x}Q_+-\psi_{-,x}Q_-+hK_0+\ell L_0.
\end{align}
For instance, the $P_+,P_-$ terms in
$\frac12\pi_{\mathfrak h}[Q,\mathcal RQ]$ produce
$+\theta_+\theta_-K_0$, because
$\omega(10,10)=-1$ and $\{P_+,P_-\}=K_0$.
The mixed $P,Q$ terms give
$\mathrm i(\theta_-\psi_+-\theta_+\psi_-)L_0$ because
$\omega(10,01)=1$. These are independent checks of the two different kinds of color sign.

The polynomial $V_2=\lambda^2K_0+\lambda Q+W_2$ yields the following eight equations, where the evolution parameter is denoted by $\tau=t_2$ to avoid conflict with the field $t$:
\begin{align}\label{eq:osp8even}
q_\tau={}&\tfrac12q_{xx}+2hq+2\ell s
 +2\theta_+\theta_{+,x}+2\psi_+\psi_{+,x},\\
r_\tau={}&-\tfrac12r_{xx}-2hr-2\ell t
 +2\theta_-\theta_{-,x}+2\psi_-\psi_{-,x},\\
s_\tau={}&\tfrac12s_{xx}+2hs+2\ell q
 +2\mathrm i(\theta_{+,x}\psi_+-\theta_+\psi_{+,x}),\\
t_\tau={}&-\tfrac12t_{xx}-2ht-2\ell r
 +2\mathrm i(\theta_{-,x}\psi_--\theta_-\psi_{-,x}),
\end{align}
\begin{align}\label{eq:osp8odd}
(\theta_+)_\tau={}&\theta_{+,xx}-q\theta_{-,x}-\tfrac12q_x\theta_-
 -\mathrm i s\psi_{-,x}-\tfrac{\mathrm i}2s_x\psi_-
 -\tfrac12A\theta_+-\tfrac{\mathrm i}2B_1\psi_+,\\
(\theta_-)_\tau={}&-\theta_{-,xx}+r\theta_{+,x}+\tfrac12r_x\theta_+
 +\mathrm i t\psi_{+,x}+\tfrac{\mathrm i}2t_x\psi_+
 +\tfrac12A\theta_-+\tfrac{\mathrm i}2B_1\psi_-,\\
(\psi_+)_\tau={}&\psi_{+,xx}-q\psi_{-,x}-\tfrac12q_x\psi_-
 +\mathrm i s\theta_{-,x}+\tfrac{\mathrm i}2s_x\theta_-
 -\tfrac12A\psi_++\tfrac{\mathrm i}2B_1\theta_+,\\
(\psi_-)_\tau={}&-\psi_{-,xx}+r\psi_{+,x}+\tfrac12r_x\psi_+
 -\mathrm i t\theta_{+,x}-\tfrac{\mathrm i}2t_x\theta_+
 +\tfrac12A\psi_--\tfrac{\mathrm i}2B_1\theta_-.
\end{align}
Every equation is homogeneous in its indicated color degree. In particular, a term such as $s\psi_{-,x}$ has degree $11+01=10$, exactly the degree of $\theta_+$.

The ordered coordinate vector is
$u=(q,r,s,t,\theta_+,\theta_-,\psi_+,\psi_-)^T$.
Its first Poisson operator, acting on ordered left covectors, is
\begin{equation}\label{eq:osp8J}
J_1^{\rm coord}=\diag\left(
\begin{pmatrix}0&2\\-2&0\end{pmatrix},
\begin{pmatrix}0&2\\-2&0\end{pmatrix},
\begin{pmatrix}0&\tfrac12\\\tfrac12&0\end{pmatrix},
\begin{pmatrix}0&\tfrac12\\\tfrac12&0\end{pmatrix}\right).
\end{equation}
The symmetric odd blocks are required by color skew-symmetry, since
$\omega(10,10)=\omega(01,01)=-1$. The Hamiltonians are
\begin{align}\label{eq:osp8H01}
\mathcal H_0&=\int(A-2E)\,\dd x,\\
\mathcal H_1&=\int\left\{\tfrac12(q_xr+s_xt)
 -2\theta_{+,x}\theta_--2\psi_{+,x}\psi_-\right\}\dd x,
\end{align}
and $\mathcal H_2=\int h_2\dd x$, where an entirely local density is
\begin{align}\label{eq:osp8H2}
h_2={}&-\tfrac14(q_xr_x+s_xt_x)
 +2\theta_{+,x}\theta_{-,x}+2\psi_{+,x}\psi_{-,x}\notag\\
&-\tfrac14(A^2+B_1^2)+AE+B_1F_1\notag\\
&+r(\theta_+\theta_{+,x}+\psi_+\psi_{+,x})
 -q(\theta_-\theta_{-,x}+\psi_-\psi_{-,x})\notag\\
&+\mathrm i s(\theta_-\psi_{-,x}-\theta_{-,x}\psi_-)
 +\mathrm i t(\theta_{+,x}\psi_+-\theta_+\psi_{+,x}).
\end{align}
All products have their displayed order; every summand has degree $00$.

\begin{proposition}[Hamiltonian verification of all eight equations]\label{prop:osp8Hamilton}
For the color coefficient algebra just specified,
\begin{equation}
u_{t_j}=J_1^{\rm coord}\frac{\delta^L\mathcal H_j}{\delta u},
\qquad j=0,1,2,
\end{equation}
where $t_0$ gives $[K_0,Q]$, $t_1$ gives $Q_x$, and $t_2$ gives \eqref{eq:osp8even}--\eqref{eq:osp8odd}. The whole normalized hierarchy is Hamiltonian and has the formal second operator \eqref{eq:generalJ2}.
\end{proposition}
\begin{proof}
The metric \eqref{eq:ospMetric} identifies left covectors with root-space gradients. For example,
$\delta^L\mathcal H/\delta\theta_-=2(\nabla\mathcal H)_{P_+}$ and
$\delta^L\mathcal H/\delta\theta_+=-2(\nabla\mathcal H)_{P_-}$.
Applying $\ad_{K_0}$ proves the odd blocks of \eqref{eq:osp8J}; the even blocks follow in the same way. This operator is constant and has the correct color skew-symmetry, so its Jacobi identity has no field-dependent terms.

Substitution of \eqref{eq:ospW2eight} into
$V_{2,x}-[U,V_2]$ yields \eqref{eq:osp8even}--\eqref{eq:osp8odd}, with the Cartan components cancelling. Substitution in \eqref{eq:ospHgeneral} and integration by parts gives \eqref{eq:osp8H2}. For an explicit even-gradient check,
\begin{align}
2\frac{\delta^L\mathcal H_2}{\delta r}
={}&\tfrac12q_{xx}-Aq-B_1s+2Eq+2F_1s\notag\\
&+2\theta_+\theta_{+,x}+2\psi_+\psi_{+,x}=q_\tau.
\end{align}
An odd-gradient check gives
\begin{align}
\tfrac12\frac{\delta^L\mathcal H_2}{\delta\theta_-}
={}&\theta_{+,xx}-q\theta_{-,x}-\tfrac12q_x\theta_-
 -\mathrm i s\psi_{-,x}-\tfrac{\mathrm i}2s_x\psi_-\notag\\
&-\tfrac12A\theta_+-\tfrac{\mathrm i}2B_1\psi_+.
\end{align}
The other six derivatives follow by the same left-order convention. These checks also detect the sign that would be lost by imposing ordinary super anticommutation between $\theta$ and $\psi$.
The all-order statement follows from the normalized dressing and trace identity with the nondegenerate metric \eqref{eq:ospMetric}; the second Poisson operator is its formal current-algebra Dirac reduction, not a consequence of the eight equations alone.
\end{proof}

\subsection{A super-AKNS reduction and its Hamiltonian density}\label{sec:ospSuperReduction}
The comparison with ordinary Lie superalgebras can be made explicit within the eight-field system. Retain the generators $K_0,K_\pm,P_\pm$ and set
\begin{equation}\label{eq:ospSuperSlice}
s=t=\psi_+=\psi_-=0.
\end{equation}
Their degrees lie in $\{[00],[10]\}$, where the dot-product factor is the ordinary super factor. Equations \eqref{eq:ospRelations} show directly that these five generators form an $\mathfrak{osp}(1|2)$ subalgebra. In particular, the bracket of two $P$ generators is symmetric, and their coefficient fields anticommute.

\begin{proposition}[Explicit recovery of the four-field super hierarchy]\label{prop:ospSuperReduction}
The normalized hierarchy generated by the branch with leading element $K_0$ preserves \eqref{eq:ospSuperSlice}. Its first nonlinear flow is
\begin{align}\label{eq:fourFieldSuperFlow}
q_\tau&=\tfrac12q_{xx}-q^2r+2q\theta_+\theta_-
 +2\theta_+\theta_{+,x},\notag\\
r_\tau&=-\tfrac12r_{xx}+qr^2-2r\theta_+\theta_-
 +2\theta_-\theta_{-,x},\notag\\
(\theta_+)_\tau&=\theta_{+,xx}-q\theta_{-,x}
 -\tfrac12q_x\theta_--\tfrac12qr\theta_+,\notag\\
(\theta_-)_\tau&=-\theta_{-,xx}+r\theta_{+,x}
 +\tfrac12r_x\theta_++\tfrac12qr\theta_-.
\end{align}
For $v=(q,r,\theta_+,\theta_-)^T$, these equations have the even super-Hamiltonian formulation
\begin{equation}\label{eq:superReductionJ}
v_\tau=J_{\rm s}\frac{\delta^L H_{\rm s}}{\delta v},\qquad
J_{\rm s}=\diag\left(
\begin{pmatrix}0&2\\-2&0\end{pmatrix},
\begin{pmatrix}0&\tfrac12\\\tfrac12&0\end{pmatrix}\right),
\end{equation}
where $H_{\rm s}=\int h_{\rm s}\dd x$ and
\begin{align}\label{eq:superReductionDensity}
h_{\rm s}={}&-\tfrac14q_xr_x+2\theta_{+,x}\theta_{-,x}
 -\tfrac14q^2r^2+qr\theta_+\theta_-\notag\\
&+r\theta_+\theta_{+,x}-q\theta_-\theta_{-,x}.
\end{align}
\end{proposition}
\begin{proof}
The five-generator subalgebra is closed under $\ad_{K_0}$, the inverse of $\ad_{K_0}$ on its nonzero weight spaces, and the projections onto its Cartan and root parts. If $Q$ belongs to this subalgebra, every step of the dressing induction in Theorem~\ref{thm:Tudressing} therefore remains in it. Uniqueness of the normalized dressing identifies this solution with the restriction of the full resolvent, proving preservation at every order. Direct substitution in \eqref{eq:osp8even}--\eqref{eq:osp8odd} gives \eqref{eq:fourFieldSuperFlow} and zero for the four discarded components.

Restricting \eqref{eq:osp8H2} gives \eqref{eq:superReductionDensity}. The constant operator \eqref{eq:superReductionJ} is super-skew in the ordered left convention and satisfies Jacobi, since its coordinate brackets are constant. For a direct gradient check,
\begin{align*}
2\frac{\delta^L H_{\rm s}}{\delta r}
 &=\tfrac12q_{xx}-q^2r+2q\theta_+\theta_-
   +2\theta_+\theta_{+,x},\\
\frac12\frac{\delta^L H_{\rm s}}{\delta\theta_-}
 &=\theta_{+,xx}-q\theta_{-,x}
   -\tfrac12q_x\theta_--\tfrac12qr\theta_+.
\end{align*}
The $q$ and $\theta_+$ variations give the remaining equations. In particular, the term $r\theta_+\theta_{+,x}$ contributes
$2r\theta_{+,x}+r_x\theta_+$ to the left $\theta_+$ derivative; this is the sign and factor required by the last equation.
\end{proof}

Equation~(3.10) of Ma, He, and Qin \cite{MHQ2008} is recovered under the following identification, where the subscript $\mathrm M$ refers to their variables and second evolution time:
\begin{equation}\label{eq:MHQidentification}
r_{\rm M}=q,\qquad s_{\rm M}=r,\qquad
\alpha_{\rm M}=\theta_+,\qquad\beta_{\rm M}=-\theta_-,\qquad
t_{\rm M}=-\tau.
\end{equation}
Substitution gives their four displayed super-AKNS equations, including both fermionic derivative terms. This comparison fixes the field and time conventions; it does not rely on identifying superficially similar matrices. The reduction with $s=t=\theta_+=\theta_-=0$ gives the analogous super subalgebra generated by $K_0,K_\pm,Q_\pm$.

Keeping both odd colors changes the coupling. In the full hierarchy, $[P_\pm,Q_\pm]_\omega=\pm2\mathrm iL_\pm$ and $\theta_\epsilon\psi_\delta=\psi_\delta\theta_\epsilon$. For example, the mixed term
\begin{equation}
2\mathrm i(\theta_{+,x}\psi_+-\theta_+\psi_{+,x})
\end{equation}
drives the degree-$[11]$ field $s$. Declaring both colors to be ordinary odd parity would alter the bracket and these coefficient products. Thus the full eight-field system contains ordinary super-AKNS reductions, but its mixed interactions use additional color information. The degree-$[11]$ invariant form also vanishes on the retained five-generator subalgebra: its nonzero pairings connect $K$ to $L$ and $P$ to $Q$. Its additional Hamiltonian description therefore depends on the full color extension.

\subsection{The degree-\texorpdfstring{$[11]$}{11} Hamiltonians on the same eight-field slice}
Write the Cartan part of the normalized resolvent as
$W_j^{\mathfrak h}=a_jK_0+b_jL_0$, with $|a_j|=00$ and $|b_j|=11$.
The two graded forms give
\begin{equation}
\mathcal H_n^{00}=-\frac2{n+1}\int a_{n+2}\dd x,\qquad
\mathcal H_n^{11,\kappa}=-\frac{2\kappa_{11}}{n+1}\int b_{n+2}\dd x.
\end{equation}
For example,
\begin{equation}
\mathcal H_0^{00}=\int(A-2E)\dd x,\qquad
\mathcal H_0^{11,\kappa}=\kappa_{11}\int(B_1-2F_1)\dd x.
\end{equation}
Both generate $[K_0,Q]$ using their respective metric identifications in
\eqref{eq:elementHamiltonian}. More generally, the same isospectral vector fields are generated by the two displayed families with their respective first operators. The native functions $\int b_j\dd x$ retain degree $11$ and are conserved. In the $11$ pairing $K_0$ is isotropic; the zero normalization coefficient follows from the dressed central branch, not from a nonexistent inverse of its quadratic norm. This example connects the nonzero-degree Casimir, the $c_{11}$ loop cocycle, and the nonzero-degree conserved densities without erasing their degrees.

\subsection{Relation to the Liouville and loop-extension models}
The Lie brackets \eqref{eq:ospRelations}, the four sectors \eqref{eq:ospDegreeBasis}, and the degree-$11$ commutant are precisely the structural input used in \cite{Liouville,AFI2026}. Their principal grading is different from the homogeneous Laurent grading used in \eqref{eq:osp8Lax}:
\begin{equation}\label{eq:principalVsColor}
\mathcal G=\tfrac12\ad_{K_0}+2\lambda\partial_\lambda,
\qquad
\mathcal G(X\lambda^j)=(\tfrac12\nu+2j)X\lambda^j,
\qquad |\mathcal G|_\Gamma=00.
\end{equation}
Here $[K_0,X]_\omega=\nu X$. Thus $K_+^0+K_-^1$ has principal grade one, whereas $P_+^0,Q_+^0$ have principal grade one half. After writing their homogeneous loop basis as $X\lambda^j$, the
principal spectral operator in equation~(4.25) of \cite{AFI2026} has the form
\begin{equation}
U_{\rm pr}=K_+^0+K_-^1+u_{00}K_0^0+u_{11}L_0^0
 +\sigma_{10}P_+^0+\sigma_{01}Q_+^0,
\end{equation}
with the indicated four field degrees. Its positive principal flows include the color mKdV hierarchy and its negative flows include Liouville-type equations. This is a different spectral slice from the eight-field homogeneous hierarchy just computed. Equality of the underlying color algebra does not identify the two flows or their Poisson reductions.

The two constructions use compatible graded algebraic data. The
degree-$[11]$ conservation laws in \cite{AFI2026} motivate the use of
$\tau_{11}$ here. We do not identify all of their conserved densities
with coefficients of our stationary branch: that would require an
explicit comparison of the two spectral slices and normalizations.
The pairing $\kappa_{11}\tau_{11}$ can be used for a neutral Hamiltonian
description only after establishing the compatible reduction for the
slice in question. For the eight-field homogeneous slice, the zero-curvature equations and Hamiltonian densities have been calculated directly. Also $K_0^2\ne I_6$ in the defining representation, so the scalar normalization $W^2=I$ used for the AKNS examples must not be imposed here; the normalized adjoint dressing is what fixes the resolvent.

\section{Nonisospectral Hamiltonian deformations of the computed color families}\label{sec:allNoniso}
The preceding examples share $U=\lambda H+Q$ with $H\in\g_0$ and a specified nondegenerate neutral pairing $B$ (including $B_\kappa$ for $\mathfrak q_\omega(n)$). Two nonisospectral deformations can therefore be calculated uniformly, with every color component retained.

\begin{proposition}[Spectral translation and a nonautonomous Hamiltonian hierarchy]\label{prop:allNoniso}
Let $c(t)$ be an ordinary scalar function. For any normalized isospectral flow $K_n$, the triple
\begin{equation}\label{eq:alltranslation}
\lambda_t=c(t),\qquad
Q_t=K_n+c(t)x[H,Q],\qquad
V=V_n+c(t)xH
\end{equation}
satisfies the nonisospectral color zero-curvature equation. It is Hamiltonian for $J_1=\ad_H$ with
\begin{equation}
\mathcal H(t)=\mathcal H_n+c(t)\mathcal S,
\qquad \mathcal S=\tfrac12\int xB(Q,Q)\,\dd x.
\end{equation}
For a homogeneous eigenvector $X$ with $[H,X]_\omega=\nu X$, the added contribution to the neutral term $uX$ is $c(t)x\nu uX$. Its field coefficient still has degree $-|X|$.
\end{proposition}
\begin{proof}
Since $\mathcal D_U(xH)=H+x[H,Q]$, subtracting
$c(t)U_\lambda=c(t)H$ leaves exactly the extra field term in \eqref{eq:alltranslation}. The variational identity
$\delta\mathcal S=\int xB(Q,\delta Q)\dd x$ gives
$J_1\nabla\mathcal S=x[H,Q]$. Color degree zero of $x,H,c(t)$ preserves each component degree; the bracket and variation are computed by the direct rules \eqref{eq:elementbracket} and \eqref{eq:elementCovector}.
\end{proof}
For the three algebraic families the translation Hamiltonian is explicitly
\begin{equation}
\mathcal S_{\mathfrak{sl}}=\int xS_0\dd x,\qquad
\mathcal S_{\mathfrak q}=\kappa\int x\Tr_pS_{11}\dd x,\qquad
\mathcal S_{\mathfrak{osp}(1|2)}=\int x(A-2E)\dd x.
\end{equation}
Each formula gives a nonisospectral Hamiltonian system for its specified first Poisson bracket.

For comparison, the spectral dilation
\begin{equation}
\lambda_t=\lambda,\qquad Q_t=Q+xQ_x,\qquad V=xU
\end{equation}
also satisfies zero curvature. Its linearization is $I+xD_x$ and its adjoint is $-xD_x$ for the integrated invariant pairing. Thus for the nonzero constant first operator,
\begin{equation}
\mathcal L_{Q+xQ_x}J_1
 =-(I+xD_x)J_1-J_1(-xD_x)=-J_1.
\end{equation}
It is therefore not Hamiltonian for that fixed first bracket. The distinction survives in all three algebraic families, including the $\kappa$-neutralized queer example. Boundary conditions for the explicitly $x$-dependent functionals, as well as the formal meaning of $D_x^{-1}$ in the second operator, remain those stipulated earlier.

\section{Conclusions}
The constructions in this paper connect color invariant forms to Hamiltonian hierarchies through four ingredients: a cyclic pairing, a stationary equation, an admissible multiplier, and a specified normalization of the stationary solutions. The color envelope retains the component signs while permitting neutral Lax operators to be manipulated by ordinary commutator identities. Residue and shift cyclicity provide the additional ingredients in two spatial variables and on a lattice.

The principal correspondences are collected below. The conditional statements refer to the multiplier, normalization, or reduction hypotheses of the indicated results.
\begin{center}\small
\begin{tabular}{>{\raggedright\arraybackslash}p{0.24\linewidth}>{\raggedright\arraybackslash}p{0.32\linewidth}>{\raggedright\arraybackslash}p{0.34\linewidth}}
\toprule
Classical ingredient&Color counterpart&Result established here\\\midrule
Continuous trace identity \cite{Tu1989}&Invariant color form and braided coefficients&Conditional identity with detailed variation proof, Theorem~\ref{thm:continuous}\\
Super-Hamiltonian hierarchies \cite{MHQ2008}&The parity specialization and an embedded super-AKNS sector&Propositions~\ref{prop:superSpecialization} and \ref{prop:ospSuperReduction}; explicit variable correspondence \eqref{eq:MHQidentification}\\
Homogeneous-rank uniqueness&Normalized stationary module&Scalar identity or stationary connection, Theorem~\ref{thm:multi}\\
Hamiltonian reconstruction&Ordered left gradients, normalized Tu recursion, and a verified Poisson operator&Locality, commuting flows, Poisson pencil, and involution, Sections~\ref{sec:colorTu} and \ref{sec:ham}\\
Quadratic-form identity \cite{GZ2005}&Invariant color bilinear form and Takiff pairing&Theorem~\ref{thm:colorquadratic}; twelve-field bi-Hamiltonian coupling, Theorem~\ref{thm:TakiffHamiltonian}\\
Two-dimensional trace \cite{TAH1991}&Color pseudodifferential residue trace&Theorem~\ref{thm:pdo}; KP equation; DS and second spectral-input recursions\\
Discrete trace \cite{Tu1990}&Shift adjoint and $V=WU^{-1}$&Theorem~\ref{thm:discrete}; involution and color Toda Lax flows\\
Nonisospectral super recursion \cite{LZ2021}&Spectral derivation plus variational defect&Propositions~\ref{prop:triples} and \ref{prop:defect}; two explicit deformations\\
Graded Casimirs and charges \cite{AFSV2026,AFI2026}&Twisted homogeneous forms, loop cocycles, and neutralized insertion traces&Section~\ref{sec:Casimir}; explicit algebraic-family calculations in Sections~\ref{sec:slcolor}--\ref{sec:ospcolor}\\\bottomrule
\end{tabular}
\end{center}

The resulting framework extends the central trace constructions to color Lie algebras satisfying the stated hypotheses. Its scope is determined by the existence and degree of an invariant form, the normalization of the stationary module, and compatibility of the Poisson reduction with the spectral slice. The stationary connection describes the additional normalization data when several branches occur, while the nonisospectral defect formula records the correction required by an inhomogeneous auxiliary equation. These conditions also make the comparison with the ordinary supertrace theory precise.

The examples exhibit three different roles of color data: nonreal phase factors in the $\Z_3^2$ extension of $\mathfrak{sl}(2)$, an essential degree-$[11]$ pairing in the queer family, and two homogeneous pairings with mixed odd-color interactions in the orthosymplectic family. The explicit super-AKNS reduction identifies the familiar super theory inside the latter example. Further questions concern principal-graded reductions to the Liouville and mKdV slices of \cite{Liouville,AFI2026}, the interpretation of higher-degree Hamiltonian derivations, and functional independence in finite-dimensional reductions. The explicit Hamiltonian densities and loop pairings obtained here provide algebraic data for pursuing these questions.

\appendix
\section{Two checks on signs and normalization}
\subsection{A coefficient product that distinguishes color and super rules}
For $i,j\in\{1,2,3\}$, the product of two off-diagonal terms is
\begin{align}
(q_i\otimes E_{0i})(r_j\otimes E_{j0})
&=\delta_{ij}\omega(\alpha_i,\alpha_j)q_ir_j\otimes E_{00},\\
(r_i\otimes E_{i0})(q_j\otimes E_{0j})
&=\omega(\alpha_i,\alpha_j)r_iq_j\otimes E_{ij}.
\end{align}
For $i=j$, $\omega(\alpha_i,\alpha_i)=p_i$ and $r_iq_i=p_iq_ir_i$. Therefore
\begin{equation}
T(Q^2)=2S,\qquad T(Q_x^2)=2\sum_i p_i(q_i)_x(r_i)_x.
\end{equation}
Writing $Q=X+Y$ with $X$ a row block and $Y$ a column block, $X^2=Y^2=0$, $XY=S E_{00}$, and cyclicity gives
\begin{equation}
T(Q^4)=T((XY)^2)+T((YX)^2)=2S^2.
\end{equation}
These equations establish \eqref{eq:componentH} including all signs.

\subsection{Normalization of the stationary branch}
Even in a one-dimensional abelian Lie algebra, the stationary equation alone does not imply a fixed normalization exponent. Let $U=\lambda u$ and $W=s(\lambda)$ be field independent. Then
\begin{equation}
\frac{\delta}{\delta u}\int WU_\lambda=s(\lambda),\qquad
\left(\partial_\lambda+\frac{\gamma}{\lambda}\right)(WU_u)
=s+\lambda s'+\gamma s.
\end{equation}
Equality requires $\lambda s'+\gamma s=0$. For $s=1+\lambda^{-1}$ no constant $\gamma$ works. The connection coefficient is $-s'/s$, as predicted by Theorem~\ref{thm:multi} on a one-dimensional stationary branch. Thus the stationary equation must be supplemented by a normalization condition.

\section{Verification protocol and interpretation of formal identities}

The algebraic-family computations were additionally checked in exact polynomial arithmetic. For the ten-generator orthosymplectic realization, all $100$ homogeneous matrix brackets and all $1000$ basis-triple invariance equations were evaluated; the $11$ form was tested with the factor $\omega(11,|Y|)$, separately from the $00$ form. The eight ordered Euler derivatives of \eqref{eq:osp8H2} reproduce \eqref{eq:osp8even}--\eqref{eq:osp8odd}. The eight queer Hamilton equations from \eqref{eq:qH2eight} and their translation flow were checked with complementary-degree pairing. For the six-field $\Z_3^2$ system, the checks use exact arithmetic in $\mathbb Q(\zeta)$ with $\zeta^2+\zeta+1=0$, so that reversing a color factor is distinguishable from keeping it. These are checks of the displayed calculations; the all-order conclusions rely on the dressing and Poisson proofs, not on finite-order computation.

The component calculations in Section~\ref{sec:example} can be reproduced in a free $\omega$-commutative differential algebra. Order the generators $q_i^{(k)},r_i^{(k)}$; interchange adjacent generators with the factor $\omega(\alpha_i,\alpha_j)$ and set a repeated identical odd generator to zero. Different jets are different generators. Matrix multiplication then uses the additional tensor factor in \eqref{eq:braided}. This separates coefficient swaps from generator--coefficient swaps and avoids counting either sign twice.

Finite-order checks comprise $[H,W_1]=[H,Q]$, $[H,W_2]=Q_x$, the $\lambda^{-1}$ and $\lambda^{-2}$ stationary equations using \eqref{eq:W2}--\eqref{eq:W3}, and $W^2=1$ through order $\lambda^{-3}$. The nonlinear zero-curvature equation follows from these same coefficients but can be checked independently with \eqref{eq:V2}. Additional exact color-polynomial checks verify \eqref{eq:W4offnew}, all six third-flow component equations, and the six tangent equations in \eqref{eq:12fields}. For the color matrix algebra used in the example, the cross-pairing Takiff metric has also been checked on every homogeneous basis triple; its nondegeneracy also follows directly from the cross-pairing argument. Such finite checks validate displayed coefficients; the recursive proof, rather than a finite computation, establishes the hierarchy to all orders.

\section*{Acknowledgments}
We used ChatGPT (6-Astra) to  develop this manuscript based on ideas provided by the author.
All mathematical results were reviewed by the author, who takes full responsibility for the content of this manuscript.

\medskip
\noindent School of Mathematics and Statistics (School of Cryptography),\\
Henan Normal University, Xinxiang 453007, P. R. China\\
\texttt{zhangtao@htu.edu.cn}

\end{document}